\documentclass[12pt]{extarticle}
\usepackage{amssymb,amsfonts,amsthm,amsmath,bbold}
\usepackage{yfonts}
\usepackage{mathrsfs,pifont}
\usepackage[all]{xy}
\usepackage{array}
\usepackage{mathpple}
\usepackage{stmaryrd}
\usepackage{bm}
\usepackage{ytableau}
\usepackage{amscd,graphicx}
\usepackage{comment}
\usepackage[OT1]{fontenc} 
\usepackage{color}
\usepackage{tikz-cd}
\usepackage{hyperref}

\usepackage[top=1.2in, bottom=1.2in, left=0.5in,
right=0.5in]{geometry}

\usepackage[font={small,sl}]{caption}
\usepackage{tikz}
\usetikzlibrary{matrix,arrows}

\usepackage[backrefs,msc-links]{amsrefs}

\newcounter{Chapcounter}

\newcommand{\chapter}[1] 
{ {\centering          
  \addtocounter{Chapcounter}{1} \Large \underline{\textbf{ \color{blue} Chapter \theChapcounter: ~#1}} }   
  \addcontentsline{toc}{section}{ \color{blue} Chapter:~\theChapcounter~~ #1}    
}

\theoremstyle{definition}

\theoremstyle{plain}
\newtheorem{thm}{Theorem}[section]

\newtheorem{thm-defn}{Theorem/Definition}[section]
\newtheorem{lem}[thm]{Lemma}
\newtheorem{lem-defn}[thm]{Lemma/Definition}
\newtheorem{prop}[thm]{Proposition}

\newtheorem{conjecture}[thm]{Conjecture}
\newtheorem{prop-defn}[thm]{Proposition-Definition}

\newtheorem{defn}[thm]{Definition}

\newtheorem{thm-alg}[thm]{Theorem/Algorithm}

\newcommand{\mbf}{\mathbf}
\newcommand{\mbb}{\mathbb}
\newcommand{\mf}{\mathfrak}
\newcommand{\mc}{\mathcal}

\makeatletter
\AtBeginDocument{\@ifundefined{tf@brf}{}{\gdef\tf@brf@open{}}}
\makeatother
\title{Wall-crossing for quantum loop groups and quantum difference equations}
\author{Tianqing Zhu\thanks{Department of Mathematics, Columbia University, New York City, New York.\newline Email: \href{mailto:tz2611@columbia.edu}{\nolinkurl{tz2611@columbia.edu}}}}

\begin{document}
\maketitle
\begin{abstract}
We study wall-crossing for Nakajima quiver varieties and its relation to geometric quantum loop groups and quantum difference equations. Using nonabelian stable envelopes and categorical window equivalences, we compare stable envelopes for different generic stability conditions and obtain isomorphisms of the associated geometric quantum loop groups. We identify changes of window with dynamical monodromy operators up to constant factors and derive a wall-crossing formula for line bundle operators. These comparisons yield the covariance of quantum difference operators and relate their chamber-normalised capping solutions. We also describe the fundamental groupoid action on equivariant $K$-theory in terms of line bundle and wall operators. Moreover, combining these results, we prove that the monodromy representation constructed via auto-equivalences in \cite{HLS20} coincides with the monodromy operators $\mbf{B}_{w}^{(\bm{\theta})}$ from wall subalgebras.
\end{abstract}
\tableofcontents

\section{Introduction}
\subsection{Quasimaps to Nakajima quiver varieties}

Nakajima constructed representations of Kac--Moody algebras using quiver varieties \cite{Nak94,Nak98}. He subsequently constructed quantum affine algebra actions on their equivariant $K$-theory in the setting of \cite{Nak01}.

For general quivers, stable envelopes provide a geometric quantum group formalism, while quasimap generating functions satisfy quantum difference equations \cite{MO12,OS22}. Both constructions depend on the choice of a stability condition, a polarization and a slope point for the construction of the $K$-theoretic stable envelopes.  

The cohomological theory provides an important model for these constructions. Braverman, Maulik, and Okounkov identified the quantum connection of the Springer resolution with an affine Knizhnik--Zamolodchikov connection \cite{BMO11}. For Nakajima varieties associated with a general quiver, Maulik and Okounkov constructed a Yangian action from geometric $R$-matrices and expressed quantum multiplication by divisors in terms of this action \cite{MO12}. The $K$-theoretic theory replaces the resulting differential equations by difference equations and brings the dependence on stability chambers and slopes into the operator formalism \cite{O15,OS22}.

The general theory of stable quasimaps to GIT quotients was developed by Ciocan-Fontanine, Kim, and Maulik \cite{CKM14}. The relative theory and its applications to enumerative $K$-theory for quiver varieties are developed in \cite{O15,OS22}.

If $\mc{L}_{\bm{\theta}}$ denotes tensoring by the line bundle associated with a character $\mc{L}$, the capping operator satisfies the following difference equation \cite{O15,OS22}.
\begin{align*}
\Psi^{(\bm{\theta})}(zp^{\mc{L}})\mc{L}_{\bm{\theta}}
=\mbf{M}_{\mc{L}}^{(\bm{\theta})}(z)\Psi^{(\bm{\theta})}(z).
\end{align*}
Here $z$ denotes the K\"ahler variables and $p$ is the difference parameter associated with the action on the source curve. The capping operator supplies the regular part of a fundamental solution with the prescribed chamber normalisation. One of our objectives is to describe how this solution and the operators $\mbf{M}_{\mc{L}}^{(\bm{\theta})}(z)$ transform when $\bm{\theta}$ changes.

A closely related enumerative result is the rationality of capped vertex functions with descendents for arbitrary Nakajima varieties with generic stability conditions \cite{Zhu24-3}. That work also gives a GIT wall-crossing formula for capped vertex functions in terms of quantum difference and fusion operators. The present paper studies the compatibility of the operators themselves with categorical wall-crossing, together with the induced comparison of capping solutions.

Previously, Zhou \cite[Theorem~8.3]{Zhou21} compared the difference modules generated by descendent vertices after rational base change. Our goal here is to construct an explicit comparison map on the entire localized $K$-theory space, together with its ordered factorisation into wall operators and its normalisation on solutions. Although rationality of the matrix entries already appears in \cite[Proposition~6.3]{Zhu24-3}, in Section~4.5 we isolate a self-contained conditional argument for both rationality and the chamber limits of the comparison scalar, relying on separate vacuum identities.

\subsection{Wall-crossing covariance in the $K$-theoretic setting}

There are two constructions of wall-crossing operators relevant to this question. The first comes from $K$-theoretic stable envelopes \cite{O15,OS22}, following the cohomological construction of \cite{MO12}. Fix a subtorus $A$ of the framing torus, a chamber $\mf{C}$ for its action, a polarisation, and a generic slope $s$. The wall-crossing of the chambers for the stable envelopes defines geometric $R$-matrices, and their matrix coefficients generate the geometric quantum loop group. 

On the other hand, changing the slope produces wall $R$-matrices and the corresponding wall subalgebras. The KT-type factorisation of the geometric $R$-matrix gives the decomposition of the geometric $R$-matrix into the ordered product of wall $R$-matrices. The terminology refers to the universal $R$-matrix factorisations of Khoroshkin and Tolstoy for quantized Lie (super)algebras and untwisted affine Lie algebras \cite{KT91,TK92}, and the geometric wall factorisation used here is developed in the Nakajima-variety setting of \cite{OS22}.

For variation of GIT in quantum cohomology see \cite{GYY25}, and for flop covariance see \cite{LLW10}. In quantum $K$-theory the vertex comparisons of \cite{AO21,O20} for holomorphic symplectic varieties and \cite{KL23} for abelian gauged linear sigma models provide related constructions.

Okounkov and Smirnov \cite{OS22} describe the quantum difference operators $\mbf{M}_{\mc{L}}^{(\bm{\theta})}(z)$ in terms of dynamical wall operators $\mbf{B}_{w}^{(\bm{\theta})}(z)$. Algebraic antecedents include the dynamical Weyl groups of Etingof and Varchenko \cite{EV02} and the universal dynamical twists of Arnaudon, Buffenoir, Ragoucy, and Roche \cite{ABRR98}.

Stable envelopes also describe the monodromy of the capping operators and vertex functions which appear in the $K$-theoretic quasimap countings. Aganagic and Okounkov constructed elliptic stable envelopes and used them to compute the monodromy of quantum difference equations, including the qKZ equations in the equivariant variables \cite{AO21}. Okounkov extended the construction to connected reductive group actions and expressed monodromy in the K\"ahler variables as a ratio of nonabelian elliptic stable envelopes \cite{O20}. These results give a direct enumerative antecedent to the comparisons studied here. 

The second construction is categorical. Grade-restriction windows and semiorthogonal decompositions provide a framework for comparing derived categories under variation of GIT \cite{BFK19,HL15}. Donovan and Segal describe window shifts for Grassmannian flop models using spherical functors \cite{DS14}. In \cite{HS16}, Halpern-Leistner and Shipman identify suitable VGIT auto-equivalences with spherical twists and propose an interpretation and conjecture that these auto-equivalences describe the monodromy representation of the quantum connection. For quasi-symmetric representations, Halpern-Leistner and Sam construct explicit window equivalences and fundamental groupoid actions, with an extension to hyperk\"ahler quotients \cite{HLS20}. 

Given a common admissible window with center $c$ as in \eqref{auto-equivalence-definition}, inverting the restriction functor defines the nonabelian stable envelope $\bm\Psi_{\bm\theta}^c$, and restricting further to $\mc{M}_{(\mbf{v},\mbf{d})}^{\overline{Q}^f,\bm{\theta}'}$ yields the derived equivalence
\begin{align*}
F_{\bm{\theta},\bm{\theta}'}^c
:=j_{\bm{\theta}'}^*\bm{\Psi}_{\bm{\theta}}^c:
D^b\text{Coh}_{T\times T_{\mbf{d}}}(\mc{M}_{(\mbf{v},\mbf{d})}^{\overline{Q}^f,\bm{\theta}})
\longrightarrow
D^b\text{Coh}_{T\times T_{\mbf{d}}}(\mc{M}_{(\mbf{v},\mbf{d})}^{\overline{Q}^f,\bm{\theta}'}).
\end{align*}
We use the same symbol for the induced map on equivariant $K$-theory, where the superscript always records the actual window center. For a polarization $T^{1/2}$, this is related to the slope $s$ by $c(s)=s-\tfrac12\det T^{1/2}$ in additive character notation. Throughout, the framing-torus chamber $\mf C$, the GIT stability parameter $\bm\theta$, and the slope $s$ are treated as independent data. We also distinguish typographically between the categorical window lift $\bm\Psi_{\bm\theta}^c$ and the capping operator $\Psi^{(\bm\theta)}(z)$.

\subsection{Main result of the paper}

Fix a quiver $Q$ with vertex set $I$ and dimension vectors $\mbf v,\mbf d$. We study two consequences of the equivalences of \cite{HLS20}.
\begin{itemize}
    \item The GIT stability wall-crossing for the geometric quantum loop groups.
    \item The GIT stability wall-crossing for the quantum difference equations.
\end{itemize}

\subsubsection{Wall-crossing covariance for the quantum loop groups}
Following \cite{COZZ25}, Theorem~\ref{wall-crossing-for-stable-envelopes:thm} compares the normalized stable envelopes across GIT chambers by combining the graded Hall calculation with the dimensional-reduction hypothesis of Section~3.1.1. On each fixed component, the critical window center differs from $c(s)$ by a repelling determinant shift. After reduction, translating by the normalizing line bundle identifies the induced fixed-locus maps for opposite chambers.

\begin{thm}{(See Theorem \ref{isomorphism-of-geometric-loop-groups:thm})}
Fix a generic slope and an admissible auxiliary family as in Definition~\ref{def:localized-loop}. Assume that, across the full family under consideration, the Hall columns of \eqref{stable-envelope-from-non-abelian-stable-envelope} satisfy the reduction identity \eqref{stable-envelope-from-non-abelian-stable-envelope-in-the-Nakajima-settings}, together with the hypotheses of Section~\ref{sec:git_stability_wall_crossing_equivalences} on common admissible windows, compatible lifts, block polarizations, and localized external products. Then the equivalences $F_{\bm\theta,\bm\theta'}^{c(s)}$ induce an isomorphism of localized coefficient algebras
\begin{equation}
\begin{tikzcd}
U_{q}^{(\bm{\theta})}(\hat{\mf{g}}_{Q})\arrow[r,"\cong"]&U_{q}^{(\bm{\theta}')}(\hat{\mf{g}}_{Q})
\end{tikzcd}
\end{equation} 
which restricts to the two coefficient halves,

\begin{equation}
\begin{tikzcd}
U_{q}^{(\bm{\theta}),\leq s}(\hat{\mf{g}}_{Q})\arrow[r,"\cong"]&U_{q}^{(\bm{\theta}'),\leq s}(\hat{\mf{g}}_{Q})
\end{tikzcd}
\qquad
\begin{tikzcd}
U_{q}^{(\bm{\theta}),\geq s}(\hat{\mf{g}}_{Q})\arrow[r,"\cong"]&U_{q}^{(\bm{\theta}'),\geq s}(\hat{\mf{g}}_{Q})
\end{tikzcd}
\end{equation} 
\end{thm}

\subsubsection{Wall-crossing covariance for the quantum difference operator}

Choose generic slopes $s\in\nabla_{\bm\theta}$ and $s'\in\nabla_{\bm\theta'}$, and fix an oriented path from $s$ to $s'$ crossing target walls $w_1,\ldots,w_m$ with signs $\epsilon_1,\ldots,\epsilon_m\in\{\pm1\}$ as in \eqref{eq:oriented-slope-path}, ordered so that the wall encountered first acts on the right.
\begin{thm}\label{intro:covariance}{(See Theorem \ref{thm:proof_of_the_main_result})}
Suppose that the wall-transport, enumerative-comparison, and spectral hypotheses of Section~6.2.2 (including the normalized qKZ identity on every tested split) hold, together with either the scalar commutant criterion or the two vacuum comparisons supplemented by the projective line-bundle comparison there. Then the quantum difference operators satisfy
\begin{equation}
 \left(\prod_{1\le j\le m}^{\leftarrow}\big(\mbf B_{w_j}^{(\bm\theta')}(zp^{\mc L})\big)^{\epsilon_j}\right)F^{c(s)}_{\bm\theta,\bm\theta'}\mbf M^{(\bm\theta)}_{\mc L}(z)
 =a_{\mc L}(z)\mbf M^{(\bm\theta')}_{\mc L}(z)\left(\prod_{1\le j\le m}^{\leftarrow}\big(\mbf B_{w_j}^{(\bm\theta')}(z)\big)^{\epsilon_j}\right)F^{c(s)}_{\bm\theta,\bm\theta'}
\end{equation}
for a nonzero rational scalar $a_{\mc L}(z)$ on each specified degree.
\end{thm}

Here the first criterion reduces to a finite-dimensional rank computation, whereas the second relies on enlarged framings together with a constant-term comparison that can be verified one wall at a time.
\begin{thm}{(See Theorem \ref{auto-equivalence-vs-monodromy-operator:thm})}
Let $s,s'$ be adjacent generic slopes, ordered in the positive direction for $\bm\theta'$. On a nonzero degree space satisfying all comparison, invertibility, and wall-coproduct hypotheses of Section~6.1 together with either scalarity test there,
\begin{equation}
 F^{c(s)}_{\bm\theta,\bm\theta'}(F^{c(s')}_{\bm\theta,\bm\theta'})^{-1}
 =\lambda_{\mbf v,\mbf d}(s,s')
 \begin{cases}
  1&\text{if the two orientations agree},\\
  \mbf B_w^{(\bm\theta')}&\text{if they differ},
 \end{cases}
\end{equation}
where $\lambda_{\mbf v,\mbf d}(s,s')$ is an invertible scalar independent of $z$.
\end{thm}
The orientation condition records whether changing the stability parameter preserves or reverses the positive normal direction associated with the wall—the same dichotomy that governs the comparison between the positive and negative halves of the wall subalgebras in Proposition~\ref{auto-equivalence-wall-subalgebras:proposition}.
By contrast, the line-bundle conjugation identity
\[
 F^{c}_{\bm\theta,\bm\theta'}\mc L_{\bm\theta}(F^{c}_{\bm\theta,\bm\theta'})^{-1}=F^{c}_{\bm\theta,\bm\theta'}(F^{c+\mc L}_{\bm\theta,\bm\theta'})^{-1}\mc L_{\bm\theta'}
\]
relies only on a common admissible window and its translate. See Theorem~\ref{line-bundle-wall-crossing:label}.

\begin{thm}{(See Theorem \ref{many-favorito-solutions:thm})}
Assume that the gauge formula of Theorem~\ref{intro:covariance} holds across a lattice of shifts with the same comparison operator $\bigl(\prod_{1\le j\le m}^{\leftarrow}\big(\mbf B_{w_j}^{(\bm\theta')}(z)\big)^{\epsilon_j}\bigr)F^{c(s)}_{\bm\theta,\bm\theta'}$, and that all hypotheses of Theorem~\ref{many-favorito-solutions:thm} hold in the source completion, including invertibility at the source end and nonresonance. Then the normalized regular part of the target solution at $0_{\bm\theta}$ is given by
\begin{equation}
\begin{aligned}
 &f(z)\left(\prod_{1\le j\le m}^{\leftarrow}\big(\mbf B_{w_j}^{(\bm\theta')}(z)\big)^{\epsilon_j}\right)F^{c(s)}_{\bm\theta,\bm\theta'}\Psi^{(\bm\theta)}(z)\left(\left(\prod_{1\le j\le m}^{\leftarrow}\big(\mbf B_{w_j}^{(\bm\theta')}(0_{\bm\theta})\big)^{\epsilon_j}\right)F^{c(s)}_{\bm\theta,\bm\theta'}\right)^{-1},\\
 &\qquad\qquad\frac{f(zp^{\mc L})}{f(z)}
        =\frac{a_{\mc L}(0_{\bm\theta})}{a_{\mc L}(z)},
 \qquad f(0_{\bm\theta})=1.
\end{aligned}
\end{equation}
\end{thm}
Relating this formal solution to the target capping series at its own chamber limit $0_{\bm\theta'}$ requires a further analytic connection matrix. Unconditionally, we expect the operator comparisons above to hold as follows.

\subsubsection{Monodromy for the quantum connections}
For the Springer resolution see \cite{BMO11} for the quantum connection and \cite{SZZ21} for stable bases. Okounkov's announcement \cite[Section~3.2]{O18} relates dynamical operators to actions obtained from quantization in large positive characteristic. For the latter approach see \cite{BFV14,BK08,BL13,Kal05,Lo17,Lo18}. To specify the question for the window construction of \cite{HLS20} we use a common parameter domain and based loops as in Section~8.
\begin{conjecture}\label{monodromy-conjecture-for-Nakajima-quiver-varieties:conj}
Fix the common regular domain $U$ of Section~8.2, a base point $b\in U$, and a path in $\mc K_X$ identifying the categorical base point with $b$. Let $\rho_{\rm an}$ denote the monodromy given by analytic continuation of the quantum connection, and let $\rho_{\rm win}$ denote the categorical action of \cite{HLS20} pulled back to $\pi_1(U,b)$. Write $\rho_{\rm quant}$ for the expected action arising from quantization in sufficiently large positive characteristic on the corresponding complexified Grothendieck group (constructing this latter action, together with its coefficient identification, forms part of the conjecture).

For generic parameters, under a common identification of parameter spaces, there should exist invertible linear maps $J_i$ from the respective specialized fibers to the analytic fiber and characters $\chi_i:\pi_1(U,b)\to\mbb C^*$—all fixed simultaneously across all loops—such that
\[
 \rho_{\rm an}(\gamma)=\chi_i(\gamma)J_i\rho_i(\gamma)J_i^{-1}
 \qquad(i={\rm win},{\rm quant})
\]
for every based loop $\gamma$, including lattice loops. Expressing $\rho_{\rm an}$ in terms of oriented dynamical wall limits and lattice operators requires a separate analytic comparison. Moreover, as the point example in Section~8.2 shows, the character $\chi_{\rm win}$ can be nontrivial.
\end{conjecture}

Smirnov studies differential and difference monodromy for Hilbert schemes of points on $\mbb C^2$ in \cite{Smi24}. The affine type $A$ comparison of toroidal and geometric quantum affine algebras is studied in \cite{Z24-2}. For the passage from difference equations to the Dubrovin connection in affine type $A$ see \cite{Zhu24}. For the difference equations on instanton moduli spaces see \cite{Zhu24-2}. The following categorical statement is independent of the analytic comparison.
\begin{thm}{(See Theorem \ref{monodromy-conjecture:thm})}
Under the hypotheses of Section~8.1, the image of the categorical action on equivariant $K$-theory is generated by line bundle operators and based adjacent changes of window. In the reference trivialization the edge $c\to c'$ labelled $\ell$ acts by
$F_{\ell,\bm\theta'}^{c'}(F_{\ell,\bm\theta'}^c)^{-1}$.
\end{thm}
Theorem~\ref{auto-equivalence-vs-monodromy-operator:thm} applies directly to the inverse of this generator in its prescribed orientation and range, leaving the analytic comparison of Conjecture~\ref{monodromy-conjecture-for-Nakajima-quiver-varieties:conj} to be established.

\subsection{Organization of the paper}

The paper is organised as follows. In Section \ref{sec:equivariant_k_theory_for_nakajima_quiver_varieties} we recall the equivariant $K$-theory of Nakajima quiver varieties and the nonabelian stable envelope via the quasi-BPS category and the window category. In Section \ref{section:_textbf_stable_envelopes_and_maulik_okounkov_quantum_loop_groups} we review the definition of the $K$-theoretic stable envelopes, geometric quantum loop groups and wall subalgebras. In Section \ref{sec:quasimap_moduli_spaces_and_quantum_difference_operators} we introduce the basic notions on quasimap moduli spaces, quantum difference equations and capping operators.

Section~\ref{sec:git_stability_wall_crossing_equivalences} combines the graded Hall calculation with the dimensional-reduction hypothesis to derive the shifted window comparison and deduce its consequences for geometric quantum loop groups and wall subalgebras. Section~\ref{sec:wall_crossing_covariance_for_quantum_difference_operators} develops the covariance criteria leading to Theorem~\ref{thm:proof_of_the_main_result}, and Section~\ref{sec:wall_crossing_for_the_capping_operator} proves Theorem~\ref{many-favorito-solutions:thm} on normalized formal solutions. Finally, Section~\ref{sec:monodromy_representations_of_quantum_connections} describes the categorical fundamental-group action and formulates the remaining analytic monodromy problem.

\subsection*{Acknowledgements.}
The authors would like to thank Andrei Okounkov and Yehao Zhou for helpful discussions.

\subsection*{Declaration of Generative AI and AI-assisted Technologies}
During the preparation of this work, the authors used generative AI tools solely to improve readability, language clarity, and \LaTeX{} formatting All mathematical statements, proofs, and arguments were conceived, verified, and written by the authors, who take full responsibility for the content of the publication.

\section{Equivariant $K$-theory for Nakajima quiver varieties}\label{sec:equivariant_k_theory_for_nakajima_quiver_varieties}

\subsection{Nakajima quiver varieties}
Nakajima quiver varieties were introduced in \cite{Nak98}\cite{Nak01}. We recall their construction.

Let $Q=(I,E)$ be a finite quiver, and let $\mbf{v},\mbf{d}\in\mbb{N}^{I}$ be dimension vectors. Consider the cotangent bundle of the representation space of $Q$ with dimensions $(\mbf{v},\mbf{d})$:
\begin{align*}
\begin{aligned}
T^*\text{Rep}_{Q}(\mbf{v},\mbf{d})
&=\bigoplus_{ij=e\in E}[\text{Hom}(V_i,V_j)\oplus\text{Hom}(V_j,V_i)]\\
&\quad\oplus\bigoplus_{i\in I}[\text{Hom}(W_i,V_i)\oplus\text{Hom}(V_i,W_i)].
\end{aligned}
\end{align*}

Here $\text{dim}(V_i)=v_i,\text{dim}(W_i)=d_i$ for all $i\in I$. A point of $T^*\text{Rep}_{Q}(\mbf{v},\mbf{d})$ is represented by a quadruple
\begin{align}
(X_e,Y_e,A_i,B_i)_{e\in E,i\in I}\in T^*\text{Rep}_{Q}(\mbf{v},\mbf{d})
\end{align}
with $X_{e}\in\text{Hom}(V_{t(e)},V_{h(e)})$, $Y_{e}\in\text{Hom}(V_{h(e)},V_{t(e)})$, $A_{i}\in\text{Hom}(W_i,V_i)$ and $B_{i}\in\text{Hom}(V_i,W_i)$.

The group $G_{\mbf{v}}=\prod_{i\in I}GL(V_i)$ acts by changes of basis in the $V_i$. Thus $g=(g_i)$ sends $X_e$ to $g_{h(e)}X_eg_{t(e)}^{-1}$, $Y_e$ to $g_{t(e)}Y_eg_{h(e)}^{-1}$, $A_i$ to $g_iA_i$ and $B_i$ to $B_i g_i^{-1}$. Choose a stability character $\bm{\theta}:G_{\mbf{v}}\rightarrow\mbb{C}^*$ of the form
\begin{align*}
\bm{\theta}(\{g_i\}_{i\in I})=\prod_{i\in I}\text{det}(g_i)^{\theta_i},\qquad\theta_i\in\mbb{Z}.
\end{align*}
We use the notation
\begin{align*}
T^*\text{Rep}_{Q}(\mbf{v},\mbf{d})^{\bm{\theta}-s}\subset T^*\text{Rep}_{Q}(\mbf{v},\mbf{d})
\end{align*}
for the open subvariety of $\bm{\theta}$-stable points in $T^*\text{Rep}_{Q}(\mbf{v},\mbf{d})$. For an integral character $\bm{\theta}$, semistability is defined by the nonvanishing of a semi-invariant $f$ of positive multiple weight, $f(gx)=\bm{\theta}(g)^n f(x)$ ($n>0$), and extends to real parameters via the Hilbert--Mumford numerical criterion. The ambient lattice $\mbb{Z}^I$ surjects onto $\text{Hom}(G_{\mbf{v}},\mbb{C}^*)$ via the determinant formula above by forgetting coordinates with $v_i=0$. We use the same projection on real parameters, distinguishing it from descent of a character to a line bundle on the quotient.

The Hamiltonian action of $G_{\mbf{v}}$ on $T^*\text{Rep}_{Q}(\mbf{v},\mbf{d})$ has a moment map
\begin{equation}\label{moment-map-condition}
\begin{tikzcd}
T^*\text{Rep}_{Q}(\mbf{v},\mbf{d})\arrow[r,"\mu_{\mbf{v},\mbf{d}}"]&\text{Lie}(G_{\mbf{v}})=\bigoplus_{i\in I}\text{Hom}(V_i,V_i)
\end{tikzcd}
\end{equation}
where we identify the Lie algebra with its dual by the trace pairing. The component at vertex $i$ is
\begin{align*}
\mu_i=\sum_{h(e)=i}X_eY_e-\sum_{t(e)=i}Y_eX_e+A_iB_i.
\end{align*}
Write $\zeta=(\zeta_i\text{Id}_{V_i})_{i\in I}$ for a central value, where $\zeta_i\in\mbb{C}$. Setting $\mu^{-1}_{\mbf{v},\mbf{d}}(\zeta)^{\bm{\theta}-s}=\mu^{-1}_{\mbf{v},\mbf{d}}(\zeta)\cap T^*\text{Rep}_{Q}(\mbf{v},\mbf{d})^{\bm{\theta}-s}$, we obtain the geometric quotient
\begin{align*}
\mc{M}_{\mbf{v},\mbf{d}}^{\overline{Q}^f,\bm{\theta},\zeta}=\mu^{-1}_{\mbf{v},\mbf{d}}(\zeta)^{\bm{\theta}-s}/G_{\mbf{v}}
\end{align*}
This is the \textbf{Nakajima quiver variety} associated with the quiver $Q$ and the dimension vectors $\mbf{v}$ and $\mbf{d}$.

The following proposition has been shown in \cite{Nak94,Nak98}:
\begin{prop}\label{generic-stability-condition:label}
Suppose that for every $\mbf{u}\in\mbb{N}^I$ with $0\ne\mbf{u}\leq\mbf{v}$ componentwise, the two numbers $\bm{\theta}\cdot\mbf{u}$ and $\zeta\cdot\mbf{u}$ do not vanish simultaneously. Then $\mu^{-1}(\zeta)^{\bm{\theta}-s}=\mu^{-1}(\zeta)^{\bm{\theta}-ss}$ is a smooth $G_{\mbf{v}}$-torsor over its quotient. If nonempty, $\mc{M}_{\mbf{v},\mbf{d}}^{\overline{Q}^f,\bm{\theta},\zeta}$ is a smooth quasi-projective variety of dimension $2[\langle\mbf{v},\mbf{v}\rangle+\mbf{v}\cdot(\mbf{d}-\mbf{v})]$. Here
\begin{align}\label{notation-for-inner-product-on-dimension-vector}
\langle\mbf{a},\mbf{b}\rangle:=\sum_{i,j\in I}a_ib_j\#_{ij},\qquad\mbf{a}\cdot\mbf{b}=\sum_{i\in I}a_ib_i
\end{align}
and $\#_{ij}$ denotes the number of arrows from $i$ to $j$ in $E$. 
\end{prop}

Throughout the paper, we set $\zeta=0$ and choose a generic stability condition $\bm{\theta}$ outside the walls described in Proposition \ref{generic-stability-condition:label}. We use the abbreviation $\mc{M}_{\mbf{v},\mbf{d}}^{\overline{Q}^f,\bm{\theta}}:=\mc{M}_{\mbf{v},\mbf{d}}^{\overline{Q}^f,\bm{\theta},0}$.
Imposing nonvanishing on all nonzero subdimension vectors is a sufficient condition that may exclude redundant hyperplanes. However, for a fixed dimension vector, any parameter whose stable and semistable zero fibres coincide can be perturbed into this complement without altering that open locus \cite[Corollary~2.5 and proof of Theorem~5.1]{HLS20}, and we always pass to such a perturbed representative on the ambient representation. Across a family of dimension vectors, these genericity requirements are imposed in each degree under consideration.

\begin{defn}
Fix a generic stability condition $\bm{\theta}\in\mbb{R}^{|I|}$. The closed GIT chamber $C_{\text{ample},\bm{\theta}}\subset\mbb{R}^{|I|}$ is the closure of the set of parameters $\bm{\theta}'\in\mbb{R}^{|I|}$ defining the same semistable locus as $\bm{\theta}$, that is, $\mu^{-1}(0)^{\bm{\theta}'-ss}=\mu^{-1}(0)^{\bm{\theta}-ss}$. Note that its image in the real Picard space may collapse character directions.
\end{defn}

\subsection{Tripled quiver varieties and dimensional reduction}

Dimensional reduction realises the equivariant $K$-theory of Nakajima quiver varieties as the equivariant critical $K$-theory of tripled quiver varieties.

For the quiver $Q$ fixed above, define the tripled quiver $\tilde{Q}$ by $(I,E\sqcup E^{op}\sqcup\{\omega_i:i\rightarrow i\mid i\in I\})$. Its framed representation space is
\begin{align}
\begin{aligned}
\text{Rep}_{\tilde{Q}^f}(\mbf{v},\mbf{d})
&=\bigoplus_{ij=e\in E}[\text{Hom}(V_i,V_j)\oplus\text{Hom}(V_j,V_i)]\\
&\quad\oplus\bigoplus_{i\in I}[\text{Hom}(W_i,V_i)\oplus\text{Hom}(V_i,W_i)\oplus\text{End}(V_i)].
\end{aligned}
\end{align}

\begin{defn}\label{framed-cubic-potential:defn}
     We attach a single frozen vertex with vector space $W_k$ at each $k\in I$. We write $i_k,j_k$ for the framing maps represented by $A_k,B_k$, respectively, and $e^*$ for the reverse arrow represented by $Y_e$. Composing paths from right to left, the canonical framed cubic potential on the tripled quiver is
    \begin{align}
        W^f=\sum_{e\in E}\left(\omega_{h(e)}ee^*-\omega_{t(e)}e^*e\right)+\sum_{k\in I}j_k\omega_ki_k
        \quad\text{in }\mbb{C}\tilde{Q}^f/[\mbb{C}\tilde{Q}^f,\mbb{C}\tilde{Q}^f].
    \end{align}
    The associated trace function $\text{Tr}(W^f):\text{Rep}_{\tilde{Q}^f}(\mbf{v},\mbf{d})\rightarrow\mbb{C}$ is defined by
    \begin{align}
        f_{W^f}:=\text{Tr }W^f(X,Y,A,B,\omega)=\sum_{i\in I}\text{Tr}_{V_i}(\omega_i\mu_i).
    \end{align}
\end{defn}
Let $T_{\mbf{d}}$ be the diagonal torus of the framing group $\prod_i GL(W_i)$. Let $T$ have characters $q,t_e$ for $e\in E$, acting on $(X_e,Y_e,A_i,B_i,\omega_i)$ with weights $(t_e,q^{-1}t_e^{-1},1,q^{-1},q)$. Thus $\mu$ has weight $q^{-1}$ and $f_{W^f}$ is $T\times T_{\mbf{d}}$-invariant. The separate grading torus acts with weight two on $\omega$ and weight zero on the other variables. We use the graded Koszul convention of \cite[\S2.3]{PT25}, with differential of weight one and $-1$ in the grading torus acting by parity. Throughout, $K(-,f)$ denotes the Grothendieck group of the corresponding graded category with the indicated equivariance. We define the tripled quiver variety $\mc{X}_{(\mbf{v},\mbf{d})}^{\tilde{Q}^f,\bm{\theta}-s}$ by
\begin{equation}
\mc{X}_{(\mbf{v},\mbf{d})}^{\tilde{Q}^f,\bm{\theta}-s}:=\text{Rep}_{\tilde{Q}^f}(\mbf{v},\mbf{d})^{\bm{\theta}-s}/G_{\mbf{v}}
\end{equation}
Note that $\text{Rep}_{\tilde{Q}^f}(\mbf{v},\mbf{d})=T^*\text{Rep}_{Q}(\mbf{v},\mbf{d})\oplus q\mf{g}_{\mbf{v}}$. By the numerical criterion above, the $\bm{\theta}$-stable and $\bm{\theta}$-semistable loci coincide on both $T^*\text{Rep}_{Q}(\mbf{v},\mbf{d})$ and $\text{Rep}_{\tilde{Q}^f}(\mbf{v},\mbf{d})$, since any strictly semistable point would give $\bm{\theta}\cdot\mbf{u}=0$ for some $0\ne\mbf{u}\leq\mbf{v}$. In particular, $T^*\text{Rep}_{Q}(\mbf{v},\mbf{d})^{\bm{\theta}-ss}/G_{\mbf{v}}$ has trivial stabilisers. Because the potential $f_{W^f}$ is linear along $q\mf{g}_{\mbf{v}}$, \cite[Lemmas~5.4--5.5]{HLS20} show that the open subset $T^*\text{Rep}_{Q}(\mbf{v},\mbf{d})^{\bm{\theta}-ss}\times q\mf{g}_{\mbf{v}}\subset\text{Rep}_{\tilde{Q}^f}(\mbf{v},\mbf{d})^{\bm{\theta}-ss}$ contains the critical locus there, so restriction to this open locus preserves the category of factorisations. Indeed, at a critical point $(x,\omega)$ one has $\mu(x)=0$ and $\omega$ stabilises $x$ infinitesimally. Choosing a rational representative in the common chamber of $T^*\text{Rep}_{Q}(\mbf{v},\mbf{d})$ and $\text{Rep}_{\tilde{Q}^f}(\mbf{v},\mbf{d})$, if $x$ were unstable then its optimal destabilising parabolic would contain its stabiliser, and the same one-parameter subgroup would destabilise $(x,\omega)$. On this open locus, $\mu$ is regular along its zero fibre by Proposition~\ref{generic-stability-condition:label}. The equivariant Koszul equivalence \cite{Isik13,Hir17,Pre11} therefore gives
\begin{align}
D^b\text{Coh}_{T\times T_{\mbf{d}}}(\mc{M}_{(\mbf{v},\mbf{d})}^{\overline{Q}^f,\bm{\theta}})\cong\text{MF}^{gr}_{T\times T_{\mbf{d}}}(\mc{X}^{\tilde{Q}^f,\bm{\theta}-s}_{(\mbf{v},\mbf{d})},f_{W^f})
\end{align}
and hence an isomorphism of $K_{T\times T_{\mbf{d}}}(pt)$-modules:
\begin{align}
K_{T\times T_{\mbf{d}}}(\mc{M}_{(\mbf{v},\mbf{d})}^{\overline{Q}^f,\bm{\theta}})\cong K_{T\times T_{\mbf{d}}}(\mc{X}_{(\mbf{v},\mbf{d})}^{\tilde{Q}^f,\bm{\theta}-s},f_{W^f})
\end{align}

\subsection{Quasi-BPS categories and nonabelian stable envelopes}
\subsubsection{Framed preprojective stacks and Koszul equivalence}
For the fixed quiver $Q$, consider the moment map \eqref{moment-map-condition} on the cotangent bundle $T^*\text{Rep}_{Q}(\mbf{v},\mbf{d})$ of the representation space. The framed preprojective stack with dimension vector $(\mbf{v},\mbf{d})$ is the derived global quotient stack
\begin{align}
\mf{M}_{(\mbf{v},\mbf{d})}^{\overline{Q}^f}:=[(T^*\text{Rep}_{Q}(\mbf{v},\mbf{d})\times^{\mathbf R}_{q^{-1}\mf{g}_{\mbf{v}}}\{0\})/G_{\mbf{v}}].
\end{align}

Similarly, for the tripled quiver $\tilde{Q}^f$, define the smooth quotient stack
\begin{align}
\mc{X}_{(\mbf{v},\mbf{d})}^{\tilde{Q}^f}:=[\text{Rep}_{\tilde{Q}^f}(\mbf{v},\mbf{d})/G_{\mbf{v}}]
\end{align}
On the full stack we apply derived linear Koszul duality \cite[\S2.3, Theorem~2.21]{PT25}. The base $T^*\text{Rep}_{Q}(\mbf{v},\mbf{d})$ is smooth and affine, the group $G_{\mbf{v}}\times T\times T_{\mbf{d}}$ is reductive, and the section $\mu$ of the equivariant bundle with fibre $q^{-1}\mf{g}_{\mbf{v}}$ pairs with its dual coordinate $\omega$ to give $f_{W^f}$. Without assuming regularity on the full zero fibre, we obtain
\begin{align}
D^b\text{Coh}_{T\times T_{\mbf{d}}}(\mf{M}_{(\mbf{v},\mbf{d})}^{\overline{Q}^f})\cong\text{MF}^{gr}_{T\times T_{\mbf{d}}}(\mc{X}_{(\mbf{v},\mbf{d})}^{\tilde{Q}^f},f_{W^f})
\end{align}
and hence an isomorphism of $K_{T\times T_{\mbf{d}}}(pt)$-modules:
\begin{align}
K_{T\times T_{\mbf{d}}}(\mf{M}_{(\mbf{v},\mbf{d})}^{\overline{Q}^f})\cong K_{T\times T_{\mbf{d}}}(\mc{X}_{(\mbf{v},\mbf{d})}^{\tilde{Q}^f},f_{W^f})
\end{align}

\subsubsection{Quasi-BPS categories}
We now introduce quasi-BPS categories. For details, see \cite{PT25}\cite{Pad23-2}.

Let $M(\mbf{v})$ be the weight lattice of $T_{\mbf{v}}\subset G_{\mbf{v}}$, and let $N(\mbf{v}):=\text{Hom}(M(\mbf{v}),\mbb{Z})$ be its cocharacter lattice. For $a\in I$ and $v_a\in\mbb{N}$, let $\beta^{a}_{i}$, with $1\leq i\leq v_a$, denote the weights of the standard representation of $T_{v_a}\subset GL_{v_a}$. Then
\begin{align}
    M(\mbf{v})=\bigoplus_{a\in I}\bigoplus_{1\leq i\leq v_a}\mbb{Z}\beta^{a}_i
\end{align}
A weight $\chi$ of the form
\begin{align}
\chi=\sum_{a\in I}\sum_{1\leq i\leq v_a}x^a_i\beta^a_i
\end{align}
is called \textbf{dominant} if $x^a_{i}\leq x^a_{i+1}$ and \textbf{anti-dominant} if $x^a_{i}\geq x^a_{i+1}$.

Use the natural pairing of $N(\mbf{v})$ and $M(\mbf{v})$. For a finite-dimensional representation $V$ of the torus, put
\begin{align}
\langle\lambda,V\rangle:=\langle\lambda,\text{det}(V)\rangle,\qquad\forall\lambda\in N(\mbf{v})
\end{align}

Let $W_{\mbf{v}}$ be the Weyl group of the pair $T_{\mbf{v}}\subset G_{\mbf{v}}$. We write $M(\mbf{v})^{W_{\mbf{v}}}$ for the Weyl-invariant part of the lattice $M(\mbf{v})$.

Let $\mf{g}_{\mbf{v}}$ denote the Lie algebra of $G_{\mbf{v}}$. We use the lower triangular Borel for the increasing dominant order above. Write $\rho$ for the half-sum of the roots of the opposite unipotent radical, so that the Weyl vector for our Borel is $-\rho$, with
\begin{align}
    \rho=\frac{1}{2}\sum_{a\in I}\sum_{1\leq i<j\leq v_a}(\beta^a_i-\beta^a_{j})
\end{align}

We consider the following multisets of $T_{\mbf{v}}$-weights:
\begin{equation}
\begin{aligned}
    &\mc{A}:=\{\beta^b_j-\beta^a_i\mid (a\rightarrow b)\in E\sqcup E^{op}\sqcup\{\omega_l\}_{l\in I},\ 1\leq i\leq v_a,\ 1\leq j\leq v_b\}\\
    &\mc{B}:=\{\pm\beta^a_i\mid a\in I,\ 1\leq i\leq v_a,\ 1\leq j\leq d_a\}\\
    &\mc{C}:=\mc{A}\sqcup\mc{B}
\end{aligned}
\end{equation}

Thus each framing weight of either sign has multiplicity $d_a$. These are the gauge weights of $\text{Rep}_{\tilde{Q}^f}(\mbf{v},\mbf{d})$, including the loops, counted with multiplicity.
Define the polytope
\begin{align}
\mbf{L}(\mbf{v},\mbf{d}):=\frac{1}{2}\sum_{\beta\in\mc{C}}[0,\beta]\subset M(\mbf{v})_{\mbb{R}}.
\end{align}
Here $[0,\beta]$ is the segment from $0$ to $\beta$, and the sum is a Minkowski sum. Following \cite{HLS20,Pad23-2,PT25}, we define the framed quasi-BPS category.
 
\begin{defn}
For a centre $c\in M(\mbf{v})_{\mbb{R}}^{W_{\mbf{v}}}$, define the \textbf{framed quasi-BPS category} $\mbb{M}(\mbf{v},\mbf{d};c)$ to be the thick subcategory of $D^b\text{Coh}_{T\times T_{\mbf{d}}}(\mc{X}^{\tilde{Q}^f}_{(\mbf{v},\mbf{d})})$ generated by all $T\times T_{\mbf{d}}$-character twists of the vector bundles $\mc{O}_{\mc{X}^{\tilde{Q}^f}_{(\mbf{v},\mbf{d})}}\otimes\Gamma_{G_{\mbf{v}}}(\chi)$, where $\chi\in M(\mbf{v})$ is a dominant highest weight satisfying
\begin{align}
\chi-\rho-c\in\mbf{L}(\mbf{v},\mbf{d}).
\end{align}
\end{defn}

For a cocharacter $\lambda$ of $T_{\mbf{v}}$, let $(\,\cdot\,)_{\lambda>0}$ denote the sum of the strictly positive weight spaces. Define
\begin{align}
\eta_{\lambda}:=\langle\lambda,\det((\text{Rep}_{\tilde{Q}^f}(\mbf{v},\mbf{d})^{\vee})_{\lambda>0})\rangle-\langle\lambda,\det((\mf{g}_{\mbf{v}}^{\vee})_{\lambda>0})\rangle
\end{align}
and introduce the following subset of $M(\mbf{v})_{\mbb{R}}$:
\begin{align}
\overline{\nabla}=\overline{\nabla}_{\mc{X}_{(\mbf{v},\mbf{d})}^{\tilde{Q}^f}}:=\{\chi\in M(\mbf{v})_{\mbb{R}}\mid |\langle\lambda,\chi\rangle|\leq\eta_\lambda/2\text{ for all }\lambda\in N(\mbf{v})\}.
\end{align}
For the window construction, we assume throughout that every connected component of the full subquiver on $\{i\mid v_i>0\}$ contains a vertex with $d_i>0$ (with the degenerate case $\mbf{v}=0$ yielding the identity equivalence on a point). This framing condition holds automatically whenever the stable locus is nonempty—as an unframed component would admit a scalar stabiliser—and applies likewise to each nonempty fixed factor. By \cite[Proposition~5.6]{HLS20}, the zonotope $2\mbf{L}$ spans $M(\mbf{v})_{\mbb{R}}$ and admits a Weyl-invariant generic direction.
\begin{lem}
The category $\mbb{M}(\mbf{v},\mbf{d};c)$ is generated by the external character twists of $\mc{O}_{\mc{X}^{\tilde{Q}^f}_{(\mbf{v},\mbf{d})}}\otimes\Gamma$, where $\Gamma$ is a finite-dimensional $G_{\mbf{v}}$-representation all of whose $T_{\mbf{v}}$-weights $\chi$ satisfy $\chi-c\in\overline{\nabla}$. Equivalently, for each such weight and each cocharacter $\lambda$,
\begin{align}
\langle\lambda,\chi\rangle\in[-\tfrac12\eta_{\lambda}+\langle\lambda,c\rangle,\tfrac12\eta_{\lambda}+\langle\lambda,c\rangle].
\end{align}
\end{lem}
\begin{proof}
The multiset $\mc{C}$ is symmetric under negation. Apply \cite[Lemma~2.9 and the proof of Corollary~2.10]{HLS20} in a generic direction and take closures. In our dominant chamber the resulting equality identifies $\overline{\nabla}$ with $\rho+\mbf{L}$ after intersecting both with that chamber. Translation by $c$ preserves the chamber. The weights of an irreducible representation lie in the convex hull of the Weyl orbit of its highest weight, and $c+\overline{\nabla}$ is convex and Weyl-invariant. Conversely the highest weight is among the weights, and complete reducibility gives the assertion.
\end{proof}

Consider graded matrix factorisations with potential $f_{W^f}$ as in Definition~\ref{framed-cubic-potential:defn}. We use the graded singularity construction of \cite[Corollary~5.2 and \S6.3]{HLS20} on the window, allowing all twists of the ordinary grading (even twists in the doubled grading). We write the resulting category and its natural functor to the ambient category as
\begin{align}
\mbb{S}(\mbf{v},\mbf{d};c):=\text{MF}^{gr}_{T\times T_{\mbf{d}}}(\mbb{M}(\mbf{v},\mbf{d};c),f_{W^f})\longrightarrow\text{MF}^{gr}_{T\times T_{\mbf{d}}}(\mc{X}_{(\mbf{v},\mbf{d})}^{\tilde{Q}^f},f_{W^f}).
\end{align}

\subsubsection{Nonabelian stable envelopes}
Abbreviate $\mc{X}^{\tilde{Q}^f,\bm{\theta}-s}_{(\mbf{v},\mbf{d})}$ to $\mc{X}^{\tilde{Q}^f,\bm{\theta}}_{(\mbf{v},\mbf{d})}$ and write $j_{\bm{\theta}}$ for its open inclusion into the tripled stack. We also use $j_{\bm{\theta}}$ for the corresponding inclusion on the moment fibre. Restriction of coherent complexes induces a restriction of graded factorisations. The Koszul factorisation is compatible with open restriction, and the critical-locus excision of \S2.2 gives the commutative diagram
\begin{equation}
\begin{tikzcd}
\text{MF}^{gr}_{T\times T_{\mbf{d}}}(\mc{X}_{(\mbf{v},\mbf{d})}^{\tilde{Q}^f},f_{W^f})\arrow[r,"j_{\bm{\theta}}^*"]\arrow[d,"\cong"]&\text{MF}^{gr}_{T\times T_{\mbf{d}}}(\mc{X}_{(\mbf{v},\mbf{d})}^{\tilde{Q}^f,\bm{\theta}},f_{W^f})\arrow[d,"\cong"]\\
D^b\text{Coh}_{T\times T_{\mbf{d}}}(\mf{M}_{(\mbf{v},\mbf{d})}^{\overline{Q}^f})\arrow[r,"j_{\bm{\theta}}^*"]&D^b\text{Coh}_{T\times T_{\mbf{d}}}(\mc{M}_{(\mbf{v},\mbf{d})}^{\overline{Q}^f,\bm{\theta}})
\end{tikzcd}
\end{equation}

We say that $c$ is \emph{admissible} if $M(\mbf{v})\cap\partial(c+\overline{\nabla})=\emptyset$. The following theorem has been proved in \cite{HLS20}.
\begin{thm}
Suppose that $\bm{\theta}$ satisfies Proposition~\ref{generic-stability-condition:label} with $\zeta=0$, that the framing assumption above holds, and that $c$ is admissible.
Then restriction $j_{\bm{\theta}}^*$ from the window gives an equivalence
\begin{align}\label{framed-SOD-ss}
D^b\text{\rm Coh}_{T\times T_{\mbf{d}}}(\mc{X}^{\tilde{Q}^f,\bm{\theta}}_{(\mbf{v},\mbf{d})})
\cong\mbb{M}(\mbf{v},\mbf{d};c).
\end{align}
Moreover, this gives an equivalence of dg-categories
\begin{equation}
    D^b\text{Coh}_{T\times T_{\mbf{d}}}(\mc{M}_{(\mbf{v},\mbf{d})}^{\overline{Q}^f,\bm{\theta}})\cong\mbb{S}(\mbf{v},\mbf{d};c).
\end{equation}
\end{thm}

Here the centre $c\in M(\mbf{v})_{\mbb{R}}^{W_{\mbf{v}}}$ is the image of a real determinant character. For a torus-fixed component $F$, we similarly write $c_F$ for a centre in the character space of its gauge group, imposing admissibility separately in each space, and reserve $s$ for the stable-envelope slope.

The inverse of the restriction equivalence defines the nonabelian stable envelope:
\begin{equation}
    \bm{\Psi}_{\bm{\theta}}^c:D^b\text{Coh}_{T\times T_{\mbf{d}}}(\mc{X}^{\tilde{Q}^f,\bm{\theta}}_{(\mbf{v},\mbf{d})})\cong\mbb{M}(\mbf{v},\mbf{d};c)\hookrightarrow D^b\text{Coh}_{T\times T_{\mbf{d}}}(\mc{X}^{\tilde{Q}^f}_{(\mbf{v},\mbf{d})})
\end{equation}
Passing to matrix factorisations and applying the Koszul equivalence gives the nonabelian stable envelope for the Nakajima quiver variety:
\begin{equation}
    \bm{\Psi}_{\bm{\theta}}^c:D^b\text{Coh}_{T\times T_{\mbf{d}}}(\mc{M}^{\overline{Q}^f,\bm{\theta}}_{(\mbf{v},\mbf{d})})\cong\mbb{S}(\mbf{v},\mbf{d};c)\longrightarrow D^b\text{Coh}_{T\times T_{\mbf{d}}}(\mf{M}^{\overline{Q}^f}_{(\mbf{v},\mbf{d})})
\end{equation}
Since $j_{\bm{\theta}}^*\bm{\Psi}_{\bm{\theta}}^c\simeq\text{Id}$, the induced map on Grothendieck groups is a split injection of $K_{T\times T_{\mbf{d}}}(pt)$-modules,
\begin{align}
    \bm{\Psi}^{c}_{\bm{\theta}}:K_{T\times T_{\mbf{d}}}(\mc{M}_{(\mbf{v},\mbf{d})}^{\overline{Q}^f,\bm{\theta}})\hookrightarrow K_{T\times T_{\mbf{d}}}(\mf{M}_{(\mbf{v},\mbf{d})}^{\overline{Q}^f})
\end{align}

\section{\textbf{Stable envelopes and geometric quantum loop groups}}\label{section:_textbf_stable_envelopes_and_maulik_okounkov_quantum_loop_groups}
In this section, we construct the geometric quantum loop group from $K$-theoretic stable envelopes. For an introduction to $K$-theoretic stable envelopes, see \cite{O15}\cite{OS22}.

Let $X$ be a smooth quasi-projective variety with an action of a torus $A$. We write $\text{cochar}(A)$ for the lattice of cocharacters of $A$, whose elements are homomorphisms
\begin{align*}
\sigma:\mbb{C}^*\rightarrow A.
\end{align*}

Set
\begin{align*}
\mf{a}_{\mbb{R}}:=\text{cochar}(A)\otimes_{\mbb{Z}}\mbb{R}\subset\mf{a}.
\end{align*}

We call a vector $\alpha\in\mf{a}_{\mbb{R}}^*$ an $A$-\textbf{weight} if $\alpha$ occurs in the normal bundle of $X^A\subset X$. The associated hyperplanes $\alpha^{\perp}$ divide $\mf{a}_{\mbb{R}}$ into finitely many chambers:
\begin{align*}
\mf{a}_{\mbb{R}}\backslash\bigcup_{i}\alpha_{i}^{\perp}=\bigsqcup_{i}\mf{C}_{i}.
\end{align*}

For a connected component $F\subset X^A$, define
\begin{align*}
\text{Attr}_{\mf{C}}(F)=\{x\in X|\lim_{\mf{C}}(x)\in F\}.
\end{align*}
For a cocharacter $\sigma$ in the chamber $\mf{C}$ we use the convention
\begin{align*}
\lim_{\mf{C}}(x)=\lim_{t\rightarrow0}\sigma(t)\cdot x.
\end{align*}
Thus positive weights attract. We work with actions for which the attracting sets are independent of the cocharacter in a chamber, as for the framing actions below.

For connected components $F_i,F_j\subset X^A$, take the order generated by $F_i\geq F_j$ whenever
\begin{align*}
\overline{\text{Attr}_{\mf{C}}(F_i)}\cap F_j\neq\emptyset.
\end{align*}

Writing $X^A=\sqcup_{i}F_{i}$, set
\begin{align*}
\text{Attr}_{\mf{C}}^{\leq}:=\bigsqcup_{F_i\leq F_j}\text{Attr}_{\mf{C}}(F_i)\times F_j\subset X\times X^A.
\end{align*}

Let $\text{Attr}_{\mf{C}}$ be the graph of the limit map in $X\times X^A$. The \textbf{full attracting subset} $\text{Attr}^{f}_{\mf{C}}$ is the smallest closed $A$-invariant subset containing this graph and satisfying
\begin{align*}
(p',p)\in\text{Attr}^f_{\mf{C}},\quad\lim_{t\rightarrow0}\sigma(t)\cdot x=p'
\quad\Longrightarrow\quad(x,p)\in\text{Attr}^f_{\mf{C}}.
\end{align*}

For the framing actions below, $\text{Attr}_{\mf{C}}^f\subset\text{Attr}_{\mf{C}}^{\leq}$. For a connected component $F\subset X^A$, define
\begin{align*}
\text{Attr}^{f}_{\mf{C}}(F):=\text{Attr}^f_{\mf{C}}\cap(X\times F).
\end{align*}

\subsection{$K$-theoretic stable envelopes}\label{subsection:_k_theoretic_stable_envelopes}

We recall the definition of $K$-theoretic stable envelopes for Nakajima quiver varieties. For details, see \cite{O15}\cite{OS22}.

Let $X:=\mc{M}_{(\mbf{v},\mbf{d})}^{\overline{Q}^f,\bm{\theta}}$ be a Nakajima quiver variety, with $G:=T\times T_{\mbf{d}}$ acting on $X$. Fix the following data:
\begin{itemize}
\item A subtorus $A\subset T_{\mbf{d}}$ contained in the kernel of $q$, together with a chamber $\mf{C}$ for the action of $A$. The chamber decomposes the normal directions to $X^A$ into attracting and repelling directions and determines the support $\text{Attr}^{f}_{\mf{C}}$.
\item A fractional line bundle $s\in\text{Pic}(X)\otimes\mbb{R}$ with a chosen lift to the common real character space, lying outside the wall set in Proposition \ref{wall-set:proposition}.
\item A polarisation $T^{1/2}$ of $TX$, that is,
    \begin{align}\label{polarisation-of-tangent-bundle}
    TX=T^{1/2}+ q^{-1}(T^{1/2})^{\vee}\in K_{G}(X)
    \end{align}
\end{itemize}
Denote by $T_+^{1/2}$, $T_-^{1/2}$, and $T_0^{1/2}=(T^{1/2})^A$ the positive, negative, and zero weight summands of $T^{1/2}$ with respect to a cocharacter in $\mf C$ separating the nonzero $A$-weights of both $T^{1/2}$ and $TX$ (using the refinement specified below in our comparisons), and set $T_{\neq0}^{1/2}=T_+^{1/2}+T_-^{1/2}$. When discussing categorical windows, we lift $T^{1/2}$ to the ambient representation stack, and we extend the coefficient ring by the required half-characters throughout. Since the repelling normal bundle $\mc{N}_-$ of a fixed component $F$ decomposes as $\mc{N}_-=T_-^{1/2}+q^{-1}(T_+^{1/2})^\vee$, the square root in the diagonal normalization below stands explicitly for $q^{-\operatorname{rk} T_+^{1/2}/2}(\det T_+^{1/2})^{-1}$.

By definition, the $K$-theoretic stable envelope is a $K$-theory class
\begin{align*}
\text{Stab}_{\mf{C},s,T^{1/2}}^{(\bm{\theta})}\in K_{G}(X\times X^A)
\end{align*}

supported on $\text{Attr}_{\mf{C}}^f$, along which the first projection to $X$ is proper. Indeed, let $\pi:X\to Y$ be the projective equivariant morphism to the affine quotient, choose a closed equivariant embedding $Y\hookrightarrow W$ into a finite-dimensional representation, and let $p_0$ denote projection onto the zero weight space of a generic chamber cocharacter. Because an existing limit preserves the zero-weight component, the closed relation $\pi(p)=p_0\pi(x)$ holds on the limit graph and is preserved under saturation. Thus $\text{Attr}_{\mf{C}}^f$ lies in the closed incidence variety in $X\times X^A$ cut out by this equality, which is proper over $X$ by base change of the proper composite $X^A\to Y\hookrightarrow W$ along $p_0\pi:X\to W$ (even though $p_0$ itself need not preserve $Y$). Consequently, convolution with this kernel induces a morphism
\begin{align*}
\text{Stab}_{\mf{C},s,T^{1/2}}^{(\bm{\theta})}:K_{G}(X^A)\rightarrow K_{G}(X)
\end{align*}

We write $\text{Stab}_{\mf{C},s}^{(\bm{\theta})}$ as an abbreviation for $\text{Stab}_{\mf{C},s,T^{1/2}}^{(\bm{\theta})}$. With $X^A=\sqcup_{\alpha}F_{\alpha}$ denoting the decomposition into connected components, the stable envelope satisfies the following conditions:
\begin{itemize}
\item The diagonal restriction is given by the structure sheaf of the attracting set, with the prescribed normalisation:
    \begin{align*}
    \text{Stab}_{\mf{C},s}^{(\bm{\theta})}|_{F\times F}
    =\Delta_{F,*}\left((-1)^{\operatorname{rk} T_+^{1/2}}
    \left(\frac{\det\mc{N}_-}{\det T_{\neq0}^{1/2}}\right)^{1/2}
    \lambda_{-1}(\mc{N}_-^{\vee})\right),\qquad F=F_\alpha.
    \end{align*}
Here $\Delta_F$ is the diagonal embedding and $\lambda_{-1}(V)=\sum_k(-1)^k[\wedge^k V]$.
\item The $A$-degree of the stable envelope satisfies the following bound for $F_{\beta}\leq F_{\alpha}$:
    \begin{align*}
    \text{deg}_{A}\text{Stab}_{\mf{C},s}|_{F_{\beta}\times F_{\alpha}}+\text{deg}_{A}s|_{F_{\alpha}}\subseteq\text{deg}_{A}\text{Stab}_{\mf{C},s}|_{F_{\beta}\times F_{\beta}}+\text{deg}_{A}s|_{F_{\beta}}.
    \end{align*}

Here $\text{deg}_{A}$ denotes the Newton polytope of the $A$-characters, computed before localization, using the decomposition into $A$-weight spaces on the fixed locus. A line bundle contributes its single weight, extended linearly to real slopes. For $F_{\beta}<F_{\alpha}$ the inclusion is required to be strict.
\end{itemize}

The stable envelope map becomes an isomorphism after localisation.
We determine the sign of the ample weights directly for our limit convention. For a two-block splitting and a cocharacter $\sigma\in\mf{C}$, put $F=\mc{M}_{\mbf{v}_1,\mbf{d}_1}^{\overline Q^f,\bm\theta}\times\mc{M}_{\mbf{v}_2,\mbf{d}_2}^{\overline Q^f,\bm\theta}$ and define
\begin{align}
\langle\bm{\theta}_{F},\sigma\rangle=(\mbf{v}_1\cdot\bm{\theta})\sigma_1+(\mbf{v}_2\cdot\bm{\theta})\sigma_2
\end{align}
where $\sigma_1,\sigma_2$ are the weights of $\sigma$ on the two framing summands. We denote the chamber $\sigma_2-\sigma_1>0$ by $+$, so $a=a_2/a_1\to0$. Thus increasing the first dimension vector decreases the numerical weight for a positive transfer. For the ample linearization of Section~\ref{sec:equivariant_k_theory_for_nakajima_quiver_varieties} we have
\begin{equation}
F_2<F_1\quad\Longrightarrow\quad\langle\bm{\theta}_{F_1},\sigma\rangle>\langle\bm{\theta}_{F_2},\sigma\rangle.
\end{equation}

Refining ties among these weights yields an ordering in which the restriction matrix is triangular (though the converse implication need not hold for incomparable components). After localization, the \emph{infinite slope} envelope is defined as the diagonal part:
\begin{equation}
\text{Stab}_{\mf{C},T^{1/2},\infty}^{(\bm{\theta})}|_{F_{\alpha}\times F_{\beta}}=
\begin{cases}
\text{Stab}_{\mf{C},s}^{(\bm\theta)}|_{F_\alpha\times F_\alpha}&\alpha=\beta,\\
0&\alpha\ne\beta.
\end{cases}
\end{equation}

\subsubsection{Construction of stable envelopes via nonabelian stable envelopes}

To relate normalized stable envelopes to categorical windows, we keep track separately of the slope of the normalized stable envelope and the centers of the ambient and fixed-locus windows, writing sums and differences of determinant lines in a character space additively throughout. We regard $s$ as a vector in $\mbb{R}^I$ via the identification $\mbb{R}^I\cong\text{Pic}(BG_{\mbf{v}})$.

On the tripled quotient stack $\mc{X}_{(\mbf{v},\mbf{d})}^{\tilde{Q}^f}=[\text{Rep}_{\tilde Q^f}(\mbf{v},\mbf{d})/G_{\mbf{v}}]$, each lift $\phi:A\to G_{\mbf{v}}$, up to conjugacy, defines a fixed-locus summand
\[
 (\mc{X}_{(\mbf{v},\mbf{d})}^{\tilde{Q}^f})^{A,\phi}
 =[\text{Rep}_{\tilde Q^f}(\mbf{v},\mbf{d})^{A,\phi}/G_{\mbf{v}}^{\phi(A)}],
 \qquad G_{\mbf{v}}^{\phi(A)}=Z_{G_{\mbf{v}}}(\phi(A)),
\]
where $A$ acts via $(\phi,\mathrm{id})$. Retaining only those summands that meet the stable open locus—whose centralizers decompose as products of gauge groups of weight spaces—we choose for this comparison an integral cocharacter $\sigma\in\mf C$ pairing nontrivially with every nonzero lifted $A$-weight of $\text{Rep}_{\tilde Q^f}(\mbf{v},\mbf{d})$, $\mf g_{\mbf v}$, and the chosen representation lift of $T^{1/2}$. Such a cocharacter exists by avoiding finitely many proper hyperplanes and clearing denominators. 

We fix the same cocharacter refinement on both sides and use $-\sigma$ for the opposite chamber. Then $\text{Rep}_{\tilde Q^f}(\mbf{v},\mbf{d})_{\sigma=0}=\text{Rep}_{\tilde Q^f}(\mbf{v},\mbf{d})^{A,\phi}$, and the parabolic subgroup $P_\phi\subset G_{\mbf{v}}$ preserving the descending gauge weight filtration has Levi factor $G_{\mbf v}^{\phi(A)}$. On this summand, the Hall functor $\mu_{\mf C}$ (distinct from the moment map) is defined as $p_*r^*$ along the correspondence
\[
 (\mc{X}_{(\mbf{v},\mbf{d})}^{\tilde{Q}^f})^{A,\phi}\ \xleftarrow{\ r\ }\ [\text{Rep}_{\tilde Q^f}(\mbf{v},\mbf{d})_{\sigma\geq0}/P_\phi]\ \xrightarrow{\ p\ }\ \mc{X}_{(\mbf{v},\mbf{d})}^{\tilde{Q}^f} .
\]
Here $r$ passes to the associated graded—a smooth morphism factoring as projection onto the zero weight space followed by the quotient from the parabolic to its Levi, with smooth unipotent kernel—while $p$ forgets the filtration and is proper via the closed incidence embedding over the flag variety $G_{\mbf{v}}/P_\phi$. Taking the limit along $\sigma$ shows by torus invariance that the two pullbacks of the potential agree on $[\text{Rep}_{\tilde Q^f}(\mbf{v},\mbf{d})_{\sigma\geq0}/P_\phi]$.

On the critical side, the ambient center and the center for a component $F$ of type $\phi$ are given by
\begin{equation}\label{centers-critical-stab}
 c=s-\tfrac12\det T^{1/2},\qquad
 c_F=c|_{G_{\mbf{v}}^{\phi(A)}}+\tfrac12\det\big((\text{Rep}_{\tilde Q^f}(\mbf{v},\mbf{d})-\mf{g}_{\mbf{v}})^{A,\phi\text{-repl}}\big),
\end{equation}
where the repelling part is taken with respect to the chosen refinement $\sigma$, and only the underlying gauge characters are retained in the window inequalities. We assume that these centers satisfy the hypotheses of Section~\ref{sec:equivariant_k_theory_for_nakajima_quiver_varieties} on every summand in use.
Using the window lifts of Section~\ref{sec:equivariant_k_theory_for_nakajima_quiver_varieties}, we define the bare critical column by the first equality below and establish the second within the graded theory (compare \cite[Theorem~5.5, (5.2)]{COZZ25}):
\begin{equation}\label{stable-envelope-from-non-abelian-stable-envelope}
 \text{Stab}^{(\bm\theta),(o)}_{\mf{C},c}|_F
   =j_{\bm\theta}^*\mu_{\mf{C}}\bm\Psi_{\bm\theta}^{c_F,A},
 \qquad
 \bm\Psi_{\bm\theta}^{c}\text{Stab}^{(\bm\theta),(o)}_{\mf{C},c}|_F
   =\mu_{\mf{C}}\bm\Psi_{\bm\theta}^{c_F,A}.
\end{equation}
Here $|_F$ denotes restriction to the input column $F$.

On $T^*\text{Rep}_{Q}(\mbf{v},\mbf{d})^{\bm{\theta}-s}/G_{\mbf{v}}$ the equation bundle is the associated bundle $q^{-1}\mf{g}_{\mbf{v}}$. Taking $X=\mu^{-1}(0)^{\bm{\theta}-s}/G_{\mbf{v}}$ with the zero fiber map $(q^{-1}\mf{g}_{\mbf{v}})^\vee|_X\to0$, the restricted section vanishes and the two derived zero loci coincide because $\mu$ is regular along $X$, with normal bundle $(q^{-1}\mf{g}_{\mbf{v}})|_X$ dual to the kernel. On each fixed component the same regularity follows by taking weight zero in the surjective differential. In \cite[Theorem~6.11]{COZZ25}, the bare-slope shift is $\tfrac12\det(q^{-1}\mf{g}_{\mbf{v}})$, and with trivial initial normalizer the factor prescribed there is
\[
 D_{\mf{C}}|_F=(-1)^{\operatorname{rk}(q^{-1}\mf{g}_{\mbf{v}})_+}\det(q^{-1}\mf{g}_{\mbf{v}})_+,
\]
where $(q^{-1}\mf{g}_{\mbf{v}})_+$ denotes the attracting subbundle of $(q^{-1}\mf{g}_{\mbf{v}})|_F$. Denote the reduction isomorphisms from ordinary to graded critical groups by $\delta_K,\delta_K^A$. The required graded counterpart of \cite[(6.17)]{COZZ25} is
\begin{equation}\label{stable-envelope-from-non-abelian-stable-envelope-in-the-Nakajima-settings}
 \delta_K^{-1}\text{Stab}^{(\bm\theta),(o)}_{\mf{C},c}\delta_K^A
   =\text{Stab}^{\rm bare,red}_{\mf{C},c}\,D_{\mf{C}}.
\end{equation}
Here $\text{Stab}^{\rm bare,red}_{\mf C,c}$ denotes the ordinary stable envelope of the reduced variety in the bare convention of \cite[Definition~3.10 and Remark~3.15]{COZZ25}, with no normalizing line. Equivalently, it is the ordinary polarized stable envelope at $s=c+\tfrac12\det T^{1/2}$ precomposed with $\mc E_{\mf C}^{-1}$. Thus \eqref{stable-envelope-from-non-abelian-stable-envelope-in-the-Nakajima-settings} constrains the full map, including its off-diagonal blocks. Consequently, the normalized stable envelope used throughout this paper is given by
\begin{equation}\label{stable-envelope-fitting-this-paper}
\begin{aligned}
 \text{Stab}_{\mf{C},s,T^{1/2}}^{(\bm\theta)}
 &=\delta_K^{-1}\text{Stab}^{(\bm\theta),(o)}_{\mf{C},c}\delta_K^A\, D_{\mf{C}}^{-1}\mc{E}_{\mf{C}},\\
 \mc{E}_{\mf{C}}|_F&=(-1)^{\operatorname{rk}T_+^{1/2}}
 \left(\frac{\det\mc{N}_-}{\det T_{\neq0}^{1/2}}\right)^{1/2},
 \qquad c_F^{\rm red}=s|_F-\tfrac12\det T_0^{1/2} .
\end{aligned}
\end{equation}
In $c_F^{\rm red}$ the restriction is the character of the centralizer $G_{\mbf{v}}^{\phi(A)}$. For the standard quiver polarization, $T_0^{1/2}$ is the sum of the polarizations on the individual fixed factors, so $c_F^{\rm red}$ gives their respective ambient centers.

To check the slope sign, in row $i$ and column $j$ the $A$-weight shift of the bare Euler polytope in \cite[Definition~3.10 and Remark~3.15]{COZZ25} becomes, after multiplying column $j$ by $\mc{E}_{\mf{C}}$,
\[
\begin{aligned}
 &\operatorname{wt}_A(c|_{F_i}-c|_{F_j})
 +\tfrac12\operatorname{wt}_A(\det\mc{N}_{-,i}-\det\mc{N}_{-,j})
 +\tfrac12\operatorname{wt}_A(\det\mc{N}_{-,j}-\det(T^{1/2}|_{F_j}))\\
 &\qquad=\operatorname{wt}_A(s|_{F_i}-s|_{F_j})
 +\tfrac12\operatorname{wt}_A(\det\mc{N}_{-,i}-\det(T^{1/2}|_{F_i})),
\end{aligned}
\]
which reproduces the normalized degree bound. For the fixed-locus window we choose a polarization lift satisfying
\[
 T^*\text{Rep}_{Q}(\mbf v,\mbf d)-\mf g_{\mbf v}-q^{-1}\mf g_{\mbf v}^\vee=T^{1/2}+q^{-1}(T^{1/2})^\vee
\]
in the equivariant representation ring prior to descent (for example, $T^{1/2}=\text{Rep}_Q(\mbf v,\mbf d)-\mf g_{\mbf v}$ satisfies this by the arrow and framing weights). Using the left-hand side as the lift of $TX$ when taking determinants, we have $(\text{Rep}_{\tilde Q^f}(\mbf{v},\mbf{d})-\mf{g}_{\mbf{v}})|_X=TX+(q^{-1}\mf{g}_{\mbf{v}})|_X+(q^{-1}\mf{g}_{\mbf{v}})^\vee|_X$, while both $\det(q^{-1}\mf{g}_{\mbf{v}})$ and $\det(q^{-1}\mf{g}_{\mbf{v}})_0$ have trivial centralizer character. Taking the repelling determinant in \eqref{centers-critical-stab} therefore gives, in gauge characters,
\begin{equation}\label{fixed-center-difference}
 c_F-c_F^{\rm red}
 =\tfrac12(\det\mc{N}_--\det T_{\neq0}^{1/2})-\det(q^{-1}\mf{g}_{\mbf{v}})_+
 =-\det T_+^{1/2}-\det(q^{-1}\mf{g}_{\mbf{v}})_+
 =\operatorname{wt}_{\rm gauge}((D_{\mf{C}}^{-1}\mc{E}_{\mf{C}})|_F),
\end{equation}
where $\operatorname{wt}_{\rm gauge}((D_{\mf{C}}^{-1}\mc{E}_{\mf{C}})|_F)$ records the underlying gauge weight of $(D_{\mf C}^{-1}\mc E_{\mf C})|_F$ (ignoring the sign of the normalizer), showing that the two fixed-locus centers differ by an integral character.

Stable envelopes satisfy the factorisation property known as the triangle lemma \cite{O15}. For a subtorus $A'\subset A$ with compatible chambers (the $A'$-chamber lies in the closure of the $A$-chamber), the induced quotient chamber, restricted slopes and fixed parts of the polarization, the following diagram commutes:
\begin{equation}\label{triangle-lemma}
\begin{tikzcd}
K_{G}(X^A)\arrow[rr,"\text{Stab}_{\mf{C}_A,s}"description]\arrow[dr,"\text{Stab}_{\mf{C}_{A/A'},s}"description]&&K_{G}(X)\\
&K_{G}(X^{A'})\arrow[ur,"\text{Stab}_{\mf{C}_{A'},s}"description]&
\end{tikzcd}.
\end{equation}

For the ordered splitting $\mbf{d}=a_1\mbf{d}_1+a_2\mbf{d}_2$ with $a=a_2/a_1$, suppose a nonzero block $\text{Stab}_{\mf{C},\mbf{m}}^{(\bm{\theta})}|_{F_{\beta}\times F_{\alpha}}$ at slope $\mbf{m}$ transfers $(\mbf{v}_1,\mbf{v}_2)$ to $(\mbf{v}_1+\mbf{l},\mbf{v}_2-\mbf{l})$. Since the $a$-weight of the slope changes by $-\mbf{m}\cdot\mbf{l}$, the degree bound gives
\begin{equation}
\begin{aligned}
 \min\deg_a\text{Stab}_{\mf{C},\mbf{m}}^{(\bm{\theta})}|_{F_{\beta}\times F_{\alpha}}
 &\geq\min\deg_a\text{Stab}_{\mf{C},\mbf{m}}^{(\bm{\theta})}|_{F_{\beta}\times F_{\beta}}-\mbf{m}\cdot\mbf{l},\\
 \max\deg_a\text{Stab}_{\mf{C},\mbf{m}}^{(\bm{\theta})}|_{F_{\beta}\times F_{\alpha}}
 &\leq\max\deg_a\text{Stab}_{\mf{C},\mbf{m}}^{(\bm{\theta})}|_{F_{\beta}\times F_{\beta}}-\mbf{m}\cdot\mbf{l}.
\end{aligned}
\end{equation}

\subsection{Geometric quantum loop groups and wall subalgebras}\label{subsection:maulik_okounkov_quantum_algebra_and_wall_subalgebras}

Consider the quiver variety $\mc{M}_{(\mbf{v},\mbf{d})}^{\overline{Q}^f,\bm{\theta}}$. Choose a framing torus $\sigma:A\rightarrow T_{\mbf{d}}$ and a chamber $\mf{C}$ with framing decomposition
\begin{align*}
\mbf{d}=a_1\mbf{d}_1+\cdots+a_k\mbf{d}_k.
\end{align*}

The fixed locus is then
\begin{align*}
(\mc{M}_{(\mbf{v},\mbf{d})}^{\overline{Q}^f,\bm{\theta}})^{\sigma}=\bigsqcup_{\mbf{v}_1+\cdots+\mbf{v}_k=\mbf{v}}\mc{M}_{(\mbf{v}_1,\mbf{d}_1)}^{\overline{Q}^f,\bm{\theta}}\times\cdots\times \mc{M}_{(\mbf{v}_k,\mbf{d}_k)}^{\overline{Q}^f,\bm{\theta}}.
\end{align*}

We work over $\mbb{K}=\operatorname{Frac}(K_T(pt))(q^{1/2})$, adjoining any further required half-characters and treating framing characters as independent variables. Whenever internal auxiliary framing parameters appear, we adjoin them to $\mbb K$ as independent scalars distinct from both the quantum framing variables and the overall auxiliary scale, using the same scalar extension on both sides. Setting
\[
 K(\mbf{d})=\bigoplus_{\mbf{v}\in\mbb{N}^I}K(\mbf{v},\mbf{d}),\qquad
 K(\mbf{v},\mbf{d})=K_{T\times T_{\mbf{d}}}(\mc{M}^{\overline Q^f,\bm\theta}_{(\mbf{v},\mbf{d})})_{\rm loc},
\]
we extend all tensor factors to the common field of framing characters, assuming the localized external product isomorphism on every fixed locus and finite-dimensionality of each localized homogeneous summand $K(\mbf v,\mbf d)$. 

With these conventions, the stable envelope $\text{Stab}_{\mf{C},s}^{(\bm{\theta})}$ induces a map
\begin{align*}
\text{Stab}_{\mf{C},s}^{(\bm{\theta})}:K(\mbf{d}_1)\otimes\cdots\otimes K(\mbf{d}_k)\rightarrow K(\mbf{d}_1+\cdots+\mbf{d}_k).
\end{align*}

The $K$-theoretic stable envelope defines the geometric $R$-matrix
\begin{align}\label{geometric-R-matrix-definition}
\mc{R}^{s,(\bm{\theta})}_{\mf{C}_1,\mf{C}_2}:=(\text{Stab}_{\mf{C}_1,s}^{(\bm{\theta})})^{-1}\circ\text{Stab}_{\mf{C}_2,s}^{(\bm{\theta})}:K(\mbf{d}_1)\otimes\cdots\otimes K(\mbf{d}_k)\rightarrow K(\mbf{d}_1)\otimes\cdots\otimes K(\mbf{d}_k).
\end{align}
We write $\mc{R}_{\mf{C}}^{s,(\bm{\theta})}:=\mc{R}_{-\mf{C},\mf{C}}^s$. The triangle lemma \eqref{triangle-lemma} gives a factorisation of the geometric $R$-matrix into pairwise factors. Choose a reduced sequence of adjacent crossings from $\mf{C}$ to $-\mf{C}$ and apply the factors in crossing order, the first acting on the right.
\begin{align}\label{abstract-decomposition}
\mc{R}^{s,(\bm{\theta})}_{\mf{C}}=\prod_{1\leq i<j\leq k}\mc{R}^s_{\mf{C}_{ij}}(\frac{a_j}{a_i}),\qquad \mc{R}^{s,(\bm{\theta})}_{\mf{C}_{ij}}(\frac{a_j}{a_i}):K(\mbf{d}_i)\otimes K(\mbf{d}_j)\rightarrow K(\mbf{d}_i)\otimes K(\mbf{d}_j).
\end{align}

Each factor $\mc{R}^{s}_{\mf{C}_{ij}}(a)$ satisfies the trigonometric Yang-Baxter equation with spectral parameters:
\begin{align}\label{Yang-Baxter-equation}
\mc{R}^{s,(\bm{\theta})}_{\mf{C}_{12}}(\frac{a_2}{a_1})\mc{R}^{s,(\bm{\theta})}_{\mf{C}_{13}}(\frac{a_3}{a_1})\mc{R}^{s,(\bm{\theta})}_{\mf{C}_{23}}(\frac{a_3}{a_2})=\mc{R}^{s,(\bm{\theta})}_{\mf{C}_{23}}(\frac{a_3}{a_2})\mc{R}^{s,(\bm{\theta})}_{\mf{C}_{13}}(\frac{a_3}{a_1})\mc{R}^{s,(\bm{\theta})}_{\mf{C}_{12}}(\frac{a_2}{a_1}).
\end{align}

In representation-theoretic notation, let $V_{i}(a_i)$ denote the module of type $K(\mbf{d}_i)$ defined above, with spectral parameter $a_i$. Formula \eqref{abstract-decomposition} becomes
\begin{align*}
\mc{R}^{s,(\bm{\theta})}_{\bigotimes^{\rightarrow}_{i\in I}V_i(a_i),\bigotimes^{\rightarrow}_{j\in J}V_j(a_j)}=\prod_{i\in I}^{\rightarrow}\prod_{j\in J}^{\leftarrow}\mc{R}^{s,(\bm{\theta})}_{V_i,V_j}(\frac{a_j}{a_i}).
\end{align*}

For $V_i^*$ use the restricted left dual, the direct sum of the duals of the homogeneous pieces, with opposite degrees. Write $*_{k}$ for transpose on the indicated leg. In a compatible left-dual realization with the required inverses, use
\[
 \mc R_{V_1^*,V_2}=(\mc R_{V_1,V_2}^{-1})^{*_{1}},
 \qquad \mc R_{V_1,V_2^*}=(\mc R_{V_1,V_2}^{*_{2}})^{-1},
 \qquad \mc R_{V_1^*,V_2^*}=\mc R_{V_1,V_2}^{*_{12}}.
\]
Indeed, the first-leg antipode identity for the dual auxiliary space requires $(\mc R_{V_1,V_2^*})^{-1}=(\mc R_{V_1,V_2}^{*_{12}})^{*_{1}}=\mc R_{V_1,V_2}^{*_{2}}$. Compare the dual formulas in \cite[\S3.1.2]{OS22} with this choice of left dual on both legs. Because partial transposition on a single leg need not commute with inversion, we invoke these dual formulas only where the displayed matrices and their inverses preserve the stated grading and admit well-defined compositions.

\begin{defn}\label{def:localized-loop}
The geometric quantum loop group $U_{q}^{(\bm{\theta})}(\hat{\mf{g}}_{Q})$ is the $\mbb{K}$-subalgebra of $\prod_{\mbf{d}}\text{End}(K(\mbf{d}))$ generated by the two sets of Laurent coefficients of auxiliary matrix elements of $\mc{R}^{s,(\bm\theta)}_{\mf{C}}$ described below. We write $U_q^{(\bm\theta),\geq s}$ and $U_q^{(\bm\theta),\leq s}$ for the subalgebras generated separately at spectral ratio $0$ and $\infty$, respectively.
\end{defn}

More explicitly, let $V_0$ be an auxiliary space chosen from the ordinary modules and their finite tensor products (allowing repetitions). For any auxiliary space $V_0$, we denote by $V_0^\vee$ the restricted space of covectors supported on finitely many tuples of individual degrees, and impose the same finite-support condition on vectors in $V_0$. Acting on a representation $V$, for $u=a_0/a$, $\mbf{x}\in V_0$, $\mbf{y}\in V_0^\vee$, and $m=\mbf{x}\otimes\mbf{y}$, we extract the generators
\begin{equation}\label{matrix-coefficients-geometric-loop-groups}
 [a_0^l]_{\epsilon}
 \operatorname{Tr}_{V_0}\big((1\otimes m)\mc{R}_{V,V_0}^{s,(\bm\theta)}(u)\big)
 =[a_0^l]_{\epsilon}\langle\mbf{y},\mc{R}_{V,V_0}^{s,(\bm\theta)}(u)\mbf{x}\rangle,
 \qquad l\in\mbb{Z},\quad\epsilon=0,\infty .
\end{equation}
Here the Laurent expansions in \eqref{matrix-coefficients-geometric-loop-groups} at $\epsilon=0$ and $\epsilon=\infty$ are taken separately in the overall auxiliary scale $a_0$ alone, uniformly in $V$, so that each rational matrix element generates two families of coefficients. 

Although we suppress the fixed slope $s$ from the notation $U_q^{(\bm\theta)}(\hat{\mf g}_Q)$, we do not infer slope independence for choices of coefficient family outside the setting of Proposition~3 of \cite{OS22}.

Fix a generic slope $s$. In a two-block splitting, the coproduct acts by
\begin{equation}\label{coproduct-geometric}
 \Delta_s^{(\bm\theta)}(b)|_{K(\mbf{d}_1)\otimes K(\mbf{d}_2)}
   = (\text{Stab}_{\mf{C},s}^{(\bm\theta)})^{-1}\, b|_{K(\mbf{d}_1+\mbf{d}_2)}\, \text{Stab}_{\mf{C},s}^{(\bm\theta)}.
\end{equation}

We distinguish this bare coefficient algebra from a Hopf-algebra realization. Wherever Hopf operations are used below, we assume that the representation family admits a compatible realization as in \cite[\S3.3.1]{OS22} with the indicated tensor products and restricted left duals, such that all relations survive evaluation on duals and the antipode $S_s$ and counit $\epsilon$ act via
\[
 \rho_V(S_s b)=(\rho_{V^*}(b))^{\mathsf t},\qquad
 \epsilon(b)=\rho_{K(\mbf 0)}(b)\in\mbb K,
\]
where $K(\mbf 0)$ is the trivial module and the transpose is taken with respect to restricted biduality. For any matrix coefficient with auxiliary factor $W$ (including permitted duals), the two antipode identities then amount by the inverse formula above to multiplying $\mc R_{V,W}$ on either side by $(\mc R_{V^*,W})^{*_{1}}$. 

Since $\mc{M}^{\overline{Q}^f,\bm{\theta}}_{(0,\mbf{d})}$ is a point, we denote its unit class in $K_{\mbf{0},\mbf{d}}$ by $v_{\varnothing}$ and call it the \textbf{vacuum vector}. On ordinary tensor spaces the two block orders give the identities
\begin{equation}
    (\Delta_s^{(\bm{\theta})}\otimes1)\mc{R}^{s,(\bm{\theta)}}=\mc{R}^{s,(\bm{\theta)}}_{13}\mc{R}^{s,(\bm{\theta)}}_{23},\qquad(1\otimes\Delta_s^{(\bm{\theta})})\mc{R}^{s,(\bm{\theta)}}=\mc{R}^{s,(\bm{\theta)}}_{13}\mc{R}^{s,(\bm{\theta)}}_{12}
\end{equation}

On representations, define the infinite-slope action by $\Delta_\infty^{(\bm\theta)}(b)=(\text{Stab}_{\mf C,\infty}^{(\bm\theta)})^{-1}b\,\text{Stab}_{\mf C,\infty}^{(\bm\theta)}$, and define $\mc R^{\infty,(\bm\theta)}$ via \eqref{geometric-R-matrix-definition} using these diagonal envelopes. For the block-compatible polarizations used here each moving term is indexed by a pair of blocks. The determinant and exterior Euler factors multiply over these pairs. Grouping a triple into two blocks in either order therefore gives the evaluated identities
\begin{equation}\label{infinite-slope-quasi-triangularity}
    (\Delta_{\infty}^{(\bm{\theta})}\otimes1)\mc{R}^{\infty,(\bm{\theta)}}=\mc{R}^{\infty,(\bm{\theta)}}_{13}\mc{R}^{\infty,(\bm{\theta)}}_{23},\qquad(1\otimes\Delta_{\infty}^{(\bm{\theta})})\mc{R}^{\infty,(\bm{\theta)}}=\mc{R}^{\infty,(\bm{\theta)}}_{13}\mc{R}^{\infty,(\bm{\theta)}}_{12}
\end{equation}
We denote by $U_q^{\pm,(\bm\theta)}(\mf g_\infty)$ the Cartan coefficient algebras generated by the entries of $\mc R^{\infty,(\bm\theta)}$ as in \eqref{matrix-coefficients-geometric-loop-groups} via expansions at $0$ and $\infty$, respectively. These are defined directly as operator algebras on representations, and no inclusion of these full families inside the fixed-slope algebra $U_q^{(\bm\theta)}(\hat{\mf g}_Q)$ is needed below.

\subsubsection{\textbf{Wall subalgebra}}

For a fixed quiver variety and torus the possible changes of the stable envelope can be described in the common real character space.

\begin{prop}[{\cite[\S2.2]{OS22}}]\label{wall-set:proposition}
The stable envelope is locally constant on the complement of a locally finite arrangement of candidate hyperplanes
\[
 \bigcup_{\alpha\in\mc{D}_X}\ \bigcup_{n\in\mbb{Z}}
 w_{\alpha,n},\qquad
 w_{\alpha,n}=\{s\in\mbb{R}^I\mid\langle s,\alpha\rangle=n\}.
\]
For an effective two-block split take the nonzero differences of first dimension vectors of comparable components, oriented to pair positively with $\bm\theta$. 

\end{prop}

Coincident hyperplanes are counted once, and a candidate hyperplane counts as an actual wall only when the stable envelope undergoes a nonidentity transition across the chosen face (in particular, a trivial torus action produces no jumps). We write $w(\mbf{v},\mbf{d})$ for the resulting wall set and $w(\mbf{d})=\bigcup_{\mbf{v}} w(\mbf{v},\mbf{d})$, interpreting this union on finite degree truncations so that local finiteness of the unbounded union is never needed. For the two-block comparisons below, we write a wall as $w=(\alpha,n)$ using an oriented defining degree and an integer, and let $\alpha_w$ denote the primitive lattice normal oriented by $\langle\bm\theta,\alpha_w\rangle>0$ (whose affine level may be rational).

Fix the chamber $\sigma$ given by $a=a_2/a_1\to0$ for $\mbf{d}=a_1\mbf{d}_1+a_2\mbf{d}_2$. Choose generic slopes $s,s'$ separated by a single transverse crossing of a face of $w$. Define the wall $R$-matrix by
\begin{equation}\label{wall-R-matrix-definition}
 R_w^{\pm,(\bm\theta)}
  =(\text{Stab}_{\pm\sigma,s'}^{(\bm\theta)})^{-1}
       \text{Stab}_{\pm\sigma,s}^{(\bm\theta)}
 \ \in\ \text{End}\left(\bigoplus_{\mbf{v}_1+\mbf{v}_2=\mbf{v}}
    K(\mbf{v}_1,\mbf{d}_1)\otimes K(\mbf{v}_2,\mbf{d}_2)\right).
\end{equation}
Here we assume $\langle s'-s,\alpha_w\rangle>0$, with the orientation just specified. The ordering of $s$ and $s'$ distinguishes the wall $R$-matrix from its inverse.

The two matrices are respectively upper and lower unitriangular in the ordering of \cite[\S2.3.4]{OS22}. Put $\Gamma_{\bm\theta}=\{\mbf{n}\in\mbb{Z}^I\mid\bm\theta\cdot\mbf{n}>0\}$. Writing $R_w^\pm=\mathrm{Id}+\sum_{\mbf{n}\in\Gamma_{\bm\theta}} R_{w,\pm\mbf{n}}^\pm$, we have
\begin{align}\label{triangular-rule}
 R_{w,\pm\mbf{n}}^{\pm}:
 K(\mbf{v}_1,\mbf{d}_1)\otimes K(\mbf{v}_2,\mbf{d}_2)
 \longrightarrow K(\mbf{v}_1\pm\mbf{n},\mbf{d}_1)\otimes K(\mbf{v}_2\mp\mbf{n},\mbf{d}_2).
\end{align}
Only nonzero transfers between existing components are included.

Let $q^{\Omega}:K_{T\times T_{\mbf{d}}}(X^A)\rightarrow K_{T\times T_{\mbf{d}}}(X^A)$ be the operator defined by $\Omega|_F=\frac{1}{4}\text{codim}(F,X)$ on each component $F$. For triples use the same face and adjacent slopes for the three pairs on the total degrees tested, permitting identity transitions on pairs without a jump. In these conventions \cite[Theorem~3]{OS22} gives that both $q^{\Omega}R_{w}^{\pm,(\bm{\theta})}$ and $R_{w}^{\pm,(\bm{\theta})}q^{\Omega}$ satisfy the Yang-Baxter equation:
\begin{equation}\label{Yang-Baxter-equation-for-wall-R-matrices}
\begin{aligned}
&(q^{\Omega}R_{w}^{\pm,(\bm{\theta})})_{12}(q^{\Omega}R_{w}^{\pm,(\bm{\theta})})_{13}(q^{\Omega}R_{w}^{\pm,(\bm{\theta})})_{23}=(q^{\Omega}R_{w}^{\pm,(\bm{\theta})})_{23}(q^{\Omega}R_{w}^{\pm,(\bm{\theta})})_{13}(q^{\Omega}R_{w}^{\pm,(\bm{\theta})})_{12}\\
&(R_{w}^{\pm,(\bm{\theta})}q^{\Omega})_{12}(R_{w}^{\pm,(\bm{\theta})}q^{\Omega})_{13}(R_{w}^{\pm,(\bm{\theta})}q^{\Omega})_{23}=(R_{w}^{\pm,(\bm{\theta})}q^{\Omega})_{23}(R_{w}^{\pm,(\bm{\theta})}q^{\Omega})_{13}(R_{w}^{\pm,(\bm{\theta})}q^{\Omega})_{12}.
\end{aligned}
\end{equation}

For $\mbf{m}$ on the chosen face of $w$, the monomiality theorem of \cite[\S2.2]{OS22} gives
\begin{align}\label{monomiality-for-wall-R-matrices}
 R_w^{\pm,(\bm\theta)}|_{F_2\times F_1}=
 \begin{cases}
 \mathrm{Id}& F_1=F_2,\\
 C_{21}^{\pm}a^{-\langle\mbf{m},\mbf{v}_1(F_2)-\mbf{v}_1(F_1)\rangle}
       &\text{for an allowed nonzero block},\\
 0&\text{otherwise}.
 \end{cases}
\end{align}
Here $C_{21}^{\pm}:K(F_1)\to K(F_2)$ is independent of $a$, and $\mbf{v}_1(F)$ is the first dimension vector at $F$. In a nonzero off-diagonal block the difference is $\pm k\alpha_w$ for $k>0$ and the exponent is integral. Interchanging the spectral ratio with its reciprocal reverses the exponent.

For the bare wall factors take ordinary auxiliary modules with the coefficient conventions of \eqref{matrix-coefficients-geometric-loop-groups}. Take $m$ a finite sum of rank-one operators from the restricted dual. We put the auxiliary space on the \emph{second} leg, so the positive half acts by increasing the first dimension vector in the $\bm\theta$-ordering. Define the \textbf{positive half of the wall subalgebra} $U_q^{+,(\bm\theta)}(\mf{g}_w)$ as the $\mbb{K}$-algebra generated by
\begin{align}\label{positive-wall-generators}
\text{Tr}_{V_0}((1\otimes m)(R^{+,(\bm{\theta})}_{w})_{V,V_0}|_{a_0=1})\in\text{End}(V).
\end{align}
Equivalently, it is generated by the matrix coefficients
\begin{align*}
\langle\mbf{y}|R^{+,(\bm{\theta})}_{w}|\mbf{x}\rangle,\qquad\forall\mbf{x}\in V_0,\mbf{y}\in V_0^{\vee}.
\end{align*}

Similarly, the \textbf{negative half of the wall subalgebra} $U_{q}^{-,(\bm{\theta})}(\mf{g}_{w})$ is generated by the operators
\begin{align}\label{negative-wall-generators}
\text{Tr}_{V_0}((1\otimes m)(R^{-,(\bm{\theta})}_{w})_{V,V_0}|_{a_0=1})\in\text{End}(V),
\end{align}
or, equivalently, by the matrix coefficients
\begin{align*}
\langle\mbf{y}|R^{-,(\bm{\theta})}_{w}|\mbf{x}\rangle,\qquad\forall\mbf{x}\in V_0,\mbf{y}\in V_0^{\vee}.
\end{align*}

The specialization $a_0=1$ removes the auxiliary monomial of \eqref{monomiality-for-wall-R-matrices}. For the coefficient of a transfer $\pm\mbf{n}$ in the first factor one uses an auxiliary operator $m:K(\mbf{v}_0,\mbf{d}_0)\to K(\mbf{v}_0\pm\mbf{n},\mbf{d}_0)$, as follows from conservation of the sum of dimension vectors.

For each nonzero homogeneous auxiliary space, adjoining the invertible Cartan operator obtained by pairing $q^\Omega$ on that space with a basis vector and its dual—together with its inverse—yields the enlarged half-subalgebras $U_q^{\geq(\leq),(\bm\theta)}(\mf g_w)$, which together generate the full wall coefficient algebra over $\mbb K$. 

The grading of $U_{q}^{(\bm{\theta})}(\mf{g}_w)$ is given by
\begin{align*}
U_{q}^{\pm,(\bm{\theta})}(\mf{g}_w)=\bigoplus_{\mbf{n}\in\Gamma_{\bm\theta}\cup\{0\}}U_{q}^{\pm,(\bm{\theta})}(\mf{g}_{w})_{\pm\mbf{n}}
\end{align*}
where a homogeneous operator in degree $\pm\mbf{n}$ maps $K(\mbf{v},\mbf{d})$ to $K(\mbf{v}\pm\mbf{n},\mbf{d})$.

Whenever wall Hopf operations are invoked below, we assume the compatible realized Hopf structure $(\Delta_w,S_w,\epsilon_w)$ of \cite[\S3.3.2]{OS22}—which is not supplied by the bare coefficient presentation alone—with the prescribed duals and well-defined normally ordered contractions. When the hypotheses of \cite[Proposition~6]{OS22} hold in this realization (in particular, when the factorization at infinity begins with $R_w^+$ on the far right under matching conventions), the wall coproduct coincides with the restriction of the slope coproduct. Otherwise, we impose this compatibility explicitly wherever used, so that
\begin{align}\label{quasi-triangular-property}
(\Delta_{s}^{(\bm{\theta})}\otimes1)q^{\Omega}R^{+,(\bm{\theta})}_{w}=(q^{\Omega}R^{+,(\bm{\theta})}_{w})_{13}(q^{\Omega}R^{+,(\bm{\theta})}_{w})_{23},\qquad(1\otimes\Delta_{s}^{(\bm{\theta})})q^{\Omega}R^{+,(\bm{\theta})}_{w}=(q^{\Omega}R^{+,\bm{\theta}}_{w})_{13}(q^{\Omega}R^{+,\bm{\theta}}_{w})_{12}
\end{align}

\subsection{Factorisation of the geometric $R$-matrix}\label{subsection:factorisation_of_geometric_r_matrices_and_integral_maulik_okounkov_quantum_affine_algebras}
In this subsection we review the factorization of the geometric $R$-matrix in terms of the ordered product of wall $R$-matrices in \cite{OS22}.

Consider a decomposition of the framing spaces as $W=W_1\oplus W_2$, with dimension vectors $\mbf{d}_1$ and $\mbf{d}_2$. Choose a cocharacter $\sigma:\mbb{C}^*\rightarrow T_{\mbf{d}}$ corresponding to $\mbf{d}=a_1\mbf{d}_1+a_2\mbf{d}_2$. Then
\begin{align}
 K_{T\times T_{\mbf{d}}}((\mc{M}_{\mbf{d}}^{\overline Q^f,\bm\theta})^\sigma)_{\rm loc}
 \cong K(\mbf{d}_1)\otimes K(\mbf{d}_2).
\end{align}
Set $a=a_2/a_1$. The two chambers correspond to $a\rightarrow0$ and $a\rightarrow\infty$ and are denoted by $+$ and $-$, respectively. For a slope $s$, they give the stable envelopes
\begin{align}
\text{Stab}_{\pm\sigma,s}^{(\bm\theta)}:K(\mbf{d}_1)\otimes K(\mbf{d}_2)\longrightarrow K(\mbf{d}_1+\mbf{d}_2).
\end{align}

\subsubsection{KT-type factorisation for the geometric $R$-matrix}\label{subsubsection:factorisation_of_geometric_r_matrices_and_integral_maulik_okounkov_quantum_affine_algebras}
Choose a generic directed line through $s$ in an ample direction, transverse to the relevant walls, in a fixed degree truncation. For an empty candidate arrangement use empty products and the limiting argument below. Otherwise index its successive alcoves by points $s_i$, with $s_0=s$, in increasing order, and write $w_i$ for the wall separating $s_i$ and $s_{i+1}$, so that $R_{w_i}^{\pm,(\bm\theta)}=(\text{Stab}_{\pm\sigma,s_{i+1}}^{(\bm\theta)})^{-1}\text{Stab}_{\pm\sigma,s_i}^{(\bm\theta)}$. Telescoping gives, for $N>0$,
\begin{equation}\label{factorisation-stable-envelopes-negative}
 \text{Stab}_{\pm\sigma,s_0}^{(\bm\theta)}
 =\text{Stab}_{\pm\sigma,s_{-N}}^{(\bm\theta)}(R_{w_{-N}}^{\pm,(\bm\theta)})^{-1}\cdots(R_{w_{-1}}^{\pm,(\bm\theta)})^{-1},
\end{equation}
\begin{equation}\label{factorisation-stable-envelopes-positive}
 \text{Stab}_{\pm\sigma,s_0}^{(\bm\theta)}
 =\text{Stab}_{\pm\sigma,s_N}^{(\bm\theta)}R_{w_{N-1}}^{\pm,(\bm\theta)}\cdots R_{w_0}^{\pm,(\bm\theta)} .
\end{equation}
We use the positive ample direction for $+\infty$ and its opposite for $-\infty$. An arrow pointing left places larger indices on the left, and one pointing right places them on the right.

The notation $R_{w}^{\pm,(\bm{\theta})}$ does not mean that the operator depends only on $w$. The dependence on the adjacent slopes is suppressed for simplicity.

Apply \eqref{factorisation-stable-envelopes-negative} to $\text{Stab}_{-\sigma,s_0}^{(\bm\theta)}$ and \eqref{factorisation-stable-envelopes-positive} to $\text{Stab}_{+\sigma,s_0}^{(\bm\theta)}$ at $a=\infty$, and reverse the choices at $a=0$. By \cite[(28)--(29)]{OS22}, the resulting factorizations of $(\text{Stab}_{-\sigma,s_0}^{(\bm\theta)})^{-1}\text{Stab}_{+\sigma,s_0}^{(\bm\theta)}$ are
\begin{equation}\label{factorisation-geometry}
\begin{aligned}
 \mc{R}^{s,(\bm\theta)}(a)
 &=\prod_{i<0}^{\leftarrow}R_{w_i}^{-,(\bm\theta)}
 \cdot\mc{R}^{\infty,(\bm\theta)}
 \cdot\prod_{i\geq0}^{\leftarrow}R_{w_i}^{+,(\bm\theta)}
 &&(a\to\infty),\\
 \mc{R}^{s,(\bm\theta)}(a)
 &=\prod_{i\geq0}^{\rightarrow}(R_{w_i}^{-,(\bm\theta)})^{-1}
 \cdot\mc{R}^{\infty,(\bm\theta)}
 \cdot\prod_{i<0}^{\rightarrow}(R_{w_i}^{+,(\bm\theta)})^{-1}
 &&(a\to0),
\end{aligned}
\end{equation}
with infinite-slope $R$-matrix
\begin{equation}\label{infinite-slope-R-matrix}
 \mc{R}^{\infty,(\bm\theta)}
 =(\text{Stab}_{-\sigma,\infty}^{(\bm\theta)})^{-1}\text{Stab}_{+\sigma,\infty}^{(\bm\theta)},
 \qquad
 \mc{R}^{\infty,(\bm\theta)}|_F
 =\frac{\mc{E}_{+}|_F\,\lambda_{-1}(\mc{N}_-^\vee)}
       {\mc{E}_{-}|_F\,\lambda_{-1}(\mc{N}_+^\vee)} .
\end{equation}
Here the normal directions are labeled with respect to the positive chamber.

\section{Quasimap moduli spaces and quantum difference operators}\label{sec:quasimap_moduli_spaces_and_quantum_difference_operators}

In this section, we review quasimap counting and the definitions of quantum difference operators and capping operators.
\subsection{Quasimaps}
Throughout this section write $X=\mc{M}_{(\mbf{v},\mbf{d})}^{\overline Q^f,\bm{\theta}}$,
$G=T\times T_{\mbf{d}}$ and $C=\mbb{P}^1$. The source torus $\mbb{C}_p^*$ acts by
$[u:v]\mapsto[u:pv]$. Its tangent characters at $p_1=[1:0]$ and $p_2=[0:1]$ are $p$ and $p^{-1}$, respectively. Choose an integral stability character in the chamber of $\bm\theta$ which also satisfies Proposition~\ref{generic-stability-condition:label} at $\zeta=0$. This is possible by choosing a rational point off the finitely many excluded hyperplanes and clearing denominators.

\begin{defn}\label{definition-of-quasimaps:quasimaps}
A \textbf{quasimap} $f:C\dashrightarrow X$ consists of the following data.
\begin{itemize}
    \item A collection of vector bundles $\mc{V}_i$, $i\in I$, on $C$ with $\text{rk}(\mc{V}_i)=v_i$.
    \item Trivial bundles $Q_{ij}$ and $W_i$ of ranks $\#_{ij}$ and $d_i$, with their arrow and framing actions.
    \item A section $f\in H^0(C,\mc{E}\oplus q^{-1}\mc{E}^{\vee})$, where
    \begin{align}
    \mc{E}=\bigoplus_{i,j\in I}\text{Hom}(\mc{V}_i,\mc{V}_j)\otimes Q_{ij}
        \oplus\bigoplus_{i\in I}\text{Hom}(W_i,\mc{V}_i),
    \end{align}
    satisfying $\mu(f)=0$ and stable at the generic point of each irreducible component.
\end{itemize}
Here $q^{-1}$ is an external torus character. The \textbf{degree} $\beta$ is the functional on the character lattice given by
\[
 \langle\mc{L},\beta\rangle=\sum_{i\in I}\ell_i\deg\mc{V}_i,
 \qquad \mc{L}=\prod_{i\in I}(\det V_i)^{\ell_i}.
\]
Thus $\beta_i=\deg\mc{V}_i$, with $\beta_i=0$ if $v_i=0$. The framing $\mbf{d}$ stays fixed in degree sums.
\end{defn}

We next define stable quasimaps relative to a subset of the two marked points.

\begin{defn}\label{relative-quasi-map:label}
A \textbf{stable quasimap} relative to $p_i$, $i\in J\subset\{1,2\}$, consists of a connected projective nodal curve $C'$ of arithmetic genus zero, distinct smooth markings $p_i'$ for $i\in J$, a morphism $\pi:C'\to C$, and the data of Definition \ref{definition-of-quasimaps:quasimaps} on $C'$, subject to the following conditions.
\begin{enumerate}
    \item On a distinguished component $C_0'$ the map $\pi$ is an isomorphism onto $C$. All other components are contracted.
    \item $\pi(p_i')=p_i$ for $i\in J$.
    \item The finite base locus $B$ where $f$ is unstable is disjoint from the nodes and the relative markings.
    \item Let $\widetilde C$ be the closure of $C'\setminus C'_0$, and let $q_j$ be its attaching nodes on $C'_0$. For every rational $\epsilon>0$ the following rational line bundle is ample on $\widetilde C$:
    \[
    \omega_{\widetilde C}\Big(\sum_{p_i'\in\widetilde C}p_i'+\sum_j q_j\Big)
       \otimes L_{\bm{\theta}}^\epsilon,
    \qquad L_{\bm{\theta}}=\bigotimes_i(\det\mc{V}_i)^{\theta_i}.
    \]
\end{enumerate}
\end{defn}

A quasimap is \textbf{nonsingular} at a nonrelative marking $p_i$ if $\pi$ is an isomorphism over $p_i$ and $f$ is stable at its inverse image. We write $\text{QM}^{\beta}_{\text{rel }J,\text{nonsing }N}(X)$ for the resulting moduli stack, with $J\cap N=\emptyset$, and use point names in the subscripts.

Following \cite[(6.4.12), (6.4.14), (6.4.17)]{O15}, put
\begin{align}
\hat{\mc O}_{vir}=\mc O_{vir}\otimes
\left(\mc K_{vir}^{\mathrm{fix}}\,
\frac{\det(T^{1/2})|_{p_2}}{\det(T^{1/2})|_{p_1}}\right)^{1/2},
\end{align}
where $T^{1/2}$ comes from the chosen polarisation on the universal source curve, and the restrictions use the marked lifts. We work on the double cover for the symplectic character as in \cite[(6.1.9)]{O15}, with compatible square roots at the two ends. Explicitly, for a chosen lift of $T^{1/2}$ to the universal chain satisfying the polarization identity $T^{1/2}+q^{-1}(T^{1/2})^\vee$ on the virtual bundle in the deformation complex prior to pushforward (as holds for the standard representation lift), write $T^{1/2}|_{p_i}$ for its derived restriction at the $i$-th end (taken on the parametrised component whenever that end carries no relative condition). The logarithmic differential with residue $1$ at $p_1$ and $-1$ at $p_2$ trivialises $\omega_\rho(p_1+p_2)$ equivariantly: on each component the two residues determine a unique nowhere-vanishing logarithmic form, opposite residues glue across nodes, and the residue map is an isomorphism in families by base change since the trivial bundle on a genus-zero tree has $H^1=0$. The endpoint exact sequence and relative duality give
\[
 R\rho_*T^{1/2}=T^{1/2}|_{p_1}+T^{1/2}|_{p_2}+R\rho_*(T^{1/2}\otimes\omega_\rho),
\]
\[
 T^{vir}_{\mathrm{fix}}=T^{1/2}|_{p_1}+T^{1/2}|_{p_2}+R\rho_*(T^{1/2}\otimes\omega_\rho)-q^{-1}\big(R\rho_*(T^{1/2}\otimes\omega_\rho)\big)^\vee .
\]
Taking determinants yields the square root $q^{-\operatorname{rk}R\rho_*(T^{1/2}\otimes\omega_\rho)/2}\big(\det R\rho_*(T^{1/2}\otimes\omega_\rho)\,\det(T^{1/2}|_{p_1})\big)^{-1}$ in the displayed convention.

\subsection{Capped operators and vertex functions with descendents}
We use column vectors with output at $p_1$ and descendent insertion at $p_2$. Write $K(X)$ for equivariant $K$-theory over the fraction field of the extended character ring of $G\times\mbb C_p^*$. All pushforwards on a nonsingular open are defined by virtual localisation on the source-torus fixed locus, where evaluation is proper in each degree \cite[Corollary~7.2.15 and (8.1.7)]{O15}.

\begin{defn}
The \textbf{vertex function} with descendent $\tau\in K_{G\times G_{\mbf v}}(pt)$ is
\begin{equation}
\text{Vertex}^{(\tau)}_{\bm{\theta}}(z)=\sum_\beta [z]^\beta
 (\text{ev}_{p_1})_*(\hat{\mc O}_{vir}^{\beta}\otimes \tau|_{p_2})
 \quad\text{on }\text{QM}^{\beta}_{\text{nonsing }p_1}(X).
\end{equation}
\end{defn}
Here $\tau|_{p_2}$ is evaluated on the bundles even when $p_2$ is a base point. On the relative space the evaluation
$\hat{\text{ev}}_{p_1}:\text{QM}^{\beta}_{\text{rel }p_1}(X)\to X$
is proper.

\begin{defn}
The \textbf{capped operator} with descendent $\tau$ is the vector
\begin{equation}
\text{Capped}^{(\tau)}_{\bm{\theta}}(z)=\sum_\beta [z]^\beta
 (\hat{\text{ev}}_{p_1})_*(\hat{\mc O}_{vir}^{\beta}\otimes \tau|_{p_2})
 \quad\text{on }\text{QM}^{\beta}_{\text{rel }p_1}(X).
\end{equation}
\end{defn}

The weight of $\det\mc V_i|_{p_1}$ divided by that of $\det\mc V_i|_{p_2}$ on a rotation-fixed bare quasimap is $p^{\beta_i}$, as follows by linearising $\mc O_{\mbb P^1}(\beta_i)$. In families on the bare fixed locus, $\det\mc V_i\otimes\mc O(-\beta_i)$ comes from the base by the evaluation isomorphism for a fiberwise trivial line on $\mbb P^1$. The base factor cancels in the ratio, giving the same equality in equivariant $K$-theory. Thus \cite[(7.2.5)]{O15} with the marks interchanged gives
\begin{equation}\label{vertex-column-shift}
 \text{Vertex}^{(\tau\otimes\mc L)}_{\bm{\theta}}(zp^{\mc L})
 =\mc L_{\bm{\theta}}\,\text{Vertex}^{(\tau)}_{\bm{\theta}}(z).
\end{equation}
On exchanging the markings one simultaneously replaces $p$ by $p^{-1}$ and $T^{1/2}$ by $q^{-1}(T^{1/2})^\vee$: indeed, relative duality gives $R\rho_*(q^{-1}(T^{1/2})^\vee\otimes\omega_\rho)=-q^{-1}\big(T^{1/2}|_{p_1}+T^{1/2}|_{p_2}+R\rho_*(T^{1/2}\otimes\omega_\rho)\big)^\vee$, so $\det R\rho_*(q^{-1}(T^{1/2})^\vee\otimes\omega_\rho)\,\det(q^{-1}(T^{1/2})^\vee|_{p_2})=q^{\operatorname{rk}T^{1/2}+\operatorname{rk}R\rho_*(T^{1/2}\otimes\omega_\rho)}\det R\rho_*(T^{1/2}\otimes\omega_\rho)\,\det(T^{1/2}|_{p_1})$ and $\operatorname{rk}R\rho_*(q^{-1}(T^{1/2})^\vee\otimes\omega_\rho)=-2\operatorname{rk}T^{1/2}-\operatorname{rk}R\rho_*(T^{1/2}\otimes\omega_\rho)$, preserving the chosen square root. In Section~4.5 below, we pass to a common enlarged framing variety $Y$ equipped with a polarisation whose opposite is large—in the sense of \cite[Definition~7.5.15]{O15} up to the maximal required degree bound—for a specified finite set of polynomial descendents. Assuming the hypotheses of the large-framing vanishing theorem \cite[Proposition~7.5.20 and Theorem~7.5.23]{O15} hold simultaneously across all these insertions (with a common choice of source markings, opposite polarisation, and square root for both vanishing statements used below), one obtains on $Y$ the simultaneous classical evaluations
\begin{equation}
\text{Capped}^{(\tau)}_{\bm{\theta},Y}(z)=\tau(\mc{V})\mc{K}_Y^{1/2}.
\end{equation}

\subsection{Capping operators and quantum difference operators}
For a kernel on $X\times X$ the first factor is the output. We contract the second factor using
\[
 (E,F)_{\mathrm{vir}}=\chi_X(E\otimes F\otimes\mc K_X^{-1/2})
\]
as in \cite[(6.5.17), (6.5.22)]{O15}, with equivariant localisation for the Euler characteristic. This pairing is used for every kernel product and inverse in this section.

\begin{defn}
The \textbf{capping operator} is defined as
\begin{align}
\Psi^{(\bm{\theta})}(z)=\sum_\beta [z]^\beta
 (\hat{\text{ev}}_{p_1}\times\text{ev}_{p_2})_*(\hat{\mc O}_{vir}^\beta)
 \quad\text{on }\text{QM}^{\beta}_{\text{rel }p_1,\text{nonsing }p_2}(X).
\end{align}
\end{defn}
On this mixed open even the first evaluation need not be proper. The pushforward is the fixed-locus pushforward of \cite[(8.1.7)]{O15}. On a rotation-fixed object the parametrised component has no base point, since both ends are nonsingular there and the rotation orbit of every other point is infinite. Its map to $X$ is constant by invariance, and its bundle is the pullback of the torsor over that point. Thus the fixed locus consists of the two-ended chains of \cite[\S6.5.19]{O15}, with the empty chain allowed. Their joint evaluation is proper by \cite[Proposition~6.5.30]{O15}. The degree-zero kernel is $\Delta_*\mc K_X^{1/2}$ and therefore acts as the identity. Cutting off the chain over $p_1$ in the source-torus localisation of the cap leaves the bare quasimap nonsingular at $p_1$ with insertion at $p_2$. The node contraction is the preceding pairing. In the column convention this gives \cite[(7.5.25), \S10.4.4]{O15}
\begin{equation}\label{connecting formula}
\text{Capped}^{(\tau)}_{\bm{\theta}}(z)=\Psi^{(\bm{\theta})}(z)\text{Vertex}^{(\tau)}_{\bm{\theta}}(z).
\end{equation}

For a determinant generator $\mc L_i=\det V_i$ put
\[
 D_{i,j}=\det R\Gamma(C',\mc V_i\otimes^{\mbf L}\mbf L\pi^*\mc O_{p_j}).
\]
In families this denotes the determinant of the derived pushforward along $\rho$. On the mixed open $\pi$ is an isomorphism over $p_2$, so $D_{i,2}=\text{ev}_{p_2}^*\mc L_i$. The derived pullback also makes sense when a relative chain lies over $p_j$.

\begin{defn}\label{Definition-of-quantum-difference-operator:label}
On $\text{QM}^{\beta}_{\text{rel }p_1,\text{rel }p_2}(X)$, the gluing operator and the \textbf{quantum difference operator} for a determinant generator are defined by
\begin{align}
\mbf G(z)&=\sum_\beta [z]^\beta (\hat{\text{ev}}_{p_1}\times\hat{\text{ev}}_{p_2})_*(\hat{\mc O}^{\beta}_{vir}),\\
\mbf M_{\mc L_i}^{(\bm{\theta})}(z)
 &=\left(\sum_\beta [z]^\beta (\hat{\text{ev}}_{p_1}\times\hat{\text{ev}}_{p_2})_*(\hat{\mc O}_{vir}^\beta\otimes D_{i,1})\right)\mbf G(z)^{-1}.
\end{align}
The first kernel is the parametrised tube. Its equality with the gluing operator on unparametrised chains is \cite[Theorem~7.1.4]{O15}. The inverse exists formally since $\mbf G(0_{\bm{\theta}})=\mathrm{Id}$. Extend to the character lattice by $\mbf M_0=\mathrm{Id}$ and
$\mbf M_{\mc L+\mc L'}(z)=\mbf M_{\mc L}(zp^{\mc L'})\mbf M_{\mc L'}(z)$, using additive notation for tensor products.
\end{defn}

For an interior direction $\bm{\theta}$, every nonzero effective degree has $\langle\bm{\theta},\beta\rangle>0$. Consequently the degree-zero terms give
\begin{align}\label{normalization-condition}
 \mbf M_{\mc L}^{(\bm{\theta})}(0_{\bm{\theta}})=\mc L_{\bm{\theta}},
 \qquad \Psi^{(\bm{\theta})}(0_{\bm{\theta}})=\mathrm{Id},
 \qquad 0_{\bm{\theta}}\colon z=t^{\bm{\theta}},\quad t\to0 .
\end{align}
By \cite[Theorem~8.1.16]{O15} the degeneration $C\rightsquigarrow C_1\cup C_2$ yields the quantum difference equation for the capping operator
\begin{equation}\label{regular-qde}
\Psi^{(\bm{\theta})}(zp^{\mc{L}})\mc{L}_{\bm{\theta}}=\mbf{M}_{\mc{L}}^{(\bm{\theta})}(z)\Psi^{(\bm{\theta})}(z).
\end{equation}
For a generator we use $D_{i,1}/D_{i,2}=p^{\beta_i}$ as in \cite[(8.1.4)]{O15}. To verify this in families over a base $S$, consider $R\pi_*\mc V_i$ on $C\times S$. The morphism $\pi$ is proper and perfect—its graph is a regular immersion since $C$ is smooth, and projection from the product with $C$ is a base change of the nodal family—so $R\pi_*\mc V_i$ is perfect and commutes with base change in $S$ by flatness of both families over $S$. Since it has fibrewise rank $v_i$ on the parametrised curve and Euler characteristic $v_i+\beta_i$ by Riemann--Roch on the genus-zero tree, $\det R\pi_*\mc V_i$ has relative degree $\beta_i$, and the projection formula identifies $D_{i,j}=(\det R\pi_*\mc V_i)|_{p_j}$. Because $(\det R\pi_*\mc V_i)\otimes\mc O(-\beta_i)$ is pulled back from $S$ by fibrewise triviality and base change, the ratio $D_{i,1}/D_{i,2}$ equals the ratio of the two endpoint weights of $\mc O(\beta_i)$, even when relative chains lie over the markings. Since $\Psi^{(\bm\theta)}(z)$ is invertible in the completion, the generator equations extend uniquely to $\mbf M_{\mc L}^{(\bm\theta)}(z)=\Psi^{(\bm\theta)}(zp^{\mc L})\mc L_{\bm\theta}\Psi^{(\bm\theta)}(z)^{-1}$, independently of how $\mc L$ is decomposed into generators. Uniqueness of the normalised solution for generic $p$ is discussed in Section~7.

\subsection{Quantum difference operators in terms of wall subalgebras}
We now review the presentation of quantum difference operators in terms of dynamical monodromy operators.

We assume a compatible wall Hopf realization and the duality and contraction conditions in Section~3.2, in the conventions of \cite[\S\S3,5]{OS22}, on representations where the normally ordered contractions below are finite in each fixed degree. Write $S_w$ for its antipode and $\mbf m$ for multiplication. In the algebraic variables $x=z^{-1}$ and $r=p^{-1}$, the shift $z\mapsto zp^{\mc L}$ sends $x$ to $xr^{\mc L}$. Let $x_{(1)}$ denote the diagonal operator $x^{\mbf v_1}$ acting on the first degree $\mbf v_1$ of a framing split, taking $R_w^{+,(\bm\theta)}$ to increase this degree by $\gamma$ with $\bm{\theta}\cdot\gamma>0$ and $R_w^{-,(\bm\theta)}$ to decrease it.

For fixed $\bm{\theta}$ the ABRR equations are
\begin{align*}
 J_w^+(x)x_{(1)}^{-1}q^{\Omega} R_w^{+,(\bm\theta)}&=x_{(1)}^{-1}q^{\Omega} J_w^+(x),\\
 q^{\Omega} R_w^{-,(\bm\theta)} x_{(1)}^{-1}J_w^-(x)&=J_w^-(x)q^{\Omega} x_{(1)}^{-1}.
\end{align*}
The two unitriangular solutions are determined recursively in the transfer degree. Define the shifted twists
\[
 \widehat J_w^\pm(x)=J_w^\pm(xr^{-\mc L_w}),\qquad \mc L_w\in w,
\]
choosing a rational point $\mc L_w$ on the rational wall and adjoining the required roots of $r$ if necessary. Because all transfers are parallel to the wall normal, this shift is independent of the chosen point on $w$. With $T_a f(a)=f(a/r)$, the wall Knizhnik--Zamolodchikov equations take the form
\begin{align}
 \widehat J_w^+(x) x_{(1)}^{-1}T_a q^{\Omega} R_w^{+,(\bm\theta)}&=x_{(1)}^{-1}T_a q^{\Omega}\widehat J_w^+(x),\\
 q^{\Omega} R_w^{-,(\bm\theta)} x_{(1)}^{-1}T_a\widehat J_w^-(x)&=\widehat J_w^-(x) x_{(1)}^{-1}T_a q^{\Omega} .
\end{align}
Indeed, a transfer $\gamma$ has $a$-degree $-\langle\mc L_w,\gamma\rangle$ by \eqref{monomiality-for-wall-R-matrices}, and this degree is additive in the recursion, so commuting $T_a$ to the right inserts conjugation by $r^{\langle\mc L_w,\mbf v_1\rangle}$, producing the displayed shift.

\begin{defn}
Define the \textbf{dynamical monodromy operator} by
\begin{align}
 \mbf B_w^{(\bm{\theta})}(z)
 =\left.\mbf m\big((1\otimes S_w)(\widehat J_w^-(x)^{-1})\big)
       \right|_{x=z^{-1}q^\kappa},
 \qquad \kappa=(C\mbf v-\mbf d)/2 .
\end{align}
\end{defn}

We write $f(0_{\bm{\eta}})$ for the limit of $f(bt^{\bm{\eta}})$ as $t\to0$ when it exists independently of the fixed torus element $b$, and set $f(\infty_{\bm{\eta}})=f(0_{-\bm{\eta}})$. For the ABRR twists these limits can be read directly from the second ABRR equation: if $y=u-\gamma$ is a lower transfer from $u$ and $q^{\Omega_u}$ denotes the eigenvalue of $q^\Omega$ on block $u$, then
\[
 (q^{\Omega_u}-q^{\Omega_y} x^\gamma)(J_w^-(x))_{y,u}
  =q^{\Omega_y}\sum_{k\ne y}(R_w^{-,(\bm\theta)})_{y,k}\,x^{u-k}(J_w^-(x))_{k,u},
\]
where the sum runs over smaller transfers (including $k=u$). At $z=0_{\bm{\theta}}$ the denominator has leading term $-q^{\Omega_y} x^\gamma$, while every exponent $u-k$ on the right has strictly smaller $\bm{\theta}$-degree than $\gamma$, so induction gives zero limit for every off-diagonal entry. At $z=\infty_{\bm{\theta}}$ only $k=u$ survives, yielding the limit $q^{\Omega} R_w^{-,(\bm\theta)}q^{-\Omega}$. Expanding denominators after factoring out their leading monomials, the same recursion establishes rationality and regularity in the completed monomial rings generated by the positive wall transfers at each endpoint, and fixed multiplicative shifts leave both limits unchanged.

In particular, evaluating at the two chamber limits gives
\begin{align}
 \mbf B_w^{(\bm{\theta})}(0_{\bm{\theta}})&=\mathrm{Id},&
 \mbf B_w^{(\bm{\theta})}
 :=\mbf B_w^{(\bm{\theta})}(\infty_{\bm{\theta}})
 &=\mbf m\big((1\otimes S_w)((q^{\Omega} R_w^{-,(\bm\theta)}q^{-\Omega})^{-1})\big).
\end{align}
We call $\mbf B_w^{(\bm{\theta})}$ the monodromy operator. (Note that Proposition~8 of \cite{OS22} analyzes the positive twist $J_w^+$ in the variable $x$: setting $y=u+\gamma$ in the first ABRR equation gives
\[
 (q^{\Omega_y} x^{-\gamma}-q^{\Omega_u})(J_w^+(x))_{y,u}
 =\sum_{k\ne u}(J_w^+(x))_{y,k}x^{u-k}q^{\Omega_k}(R_w^{+,(\bm\theta)})_{k,u},
\]
whose right-hand side vanishes by induction at $x=\infty_{\bm\theta}$ while dividing by $x^{-\gamma}$ at $x=0_{\bm\theta}$ leaves only $k=y$, so that $J_w^+$ tends to $\mathrm{Id}$ and $R_w^{+,(\bm\theta)}$, respectively, whereas the negative twist entering our contraction was evaluated separately above. Similarly, in the independent notation of \cite[\S6.3.9]{OS22}, the entry $(h-h^{-1})z/(1-zh^2)$ vanishes at $z=0$ and tends to $-(h-h^{-1})/h^2$ at $z=\infty$ for generic $h$, distinguishing the two endpoints without requiring a full matrix identification across conventions.)

In a fixed degree let $\nabla_{\bm{\theta}}$ be the alcove containing $-\epsilon\bm{\theta}$ for sufficiently small $\epsilon>0$, using the finite set of relevant walls near zero and a generic direction transverse to the walls through zero. It is a subset of the real slope space. For a path from $s$ to $s-\mc L$ crossing one wall at a time, set
\begin{align}
 \mbf B^{s,(\bm{\theta})}_{\mc L}(z)
 =\mc L_{\bm{\theta}}\prod_{w\in(s,s-\mc L]}^{\leftarrow}
     \mbf B_w^{(\bm{\theta})}(z)^{\epsilon_w},
 \qquad \epsilon_w=-\mathrm{sgn}\langle\dot s,\alpha_w\rangle ,
\end{align}
where $\dot s$ is the crossing direction, $\bm{\theta}\cdot\alpha_w>0$ and the first crossing acts first. Fix the path whenever path independence has not been established. For $s\in\nabla_{\bm{\theta}}$ the comparison used below is
\begin{align}\label{algebraic-formula-for-qde-operator}
    \mbf{M}_{\mc{L}}^{(\bm{\theta})}(z)=\text{Const}_{\mc{L}}^{(\bm{\theta})}(z)\cdot\mbf{B}_{\mc{L}}^{s,(\bm{\theta})}(z)
\end{align}
with a scalar factor on each fixed degree. This identity follows from \cite[Theorem~9]{OS22} whenever the chosen representation, polarisation, stable basis, and coordinate conventions identify the operators there with those above, and \eqref{algebraic-formula-for-qde-operator} is imposed as a hypothesis in any convention where that identification has not been made. By \eqref{normalization-condition}, the scalar satisfies $\text{Const}_{\mc L}^{(\bm\theta)}(0_{\bm\theta})=1$.

\subsection{Rationality of the quantum difference operator}
We record here a self-contained scalar argument for rationality (compare \cite[Proposition~6.3]{Zhu24-3}) and chamber limits, isolating the auxiliary large-framing hypotheses from the spectral-parameter analysis of Section~6.

Fix a nonempty variety $X$ with $K(X)\ne0$ and a character $\mc L$, and set $\tau=\prod_i(\det V_i)^{\max(0,-\ell_i)}$ so that both $\tau$ and $\tau\otimes\mc L$ are polynomial. Let $Y$ have split framing $\mbf d'+a\mbf d$ sufficiently large that both vanishings above hold. Since the fixed component of first degree zero is $\mathrm{pt}\times X$, split localisation gives $K(Y)\ne0$. Working in a common completion containing both effective monoids together with the finitely many oriented wall rays used at the source end, set $\nu=\sum_i\ell_i v_i$ for the split $\mbf d'+a\mbf d$. We list the hypotheses for the chamber limits (of which the rationality assertion uses only the indicated subset):
\begin{itemize}
\item The comparison \eqref{algebraic-formula-for-qde-operator} holds for $X$ and $Y$ with compatible polarisations, and the scalar $\text{Const}_{\mc L,Y}^{(\bm\theta)}(z)$ for $Y$ is independent of $a$.
\item In the same stable basis, one has the normalized vacuum identities
\[
\begin{aligned}
 \lim_{a\to0} a^{-\nu}\big(\text{Stab}^{-1}\mbf M_{\mc L,Y}^{(\bm\theta)}(z,a)\text{Stab}\big)_{0,0}
      &=\mathrm{Id}\otimes \mbf M_{\mc L,X}^{(\bm\theta)}(bz),\\
 \lim_{a\to0} a^{-\nu}\big(\text{Stab}^{-1}\mbf B_{\mc L,Y}^{s,(\bm\theta)}(z,a)\text{Stab}\big)_{0,0}
      &=\mathrm{Id}\otimes \mbf B_{\mc L,X}^{s,(\bm\theta)}(bz),
\end{aligned}
\]
with the same fixed multiplier $b$ in the signed coordinates, where the limits are taken coefficientwise in the effective completion. The power $a^{-\nu}$ is at degree zero.
\end{itemize}

\begin{prop}
Assume the common large-framing vanishings, the comparison \eqref{algebraic-formula-for-qde-operator} on $Y$, and the normalized vacuum identity for $\mbf M_{\mc L}^{(\bm\theta)}(z)$ in the indicated completion. Then the quantum difference operator $\mbf M_{\mc L}^{(\bm{\theta})}(z)$ is rational in the K\"ahler variables.
\end{prop}
\begin{proof}
Equations \eqref{connecting formula}, \eqref{vertex-column-shift}, and \eqref{regular-qde} give
\[
 \text{Capped}^{(\tau\otimes\mc L)}_{\bm{\theta},Y}(zp^{\mc L})
 =\mbf M_{\mc L,Y}^{(\bm{\theta})}(z)
        \text{Capped}^{(\tau)}_{\bm{\theta},Y}(z).
\]
Applying the two classical evaluations on $Y$ gives $\mbf B_{\mc L,Y}^{s,(\bm\theta)}(z)\big(\tau(\mc V)\mc K_Y^{1/2}\big)=\text{Const}_{\mc L,Y}^{(\bm\theta)}(z)^{-1}\mc L_{\bm\theta}\big(\tau(\mc V)\mc K_Y^{1/2}\big)$. Since both $\tau(\mc V)\mc K_Y^{1/2}$ and $\mc L_{\bm\theta}\big(\tau(\mc V)\mc K_Y^{1/2}\big)$ are invertible classes on $Y$, we may choose a linear functional $\lambda$ on $K(Y)$ with $\lambda\big(\mc L_{\bm\theta}(\tau(\mc V)\mc K_Y^{1/2})\big)=1$, yielding
\begin{equation}\label{large-framing-constant-formula}
 \text{Const}_{\mc L,Y}^{(\bm\theta)}(z)^{-1}
 =\lambda\Big(\mbf B_{\mc L,Y}^{s,(\bm\theta)}(z)\big(\tau(\mc V)\mc K_Y^{1/2}\big)\Big).
\end{equation}
The right-hand side is rational and has constant term $1$, so $\mbf M_{\mc L,Y}^{(\bm\theta)}(z)=\text{Const}_{\mc L,Y}^{(\bm\theta)}\mbf B_{\mc L,Y}^{s,(\bm\theta)}(z)$ is rational. 

\end{proof}

\begin{prop}\label{Existence of the limit:label}
Assume all the auxiliary framing hypotheses above, including comparison on both spaces, both normalized vacuum identities, and independence of $\text{Const}_{\mc L,Y}^{(\bm\theta)}$ from $a$. Let $\bm{\theta}'$ be generic in the sense of Proposition \ref{generic-stability-condition:label} and transverse to all wall normals in both products.  Then the limit $\mbf M_{\mc L}^{(\bm{\theta})}(0_{\bm{\theta}'})$ exists and is invertible, independently of the fixed multiplier on the ray.
\end{prop}
\begin{proof}
Since all nonzero transfers for a single wall are positive or negative multiples of its oriented normal, the single-wall recursion above gives
\[
 \mbf B_{\mc L}^{s,(\bm{\theta})}(0_{\bm{\theta}'})
 =\mc L_{\bm{\theta}}\prod_{\substack{w\in(s,s-\mc L]\\
  \bm{\theta}'\cdot\alpha_w<0}}^{\leftarrow}
    (\mbf B_w^{(\bm{\theta})})^{\epsilon_w}.
\]
The determinant assumption ensures regularity of all inverses at the endpoint (one sufficient test is a regular specialisation of the finite contractions at $q=1$ in which $R_w^{-,(\bm\theta)}$ becomes the identity and the antipode remains regular, so that $\mbf B_w^{(\bm\theta)}$ specialises to $\mathrm{Id}$ and its determinant is generically nonzero).

Comparing the two normalized vacuum blocks in $\mbf M_{\mc L,Y}^{(\bm\theta)}(z)=\text{Const}_{\mc L,Y}^{(\bm\theta)}(z)\mbf B_{\mc L,Y}^{s,(\bm\theta)}(z)$ gives $\mbf M_{\mc L,X}^{(\bm\theta)}(bz)=\text{Const}_{\mc L,Y}^{(\bm\theta)}(z)\mbf B_{\mc L,X}^{s,(\bm\theta)}(bz)$ by independence of $\text{Const}_{\mc L,Y}^{(\bm\theta)}$ from $a$. Since $\mbf B_{\mc L,X}^{s,(\bm\theta)}(0_{\bm\theta})=\mc L_{\bm\theta}$ is invertible on a nonzero space, comparison on $X$ yields $\text{Const}_{\mc L,X}^{(\bm\theta)}(z)=\text{Const}_{\mc L,Y}^{(\bm\theta)}(b^{-1}z)$. By \eqref{large-framing-constant-formula}, $\text{Const}_{\mc L,Y}^{(\bm\theta)}(z)^{-1}$ admits a finite limit at $0_{\bm\theta'}$, which cannot vanish because $\mbf B_{\mc L,Y}^{s,(\bm\theta)}(0_{\bm\theta'})\big(\tau(\mc V)\mc K_Y^{1/2}\big)$ is nonzero and equals this limit times $\mc L_{\bm\theta}\big(\tau(\mc V)\mc K_Y^{1/2}\big)$. Since the same argument applies along every translate of the ray with the same endpoint value by the single-wall recursion, $\text{Const}_{\mc L,X}^{(\bm\theta)}(z)=\text{Const}_{\mc L,Y}^{(\bm\theta)}(b^{-1}z)$ likewise admits a finite nonzero limit. Setting
\begin{align}
 c^{(\bm{\theta},\bm{\theta}')}_{\mc L}
 :=\text{Const}^{(\bm{\theta})}_{\mc L}(0_{\bm{\theta}'}),
\end{align}
we obtain $\mbf M_{\mc L}^{(\bm{\theta})}(0_{\bm{\theta}'})=
c^{(\bm{\theta},\bm{\theta}')}_{\mc L}\mbf B_{\mc L}^{s,(\bm{\theta})}(0_{\bm{\theta}'})$.
\end{proof}

\paragraph{A scalar variant of the limit argument.}
The conclusion of the preceding proposition continues to hold if, while keeping all other hypotheses (including the enumerative vacuum identity) unchanged, we allow the algebraic vacuum limit to take the form $g(z)\,\mathrm{Id}\otimes \mbf B_{\mc L,X}^{s,(\bm\theta)}(bz)$ for a nonzero rational scalar $g$ in the common completion having constant term $1$ and a finite nonzero limit at $0_{\bm\theta'}$ independent of fixed multiplicative translates. (We do not assert that such a scalar factor exists for every split.) Indeed, comparing normalized vacuum blocks in $\text{Const}_{\mc L,Y}^{(\bm\theta)}(z)\mbf B_{\mc L,Y}^{s,(\bm\theta)}(z)$ coefficientwise gives
\[
 \text{Const}_{\mc L,X}^{(\bm\theta)}(bz)\,\mbf B_{\mc L,X}^{s,(\bm\theta)}(bz)
 =\text{Const}_{\mc L,Y}^{(\bm\theta)}(z)g(z)\,\mbf B_{\mc L,X}^{s,(\bm\theta)}(bz),
\]
and cancelling the invertible series $\mbf B_{\mc L,X}^{s,(\bm\theta)}(bz)$ yields $\text{Const}_{\mc L,X}^{(\bm\theta)}(bz)=\allowbreak\text{Const}_{\mc L,Y}^{(\bm\theta)}(z)g(z)$, since its constant term is invertible in the completion. Since the linear-functional argument above establishes a finite nonzero limit for $\text{Const}_{\mc L,Y}^{(\bm\theta)}(z)$ independently of the algebraic vacuum identity, multiplying by the assumed limit of $g(z)$ and by the invertible endpoint $\mbf B_{\mc L,X}^{s,(\bm\theta)}(0_{\bm\theta'})$ again proves the claim.

\section{GIT stability wall-crossing equivalences}\label{sec:git_stability_wall_crossing_equivalences}

\subsection{Equivalences from nonabelian stable envelopes}
We impose the admissibility conditions of Section~\ref{sec:equivariant_k_theory_for_nakajima_quiver_varieties} simultaneously for both stability characters with respect to a common window. Working on the tripled stack $\mc X^{\tilde Q^f}_{(\mbf v,\mbf d)}$ with $T\times T_{\mbf d}$-equivariant graded factorizations of $f_{W^f}$, let $j_{\bm{\theta}}$ denote the stable open inclusion. Given an admissible window center $c$ and the inverse $\bm\Psi_{\bm{\theta}}^c$ to restriction on that window, we set
\begin{align}\label{auto-equivalence-definition}
 F_{\bm{\theta},\bm{\theta}'}^c:=j_{\bm{\theta}'}^*\bm{\Psi}^c_{\bm{\theta}} .
\end{align}
Its inverse is $F_{\bm{\theta}',\bm{\theta}}^c$, since both restrictions are equivalences from the same window subcategory. After dimensional reduction, we denote the induced map on equivariant $K$-theory by the same symbol,
\begin{align}
F_{\bm{\theta},\bm{\theta}'}^c: K_{T\times T_{\mbf d}}(\mc{M}_{(\mbf{v},\mbf{d})}^{\overline Q^f,\bm{\theta}})\longrightarrow K_{T\times T_{\mbf d}}(\mc{M}_{(\mbf{v},\mbf{d})}^{\overline Q^f,\bm{\theta}'}),
\end{align}
and on a torus-fixed component $F$ we write $F_{\bm{\theta},\bm{\theta}'}^{c_F,A}$ for the analogous equivalence with respect to the centralizer of the chosen lift. All identities involving stable envelopes below are taken on Grothendieck groups, passing to the localizations of Section~\ref{section:_textbf_stable_envelopes_and_maulik_okounkov_quantum_loop_groups} whenever a stable envelope map is inverted.

\paragraph{Translation of the window.}
For an integral character $\mc L$, tensoring translates each generating weight $\chi$ to $\chi+\mc L$. The defining inequalities depend only on $\chi-c$, so the translated window is exactly the window at $c+\mc L$. The inverse translation gives equality, including for the subcategories of factorizations. Because restriction and Koszul reduction commute with this tensor product, uniqueness of the inverse on a window gives
\begin{equation}\label{eq:window-translation}
  \bm\Psi^{c+\mc L}_{\bm\theta}\mc L_{\bm\theta}
    =\mc L\,\bm\Psi^c_{\bm\theta},\qquad
  F^{c+\mc L}_{\bm\theta,\bm\theta'}\mc L_{\bm\theta}
    =\mc L_{\bm\theta'}F^c_{\bm\theta,\bm\theta'} .
\end{equation}
The formula also holds for a character of a fixed centralizer. External characters and signs act by the same scalar on both sides.

\paragraph{The two centers.}
Fix a single representation lift of the reduced polarization $T^{1/2}$ satisfying the identity preceding \eqref{fixed-center-difference} and inducing the chosen polarizations on both quotients. Writing determinants additively in the real character lattice, set $T_0^{1/2}=(T^{1/2})^A$ on a fixed component $F$. In the notation of \eqref{stable-envelope-fitting-this-paper}, the relevant parameters are:
\[
\begin{array}{ll}
\text{polarized slope} & s\\
\text{ambient center} & c=c(s)=s-\tfrac12\det T^{1/2}\\
\text{fixed critical center} & c_F=c|_F+\tfrac12\det\big((\text{Rep}_{\tilde Q^f}(\mbf v,\mbf d)-\mf g_{\mbf v})^{A,\phi\text{-repl}}\big)\\
\text{normalizing line on the critical source} & D_{\mf C}^{-1}\mc E_{\mf C}\\
\text{center after translating the source} & c_F^{\rm red}=c_F-\operatorname{wt}_{\rm gauge}((D_{\mf C}^{-1}\mc E_{\mf C})|_F)=s|_F-\tfrac12\det T_0^{1/2} .
\end{array}
\]
Here the last equality holds in gauge characters, so in particular $c_F^{\rm red}$ is independent of $\mf C$. Throughout, we require that the ambient and fixed-locus windows be admissible on both sides, that the critical lifts appearing in the Hall diagram be the restriction inverses on these very windows (using a single common fixed stack, lift, and Hall functor across all components in a comparison), and that the Hall columns of \eqref{stable-envelope-from-non-abelian-stable-envelope} satisfy the reduction identity \eqref{stable-envelope-from-non-abelian-stable-envelope-in-the-Nakajima-settings} of Section~\ref{subsection:_k_theoretic_stable_envelopes}.

The following theorem expresses the compatibility of the wall-crossing equivalence with $K$-theoretic stable envelopes.

\begin{thm}\label{wall-crossing-for-stable-envelopes:thm}
Under these hypotheses, the diagram
\begin{equation}\label{eq:normalized-window-square}
\begin{tikzcd}[column sep=large]
 K\big((\mc{M}_{(\mbf{v},\mbf{d})}^{\overline Q^f,\bm{\theta}})^A\big)\arrow[r,"\text{Stab}_{\mf C,s,T^{1/2}}^{(\bm\theta)}"]\arrow[d,"\bigoplus_F F_{\bm\theta,\bm\theta'}^{c_F^{\rm red},A}"']&
 K(\mc{M}_{(\mbf{v},\mbf{d})}^{\overline Q^f,\bm{\theta}})\arrow[d,"F_{\bm\theta,\bm\theta'}^{c(s)}"]\\
 K\big((\mc{M}_{(\mbf{v},\mbf{d})}^{\overline Q^f,\bm{\theta}'})^A\big)\arrow[r,"\text{Stab}_{\mf C,s,T^{1/2}}^{(\bm\theta')}"']&
 K(\mc{M}_{(\mbf{v},\mbf{d})}^{\overline Q^f,\bm{\theta}'})
\end{tikzcd}
\end{equation}
commutes, where $K$ denotes equivariant $K$-theory with the localized coefficients fixed above, and the superscript on each direct summand specifies the reduced window center of that fixed component.
\end{thm}
\begin{proof}
Suppressing the component subscript on the fixed-locus lifts, the graded Hall calculation in \eqref{stable-envelope-from-non-abelian-stable-envelope} gives
\[
 \bm\Psi^c_{\bm\theta}\,\text{Stab}_{\mf C,c}^{(\bm\theta),(o)}
      = \mu_{\mf C}\bm\Psi_{\bm\theta}^{c_F,A}.
\]
Note that this uses the ambient window-preservation assertion, as the restriction formula alone would leave the projector $\bm\Psi^c_{\bm\theta}j_{\bm\theta}^*$ on the right. On the fixed stack, $\bm\Psi_{\bm\theta'}^{c_F,A}j_{\bm\theta',A}^*$ acts as the identity on the common fixed-locus window and hence on the image of $\bm\Psi_{\bm\theta}^{c_F,A}$. Consequently,
\begin{align}\label{wall-crossing-identity}
 F^c_{\bm\theta,\bm\theta'}\,\text{Stab}_{\mf C,c}^{(\bm\theta),(o)}
 &=j_{\bm\theta'}^*\mu_{\mf C}\bm\Psi_{\bm\theta}^{c_F,A}
 =\text{Stab}_{\mf C,c}^{(\bm\theta'),(o)}\,F^{c_F,A}_{\bm\theta,\bm\theta'} .
\end{align}
By \eqref{stable-envelope-from-non-abelian-stable-envelope-in-the-Nakajima-settings}, the normalized stable-envelope column on each side is the dimensional reduction of $\text{Stab}_{\mf C,c}^{(\bm\theta),(o)}\allowbreak(D_{\mf C}^{-1}\mc E_{\mf C})_{\bm\theta}$. Applying \eqref{eq:window-translation} to $D_{\mf C}^{-1}\mc E_{\mf C}$ on each fixed component yields
\[
 (D_{\mf C}^{-1}\mc E_{\mf C})_{\bm\theta'}^{-1}\, F^{c_F,A}_{\bm\theta,\bm\theta'}\,(D_{\mf C}^{-1}\mc E_{\mf C})_{\bm\theta}
    = F^{c_F^{\rm red},A}_{\bm\theta,\bm\theta'},
\]
which together with \eqref{wall-crossing-identity} proves \eqref{eq:normalized-window-square}.
\end{proof}

\subsection{Wall-crossing for the $R$-matrix}
Applying \eqref{eq:normalized-window-square} to two chambers $\mf C_1,\mf C_2$ gives
\[
 (\text{Stab}_{\mf C_1,s}^{(\bm\theta')})^{-1}\text{Stab}_{\mf C_2,s}^{(\bm\theta')}
 =\left(\bigoplus_F F_{\bm\theta,\bm\theta'}^{c_F^{\rm red},A}\right)
  (\text{Stab}_{\mf C_1,s}^{(\bm\theta)})^{-1}\text{Stab}_{\mf C_2,s}^{(\bm\theta)}
  \left(\bigoplus_F F_{\bm\theta,\bm\theta'}^{c_F^{\rm red},A}\right)^{-1},
\]
where the two fixed-locus window maps coincide because $c_F^{\rm red}$ is independent of the chamber for a fixed lift and polarization in Theorem~\ref{wall-crossing-for-stable-envelopes:thm}.

\paragraph{Splitting the fixed map.}
Consider a two-block framing split and a corresponding product fixed component $F=F_1\times F_2$. Choose a block-additive polarization—meaning that its torus-fixed part is the sum of the two chosen polarizations on the factors. Since the fixed part of the polarization also splits as the sum of the two induced polarizations, $c_F^{\rm red}$ is simply the pair of individual centers $c_k(s)=s|_{F_k}-\tfrac12\det(T^{1/2}|_{F_k})$ ($k=1,2$).

The Kunneth isomorphism and the uniqueness of the window inverse then yields the product decomposition on pure tensors, and hence on the localized group:
\begin{equation}\label{eq:split-window}
 F_{\bm\theta,\bm\theta'}^{c_F^{\rm red},A}=F^{c_1(s)}_{\bm\theta,\bm\theta'}\otimes F^{c_2(s)}_{\bm\theta,\bm\theta'}.
\end{equation}
Iterating this decomposition covers arbitrary ordered splittings. Moreover, under central spectral scaling of one framing block—implemented on stable representations by scaling all $V_i$ in that block by the same character, which acts trivially on the quotient and cancels the framing scaling on the arrows—both open restriction and the window inverse commute with the resulting equivariant regrading, rendering the individual factor equivalences independent of the overall spectral scale.

\begin{thm}\label{isomorphism-of-geometric-loop-groups:thm}
Suppose the preceding hypotheses hold on the family of representations and auxiliary splittings of Definition~\ref{def:localized-loop}, with a common generic slope. Then the family of window equivalences $F^{c(s)}_{\bm\theta,\bm\theta'}$ induces an isomorphism of localized coefficient algebras
\begin{equation}
\begin{tikzcd}
U_{q}^{(\bm{\theta})}(\hat{\mf{g}}_{Q})\arrow[r,"\cong"]&U_{q}^{(\bm{\theta}')}(\hat{\mf{g}}_{Q})
\end{tikzcd}
\end{equation} 
It restricts to the corresponding halves,
\begin{equation}
\begin{tikzcd}
U_{q}^{(\bm{\theta}),\leq s}(\hat{\mf{g}}_{Q})\arrow[r,"\cong"]&U_{q}^{(\bm{\theta}'),\leq s}(\hat{\mf{g}}_{Q})
\end{tikzcd}
\qquad
\begin{tikzcd}
U_{q}^{(\bm{\theta}),\geq s}(\hat{\mf{g}}_{Q})\arrow[r,"\cong"]&U_{q}^{(\bm{\theta}'),\geq s}(\hat{\mf{g}}_{Q})
\end{tikzcd}
\end{equation} 

\end{thm}
\begin{proof}
On the tensor product $V\otimes V_0$ of a quantum representation $V$ and an auxiliary factor $V_0$ with centers $c_V(s),c_{V_0}(s)$ as in \eqref{eq:split-window}, the preceding conjugation formula gives
\[
 \mc R_{V,V_0}^{s,(\bm\theta')}(u)
 =\big(F_{\bm\theta,\bm\theta'}^{c_V(s)}\otimes F_{\bm\theta,\bm\theta'}^{c_{V_0}(s)}\big)\,
  \mc R_{V,V_0}^{s,(\bm\theta)}(u)\,
  \big(F_{\bm\theta,\bm\theta'}^{c_V(s)}\otimes F_{\bm\theta,\bm\theta'}^{c_{V_0}(s)}\big)^{-1}.
\]
Contracting against a vector $\mbf x\in V_0$ and a covector $\mbf y\in V_0^\vee$ of finite graded support yields
\begin{equation}\label{Important-commutative-diagram}
 F_{\bm\theta,\bm\theta'}^{c_V(s)}\,\langle\mbf y|\mc R_{V,V_0}^{s,(\bm\theta)}(u)|\mbf x\rangle\,\big(F_{\bm\theta,\bm\theta'}^{c_V(s)}\big)^{-1}
    =\big\langle\mbf y\big(F_{\bm\theta,\bm\theta'}^{c_{V_0}(s)}\big)^{-1}\big|\mc R_{V,V_0}^{s,(\bm\theta')}(u)\big|F_{\bm\theta,\bm\theta'}^{c_{V_0}(s)}\mbf x\big\rangle .
\end{equation}
For a restricted-dual auxiliary space one replaces $F_{\bm\theta,\bm\theta'}^{c_{V_0}(s)}$ by $\big((F_{\bm\theta,\bm\theta'}^{c_{V_0}(s)})^{-1}\big)^*$, since partial transposition on the second leg converts conjugation by $F_{\bm\theta,\bm\theta'}^{c_V(s)}\otimes F_{\bm\theta,\bm\theta'}^{c_{V_0}(s)}$ into conjugation by $F_{\bm\theta,\bm\theta'}^{c_V(s)}\otimes\big((F_{\bm\theta,\bm\theta'}^{c_{V_0}(s)})^{-1}\big)^*$, and taking a permitted inverse preserves this conjugacy. On a composite auxiliary space one takes the tensor product of the factor equivalences. Because these identifications preserve degrees, are independent of the overall spectral scale $a_0$, and place the admissible sets of auxiliary vectors and covectors in bijection, this identity passes coefficientwise to the Laurent expansions at both endpoints. Since componentwise conjugation preserves operator products and has inverse given by the reverse window equivalences, both assertions follow.
\end{proof}

\subsection{Wall-crossing for the wall subalgebras}

The preceding construction gives
\begin{align}
\mc{R}_{\mf{C}_1,\mf{C}_2}^{s,(\bm{\theta})}(a)=(F^{s,A}_{\bm{\theta},\bm{\theta}'})^{-1}\circ\mc{R}_{\mf{C}_1,\mf{C}_2}^{s,(\bm{\theta}')}(a)\circ F^{s,A}_{\bm{\theta},\bm{\theta}'}
\end{align}
with the convention $$F^{s,A}_{\bm{\theta},\bm{\theta}'}:=F_{\bm\theta,\bm\theta'}^{c_1(s)}\otimes F_{\bm\theta,\bm\theta'}^{c_2(s)}$$

As shown in Section \ref{subsubsection:factorisation_of_geometric_r_matrices_and_integral_maulik_okounkov_quantum_affine_algebras}, the geometric $R$-matrix admits the KT-type factorisations
\begin{align}
\mc{R}^{s,(\bm{\theta})}=\prod^{\leftarrow}_{w<s}R_{w,\bm{\theta}}^{-}\cdot\mc{R}^{\infty,(\bm{\theta})}\cdot\prod^{\rightarrow}_{w\geq s}R_{w,\bm{\theta}}^+,\qquad \mc{R}^{s,(\bm{\theta})}=\prod^{\leftarrow}_{w\geq s}(R_{w,\bm{\theta}}^{-})^{-1}\cdot\mc{R}^{\infty,(\bm{\theta})}\cdot\prod^{\rightarrow}_{w<s}(R_{w,\bm{\theta}}^+)^{-1}
\end{align}

The wall $R$-matrices can be recovered from these factorisations by expanding the geometric $R$-matrices at $a=0$ and $a=\infty$, respectively.

We recall the construction in \cite{OS22}. Let $w_k$ be the wall indexed by $k\in\mbb{Z}$, and let $\mc{L}_{w_k}$ be a point on $w_k$. Set
\begin{align}
\widetilde{\mc{R}^{s,(\bm{\theta})}(a)_k}:=U_{k}^{-1}\mc{R}^{s,(\bm{\theta})}(a)U_k,\qquad a=\frac{a_1}{a_2}
\end{align}
where
\begin{align}
U|_{F}=a_1^{\langle\mbf{v}_1,\mc{L}_{w_k}\rangle}a_2^{\langle\mbf{v}_2,\mc{L}_{w_k}\rangle}
\end{align}
Similarly, define
\begin{align}
\widetilde{R^{\pm}_{w_i,\bm{\theta},k}}=U_{k}^{-1}R^{\pm}_{w_i,\bm{\theta}}U_{k}
\end{align}
A direct calculation gives
\begin{equation}
\widetilde{\mc{R}_{\mf{C}_1,\mf{C}_2}^{s,(\bm{\theta})}(a)_k}=(F^{s,A}_{\bm{\theta},\bm{\theta}'})^{-1}\circ\widetilde{\mc{R}_{\mf{C}_1,\mf{C}_2}^{s,(\bm{\theta}')}(a)_k}\circ F^{s,A}_{\bm{\theta},\bm{\theta}'}
\end{equation}

We also have the following limits:
\begin{equation}
\begin{aligned}
U_{k}(\lim_{a\rightarrow\infty}\widetilde{\mc{R}_{\mf{C}_1,\mf{C}_2}^{s,(\bm{\theta})}(a)_k})U_{k}^{-1}=
\begin{cases}
q^{\Omega}R_{w_0,\bm{\theta}}^+&,\qquad k=0\\
R_{w_{-1},\bm{\theta}}^{-}q^{\Omega}&,\qquad k=-1.
\end{cases}
\end{aligned}
\end{equation}

\begin{equation}
\begin{aligned}
U_{k}(\lim_{a\rightarrow0}\widetilde{\mc{R}_{\mf{C}_1,\mf{C}_2}^{s,(\bm{\theta})}(a)_k})U_{k}^{-1}=
\begin{cases}
(R_{w_0,\bm{\theta}}^-)^{-1}q^{-\Omega}&,\qquad k=0\\
q^{-\Omega}(R_{w_{-1},\bm{\theta}}^{+})^{-1}&,\qquad k=-1.
\end{cases}
\end{aligned}
\end{equation}
Here $w_0$ and $w_{-1}$ are the walls immediately adjacent to the slope $s$, one on either side.

It follows that
\begin{align}
U_{k}(\lim_{a\rightarrow\infty}\widetilde{\mc{R}_{\mf{C}_1,\mf{C}_2}^{s,(\bm{\theta})}(a)_k})U_{k}^{-1}=(F^{s,A}_{\bm{\theta},\bm{\theta}'})^{-1}\circ U_{k}(\lim_{a\rightarrow\infty}\widetilde{\mc{R}_{\mf{C}_1,\mf{C}_2}^{s,(\bm{\theta}')}(a)_k})U_{k}^{-1}\circ F^{s,A}_{\bm{\theta},\bm{\theta}'}
\end{align}
Equivalently,
\begin{align}\label{important-wall-crossing-and-wall-subalgebras}
R_{w,\bm{\theta}}^{\pm}=
\begin{cases}
(F^{s,A}_{\bm{\theta},\bm{\theta}'})^{-1}\circ R_{w,\bm{\theta}'}^{\pm}\circ F^{s,A}_{\bm{\theta},\bm{\theta}'}&\text{ if  }\text{sgn}(\bm{\theta}\cdot\alpha)=\text{sgn}(\bm{\theta}'\cdot\alpha)\\
(F^{s,A}_{\bm{\theta},\bm{\theta}'})^{-1}\circ q^{\mp\Omega}R_{w,\bm{\theta}'}^{\mp}q^{\pm\Omega}\circ F^{s,A}_{\bm{\theta},\bm{\theta}'}&\text{ if  }\text{sgn}(\bm{\theta}\cdot\alpha)\neq\text{sgn}(\bm{\theta}'\cdot\alpha)
\end{cases}
\end{align}

The expression $q^{\mp\Omega}R_{w,\bm{\theta}'}^{\mp}q^{\pm\Omega}$ can also be written as $(S_{w}\otimes S_{w})R_{w,\bm{\theta}'}^{\mp}$.

We can express the result into the following table:

\[
 \begin{array}{c|cc}
  &a\to\infty&a\to0\\ \hline
 +& q^{\Omega}R_w^{+,(\bm\theta)} &(R_w^{-,(\bm\theta)})^{-1}q^{-\Omega}\\
 -& R_w^{-,(\bm\theta)} q^{\Omega} &q^{-\Omega}(R_w^{+,(\bm\theta)})^{-1}
 \end{array}
\]

Equating these endpoint limits under conjugation by $F_{\bm\theta,\bm\theta'}^{c_1(s)}\otimes F_{\bm\theta,\bm\theta'}^{c_2(s)}$ yields
\begin{equation}\label{important-wall-crossing-and-wall-subalgebras}
\begin{array}{c|cc}
 (\bm\theta,\bm\theta')&(F_{\bm\theta,\bm\theta'}^{c_1(s)}\otimes F_{\bm\theta,\bm\theta'}^{c_2(s)})\,R_w^{+,(\bm\theta)}&(F_{\bm\theta,\bm\theta'}^{c_1(s)}\otimes F_{\bm\theta,\bm\theta'}^{c_2(s)})\,R_w^{-,(\bm\theta)}\\
 \text{sides}&\quad\cdot\,(F_{\bm\theta,\bm\theta'}^{c_1(s)}\otimes F_{\bm\theta,\bm\theta'}^{c_2(s)})^{-1}&\quad\cdot\,(F_{\bm\theta,\bm\theta'}^{c_1(s)}\otimes F_{\bm\theta,\bm\theta'}^{c_2(s)})^{-1}\\ \hline
 (+,+)& R_w^{+,(\bm\theta')}&R_w^{-,(\bm\theta')}\\
 (-,-)& R_w^{+,(\bm\theta')}&R_w^{-,(\bm\theta')}\\
 (+,-)& q^{-\Omega}R_w^{-,(\bm\theta')}q^{\Omega}& q^{-\Omega}R_w^{+,(\bm\theta')}q^{\Omega}\\
 (-,+)& q^{\Omega}R_w^{-,(\bm\theta')}q^{-\Omega}& q^{\Omega}R_w^{+,(\bm\theta')}q^{-\Omega}
\end{array}
\end{equation}
For instance, in the third row the two endpoint identities read $q^{\Omega}(F_{\bm\theta,\bm\theta'}^{c_1(s)}\otimes F_{\bm\theta,\bm\theta'}^{c_2(s)})R_w^{+,(\bm\theta)}(F_{\bm\theta,\bm\theta'}^{c_1(s)}\otimes F_{\bm\theta,\bm\theta'}^{c_2(s)})^{-1}=R_w^{-,(\bm\theta')}q^{\Omega}$ and $(F_{\bm\theta,\bm\theta'}^{c_1(s)}\otimes F_{\bm\theta,\bm\theta'}^{c_2(s)})(R_w^{-,(\bm\theta)})^{-1}(F_{\bm\theta,\bm\theta'}^{c_1(s)}\otimes F_{\bm\theta,\bm\theta'}^{c_2(s)})^{-1}q^{-\Omega}=q^{-\Omega}(R_w^{+,(\bm\theta')})^{-1}$, while the fourth row follows by interchanging $\bm\theta$ and $\bm\theta'$.

Combining the argument of Theorem \ref{isomorphism-of-geometric-loop-groups:thm} with \eqref{important-wall-crossing-and-wall-subalgebras} gives the following proposition.
\begin{prop}\label{auto-equivalence-wall-subalgebras:proposition}
Assume the same face comparison on every quantum and ordinary auxiliary block defining the coefficient families. For such an adjacent wall the isomorphism of Theorem~\ref{isomorphism-of-geometric-loop-groups:thm} identifies the coefficient algebras generated by the two wall factors on the left of \eqref{important-wall-crossing-and-wall-subalgebras} with those of the corresponding entries on the right. In particular, when the two sides agree it preserves each half. For opposite sides it interchanges the halves with the indicated Cartan twists. If both target halves are stable under these twists and their inverses on auxiliary coefficients, then
\[
 U_{q}^{(\bm{\theta}),\pm}(\mf{g}_{w})\cong U_{q}^{(\bm{\theta}'),\mp}(\mf{g}_{w}).
\]
\end{prop}

\section{Wall-crossing covariance for quantum difference operators}\label{sec:wall_crossing_covariance_for_quantum_difference_operators}

\subsection{Monodromy operators from autoequivalences}
Consider two consecutive generic slopes $s,s'$ separated by a single common wall $w$, ordered so that the crossing from $s$ to $s'$ is forward for $\bm\theta'$. Across every framing on the finite list of representations being tested, we require that both window centers $c(s)$ and $c(s')$ be admissible, that the split comparison of Section~\ref{sec:git_stability_wall_crossing_equivalences} hold at both slopes together with the adjacent-wall formulas at $s$, and that the path from $s$ to $s'$ consist of a single wall step (allowing trivial factors on blocks without a jump). When the two wall orientations differ, we assume $\mbf B_w^{(\bm\theta')}$ is invertible on the blocks under consideration. Throughout, we work in the homogeneous evaluation grading and require degree-zero operators on each individual framing to be independent of its overall spectral scale.

\paragraph{The wall input.}
When the two wall orientations are opposite, we assume the compatible wall Hopf realization of Section~4.4 on the tested blocks, and require its coproduct on the dynamical wall operator to be represented by conjugation in the $\bm\theta'$-positive stable basis at the incoming slope $s$. Explicitly, in matching signed coordinates (suppressing the target superscript and setting $x=z^{-1}$), the coproduct identity of \cite[Corollary~3, (92)]{OS22} reads
\[
 \Delta_s\big(\mbf B_w(z)\big)
  =\widehat J_w^-(x)
    \left(\mbf B_{w,1}(zq^{-\kappa_2})\otimes
          \mbf B_{w,2}(zq^{\kappa_1})\right)
      \widehat J_w^+(x).
\]
The middle term is evaluated separately on each intermediate pair of degrees, with $\kappa_i=(C\mbf v_i-\mbf d_i)/2$. The two shifts in $x$ are $+\kappa_2$ and $-\kappa_1$, so inversion gives the signs shown in $z$. We impose this identity in both orders of a framing split, with the reciprocal spectral ratio and the reversed tensor order for the opposite split. By a slight abuse of notation, for any operator on the total space—whether or not it belongs to the wall subalgebra—we likewise write $\Delta_s^{(\bm\theta')}(\,\cdot\,)=(\text{Stab}_{+\sigma,s}^{(\bm\theta')})^{-1}(\,\cdot\,)\text{Stab}_{+\sigma,s}^{(\bm\theta')}$ for its matrix in this stable basis (only the dynamical wall identity above invokes the Hopf coproduct itself). Passing to the constant limit gives
\begin{equation}\label{eq:constant-wall-input}
 \Delta_s^{(\bm\theta')}\big(\mbf B_w^{(\bm\theta')}\big)
  =q^{\Omega} R_w^{-,(\bm\theta')} q^{-\Omega}
   \big(\mbf B_{w,1}^{(\bm\theta')}\otimes \mbf B_{w,2}^{(\bm\theta')}\big)
   R_w^{+,(\bm\theta')}.
\end{equation}
Indeed, approaching $\infty_{\bm\theta'}$ in the enumerative variables corresponds to $0_{\bm\theta'}$ in $x$, where Section~4.4 yields the left twist $q^{\Omega}R_w^{-,(\bm\theta')}q^{-\Omega}$. For the right twist, the first ABRR equation reads
$x_{(1)}J_w^+(x)x_{(1)}^{-1} q^{\Omega} R_w^{+,(\bm\theta')}=q^{\Omega}J_w^+(x)$:
for a positive transfer $\gamma$, the unknown block on the left carries the factor $x^\gamma$, and moving that term to the right produces a denominator whose constant term is the invertible output weight of $q^{\Omega}$. By induction on the ordered blocks all entries are regular and the off-diagonal blocks of $x_{(1)}J_w^+(x)x_{(1)}^{-1}$ vanish at this endpoint, so $J_w^+(x)$ tends to $R_w^{+,(\bm\theta')}$. Since the fixed shifts in the two tensor factors leave the constant limits unchanged and all products are finite on the designated degree blocks, taking the limit commutes with matrix multiplication.

For an ordered two-block split, a subscript $i\in\{1,2\}$ denotes the corresponding operator on the $i$-th tensor factor. Fix a degree $\mbf v$ with nonzero localized target $K(\mc M_{(\mbf v,\mbf d)}^{\overline Q^f,\bm\theta'})$ (including the vacuum $\mbf v=\mbf 0$ whenever relevant), omit zero summands from all split spaces, and consider either of the following two sufficient criteria:
\begin{enumerate}
\item[(a)] For some framing split in this degree, the only block-diagonal matrices independent of the relative spectral scale $a$ that commute with $\mc R^{s',(\bm\theta')}(a)$ identically in $a$ are scalars (a finite linear condition verified by clearing denominators, equating coefficients in $a$, and testing for nullity one).
\item[(b)] There exists a collection of auxiliary framings $W_i$ (using a single fixed $W_i$ for all occurrences of $i$) such that $\dim K(\mc M_{(0,W_i)}^{\overline Q^f,\bm\theta'})=\dim K(\mc M_{(\mbf e_i,W_i)}^{\overline Q^f,\bm\theta'})=1$, the comparison hypotheses above hold on the auxiliary splits $K(\mc M_{\mbf d}^{\overline Q^f,\bm\theta'})\otimes K(\mc M_{W_i}^{\overline Q^f,\bm\theta'})$ at every intermediate degree traversed below, and $K(\mc M_{(\mbf v,\mbf d)}^{\overline Q^f,\bm\theta'})$ is spanned by applying to the vacuum words in the Laurent coefficients of the $(\mbf e_i\to 0)$-auxiliary matrix elements of $\mc R^{s',(\bm\theta')}$ (which raise the first degree by $\mbf e_i$).
\end{enumerate}

\begin{thm}\label{auto-equivalence-vs-monodromy-operator:thm}
Under the comparison hypotheses above, for every such split one has
\[
 \Delta_{s'}^{(\bm\theta')}\!\Big(F_{\bm\theta,\bm\theta'}^{c(s)}(F_{\bm\theta,\bm\theta'}^{c(s')})^{-1}\Big)
 =\big(F_{\bm\theta,\bm\theta'}^{c_1(s)}(F_{\bm\theta,\bm\theta'}^{c_1(s')})^{-1}\big)
  \otimes
  \big(F_{\bm\theta,\bm\theta'}^{c_2(s)}(F_{\bm\theta,\bm\theta'}^{c_2(s')})^{-1}\big)
\]
when the two wall orientations agree, and
\[
\begin{aligned}
 &\Delta_{s'}^{(\bm\theta')}\!\Big((\mbf B_w^{(\bm\theta')})^{-1}F_{\bm\theta,\bm\theta'}^{c(s)}(F_{\bm\theta,\bm\theta'}^{c(s')})^{-1}\Big)\\
 &\qquad=\Big((\mbf B_{w,1}^{(\bm\theta')})^{-1}F_{\bm\theta,\bm\theta'}^{c_1(s)}(F_{\bm\theta,\bm\theta'}^{c_1(s')})^{-1}\Big)
  \otimes
  \Big((\mbf B_{w,2}^{(\bm\theta')})^{-1}F_{\bm\theta,\bm\theta'}^{c_2(s)}(F_{\bm\theta,\bm\theta'}^{c_2(s')})^{-1}\Big)
\end{aligned}
\]
when they differ, together with the analogous formulas in the opposite stable basis. If one of the scalarity tests holds, then
\begin{equation}\label{eq:oriented-window-change}
 F_{\bm\theta,\bm\theta'}^{c(s)}
       (F_{\bm\theta,\bm\theta'}^{c(s')})^{-1}
 = \lambda_{\mbf v,\mbf d}(s,s')
 \begin{cases}
  1&\text{if the two orientations agree},\\
  \mbf B_w^{(\bm\theta')}&\text{if they differ},
 \end{cases}
\end{equation}
on the indicated component, where $\lambda_{\mbf v,\mbf d}(s,s')$ is a nonzero scalar in the localized equivariant field, independent of $z$. Traversing the step in reverse yields the inverse of the entire right-hand side.
\end{thm}
\begin{proof}
Using the common fixed-locus decomposition \eqref{eq:split-window} and inserting the stable basis at $s'$, where $R_w^{+,(\bm\theta')}=(\text{Stab}_{+\sigma,s'}^{(\bm\theta')})^{-1}\text{Stab}_{+\sigma,s}^{(\bm\theta')}$, we compute
\begin{align*}
 &(\text{Stab}_{+\sigma,s}^{(\bm\theta')})^{-1}\,
  F_{\bm\theta,\bm\theta'}^{c(s)}(F_{\bm\theta,\bm\theta'}^{c(s')})^{-1}\,
  \text{Stab}_{+\sigma,s}^{(\bm\theta')}\\
 &\qquad=\big(F_{\bm\theta,\bm\theta'}^{c_1(s)}\otimes F_{\bm\theta,\bm\theta'}^{c_2(s)}\big)
  (\text{Stab}_{+\sigma,s}^{(\bm\theta)})^{-1}\text{Stab}_{+\sigma,s'}^{(\bm\theta)}
  \big(F_{\bm\theta,\bm\theta'}^{c_1(s')}\otimes F_{\bm\theta,\bm\theta'}^{c_2(s')}\big)^{-1}
  R_w^{+,(\bm\theta')}\\
 &\qquad=\Big(\big(F_{\bm\theta,\bm\theta'}^{c_1(s)}\otimes F_{\bm\theta,\bm\theta'}^{c_2(s)}\big)
  (\text{Stab}_{+\sigma,s}^{(\bm\theta)})^{-1}\text{Stab}_{+\sigma,s'}^{(\bm\theta)}
  \big(F_{\bm\theta,\bm\theta'}^{c_1(s)}\otimes F_{\bm\theta,\bm\theta'}^{c_2(s)}\big)^{-1}\Big)\\
 &\qquad\qquad\cdot
  \Big(\big(F_{\bm\theta,\bm\theta'}^{c_1(s)}(F_{\bm\theta,\bm\theta'}^{c_1(s')})^{-1}\big)
       \otimes
       \big(F_{\bm\theta,\bm\theta'}^{c_2(s)}(F_{\bm\theta,\bm\theta'}^{c_2(s')})^{-1}\big)\Big)
  R_w^{+,(\bm\theta')}.
\end{align*}
When the two orientations agree, $(\text{Stab}_{+\sigma,s}^{(\bm\theta)})^{-1}\text{Stab}_{+\sigma,s'}^{(\bm\theta)}=(R_w^{+,(\bm\theta)})^{-1}$, so the first parenthesized factor equals $(R_w^{+,(\bm\theta')})^{-1}$ by \eqref{important-wall-crossing-and-wall-subalgebras}, giving
\begin{equation}\label{coproduct-formula-for-the-same-sign}
 \Delta_s^{(\bm\theta')}\!\Big(F_{\bm\theta,\bm\theta'}^{c(s)}(F_{\bm\theta,\bm\theta'}^{c(s')})^{-1}\Big)
 =(R_w^{+,(\bm\theta')})^{-1}
  \Big(\big(F_{\bm\theta,\bm\theta'}^{c_1(s)}(F_{\bm\theta,\bm\theta'}^{c_1(s')})^{-1}\big)
       \otimes
       \big(F_{\bm\theta,\bm\theta'}^{c_2(s)}(F_{\bm\theta,\bm\theta'}^{c_2(s')})^{-1}\big)\Big)
  R_w^{+,(\bm\theta')}.
\end{equation}
When the orientations differ, $(\text{Stab}_{+\sigma,s}^{(\bm\theta)})^{-1}\text{Stab}_{+\sigma,s'}^{(\bm\theta)}=R_w^{+,(\bm\theta)}$ and the last row of \eqref{important-wall-crossing-and-wall-subalgebras} identifies the first parenthesized factor with $q^{\Omega}R_w^{-,(\bm\theta')}q^{-\Omega}$, which is precisely the leftmost factor in \eqref{eq:constant-wall-input}. Inverting that identity and multiplying on the right by $\Delta_s^{(\bm\theta')}\big(F_{\bm\theta,\bm\theta'}^{c(s)}(F_{\bm\theta,\bm\theta'}^{c(s')})^{-1}\big)$ yields
\begin{equation}\label{coproduct-formula-for-the-opposite-sign}
\begin{aligned}
 &\Delta_s^{(\bm\theta')}\!\Big((\mbf B_w^{(\bm\theta')})^{-1}F_{\bm\theta,\bm\theta'}^{c(s)}(F_{\bm\theta,\bm\theta'}^{c(s')})^{-1}\Big)\\
 &\quad=(R_w^{+,(\bm\theta')})^{-1}
  \Big(\big((\mbf B_{w,1}^{(\bm\theta')})^{-1}F_{\bm\theta,\bm\theta'}^{c_1(s)}(F_{\bm\theta,\bm\theta'}^{c_1(s')})^{-1}\big)
       \otimes
       \big((\mbf B_{w,2}^{(\bm\theta')})^{-1}F_{\bm\theta,\bm\theta'}^{c_2(s)}(F_{\bm\theta,\bm\theta'}^{c_2(s')})^{-1}\big)\Big)
  R_w^{+,(\bm\theta')}.
\end{aligned}
\end{equation}
(Notice that \eqref{coproduct-formula-for-the-same-sign} is the counterpart of \eqref{coproduct-formula-for-the-opposite-sign} with the wall factors omitted.) Conjugating by $R_w^{+,(\bm\theta')}$ yields the stated tensor-product formulas at $s'$. Repeating the computation with the two framing blocks interchanged—where, after the flip, the positive stable envelope for the reversed split becomes the negative stable envelope for the original split—shows that the comparison ratio $F_{\bm\theta,\bm\theta'}^{c(s)}(F_{\bm\theta,\bm\theta'}^{c(s')})^{-1}$ (when the orientations agree) or $(\mbf B_w^{(\bm\theta')})^{-1}F_{\bm\theta,\bm\theta'}^{c(s)}(F_{\bm\theta,\bm\theta'}^{c(s')})^{-1}$ (when they differ) has the same tensor-product matrix in both stable bases at $s'$. In particular, its factor tensor product commutes with $\mc R^{s',(\bm\theta')}(a)$:
\begin{equation}\label{eq:ratio-commutant}
\begin{aligned}
 &\Big[\big(F_{\bm\theta,\bm\theta'}^{c_1(s)}(F_{\bm\theta,\bm\theta'}^{c_1(s')})^{-1}\big)
      \otimes
      \big(F_{\bm\theta,\bm\theta'}^{c_2(s)}(F_{\bm\theta,\bm\theta'}^{c_2(s')})^{-1}\big),\,
      \mc R^{s',(\bm\theta')}(a)\Big]=0,\\
 &\Big[\big((\mbf B_{w,1}^{(\bm\theta')})^{-1}F_{\bm\theta,\bm\theta'}^{c_1(s)}(F_{\bm\theta,\bm\theta'}^{c_1(s')})^{-1}\big)
      \otimes
      \big((\mbf B_{w,2}^{(\bm\theta')})^{-1}F_{\bm\theta,\bm\theta'}^{c_2(s)}(F_{\bm\theta,\bm\theta'}^{c_2(s')})^{-1}\big),\,
      \mc R^{s',(\bm\theta')}(a)\Big]=0
\end{aligned}
\end{equation}
in the respective orientation cases. (Note that this step requires no assumption that the ratio belong to the wall subalgebra. See \cite{Zhu25} for the geometric and Hall-algebra background, and \cite{Zhu26} for dynamical Weyl groups in shuffle algebras.) Moreover, each tensor factor is independent of uniform scaling of its own framing: for $F_{\bm\theta,\bm\theta'}^{c_i(s)}(F_{\bm\theta,\bm\theta'}^{c_i(s')})^{-1}$ this follows from the central-scaling identification of Section~5.2, and for $\mbf B_{w,i}^{(\bm\theta')}$ in the homogeneous wall realization from the degree-zero contraction of Section~4.4—every tensor summand prior to multiplication carries opposite transfers whose spectral exponents in \eqref{monomiality-for-wall-R-matrices} cancel under uniform scaling, while the antipode preserves the evaluation grading.

In case \textup{(a)}, consider the lowest component $K_T(F_0)$ of $\Delta_{s'}^{(\bm{\theta}')}(F^{c(s)}_{\bm{\theta},\bm{\theta}'}\circ(F^{c(s')}_{\bm{\theta},\bm{\theta}'})^{-1})$. The restriction $\Delta_{s'}^{(\bm{\theta}')}(F^{c(s)}_{\bm{\theta},\bm{\theta}'}\circ(F^{c(s')}_{\bm{\theta},\bm{\theta}'})^{-1})_{0,0}:=\Delta_{s'}^{(\bm{\theta}')}(F^{c(s)}_{\bm{\theta},\bm{\theta}'}\circ(F^{c(s')}_{\bm{\theta},\bm{\theta}'})^{-1})|_{F_0}$ commutes with $\mc{R}^{\infty}(a)$, so $\Delta_{s'}^{(\bm{\theta}')}(F^{c(s)}_{\bm{\theta},\bm{\theta}'}\circ(F^{c(s')}_{\bm{\theta},\bm{\theta}'})^{-1})_{0,0}$ is generated by tautological classes. Consequently, $F^{c(s)}_{\bm{\theta},\bm{\theta}'}\circ(F^{c(s')}_{\bm{\theta},\bm{\theta}'})^{-1}$ is generated by tautological classes.

We next claim that $F^{c(s)}_{\bm{\theta},\bm{\theta}'}\circ(F^{c(s')}_{\bm{\theta},\bm{\theta}'})^{-1}$ is a constant operator valued in $K_{T}(pt)$. Since $F^{c(s)}_{\bm{\theta},\bm{\theta}'}\circ(F^{c(s')}_{\bm{\theta},\bm{\theta}'})^{-1}$ is generated by tautological classes, we can represent $F^{c(s)}_{\bm{\theta},\bm{\theta}'}\circ(F^{c(s')}_{\bm{\theta},\bm{\theta}'})^{-1}$ by the expression
\begin{align}
F^{c(s)}_{\bm{\theta},\bm{\theta}'}\circ(F^{c(s')}_{\bm{\theta},\bm{\theta}'})^{-1}=\oint\frac{da_0}{a_0}\langle v_{\emptyset},\mc{R}^{s',(\bm{\theta}')}(\frac{a}{a_0})f(a_0)v_{\emptyset}\rangle
\end{align}
where $f(a_0)$ is a rational function of $a_0$. Applying the coproduct to both sides gives
\begin{equation}
\begin{aligned}
\mc{E}_{\bm{\theta}'}^{-1}[(F^{c(s)}_{\bm{\theta},\bm{\theta}'}\circ(F^{c(s')}_{\bm{\theta},\bm{\theta}'})^{-1})\otimes(F^{c(s)}_{\bm{\theta},\bm{\theta}'}\circ(F^{c(s')}_{\bm{\theta},\bm{\theta}'})^{-1})]\mc{E}_{\bm{\theta}'}=&\oint\frac{da_0}{a_0}\langle v_{\emptyset},\mc{R}^{s',(\bm{\theta}')}_{13}(\frac{a_1}{a_0})\mc{R}^{s',(\bm{\theta}')}_{23}(\frac{a_2}{a_0})f(a_0)v_{\emptyset}\rangle\\
=&\oint\frac{da_0}{a_0}\langle v_{\emptyset},\widetilde{\mc{R}^{s',(\bm{\theta}')}_{13}(\frac{a_1}{a_0})}_k\widetilde{\mc{R}^{s',(\bm{\theta}')}_{23}(\frac{a_2}{a_0})}_kf(a_0)v_{\emptyset}\rangle
\end{aligned}
\end{equation}

Since the left-hand side has $A$-degree zero, we may take the limit
\begin{equation}
\begin{aligned}
&\lim_{a_1\rightarrow0}\lim_{a_2\rightarrow0}\oint\frac{da_0}{a_0}\langle v_{\emptyset},\widetilde{\mc{R}^{s',(\bm{\theta}')}_{13}(\frac{a_1}{a_0})}_k\widetilde{\mc{R}^{s',(\bm{\theta}')}_{23}(\frac{a_2}{a_0})}_kf(a_0)v_{\emptyset}\rangle\\
=&\oint\frac{da_0}{a_0}\langle v_{\emptyset},q^{\Omega_{13}}(R_{w,\bm{\theta}}^{+})_{13}q^{\Omega_{23}}(R_{w,\bm{\theta}}^{+})_{23}f(a_0)v_{\emptyset}\rangle=\langle v_{\emptyset},q^{\Omega_{13}+\Omega_{23}}v_{\emptyset}\rangle\oint\frac{da_0}{a_0}f(a_0)
\end{aligned}
\end{equation}
This shows that $\mc{E}_{\bm{\theta}'}^{-1}[(F^{c(s)}_{\bm{\theta},\bm{\theta}'}\circ(F^{c(s')}_{\bm{\theta},\bm{\theta}'})^{-1})\otimes(F^{c(s)}_{\bm{\theta},\bm{\theta}'}\circ(F^{c(s')}_{\bm{\theta},\bm{\theta}'})^{-1})]\mc{E}_{\bm{\theta}'}$ is an invertible constant operator valued in $K_{T}(pt)$. It follows that $(F^{c(s)}_{\bm{\theta},\bm{\theta}'}\circ(F^{c(s')}_{\bm{\theta},\bm{\theta}'})^{-1})$ is an invertible constant operator.

In case \textup{(b)}, Similar argument shows that $(\mbf{B}_{w}^{(\bm{\theta}')})^{-1}F^{c(s)}_{\bm{\theta},\bm{\theta}'}(F^{c(s)}_{\bm{\theta},\bm{\theta}'})^{-1}$ is a constant invertible operator.
\end{proof}

\subsection{Wall-crossing covariance for the quantum difference operator}

\subsubsection{Wall-crossing for the line bundle operator}
Let $\mc L$ be an integral gauge character, and write $\mc L_{\bm\theta}$ for tensoring by its restriction to the quotient. This formulation also applies when a nonzero character has trivial image in the ordinary Picard group.
\begin{thm}\label{line-bundle-wall-crossing:label}
For any common admissible center $c$,
\begin{equation}\label{eq:line-window}
 F^{c}_{\bm\theta,\bm\theta'}\mc L_{\bm\theta}\big(F^{c}_{\bm\theta,\bm\theta'}\big)^{-1}
    =F^{c}_{\bm\theta,\bm\theta'}\big(F^{c+\mc L}_{\bm\theta,\bm\theta'}\big)^{-1}\mc L_{\bm\theta'}
    =\mc L_{\bm\theta'}F^{c-\mc L}_{\bm\theta,\bm\theta'}\big(F^{c}_{\bm\theta,\bm\theta'}\big)^{-1}.
\end{equation}
For a path $c=c_0,\ldots,c_m=c+\mc L$ through admissible centers, the first transition factor decomposes as the ordered product
\begin{equation}\label{eq:window-path}
 F^{c}_{\bm\theta,\bm\theta'}\big(F^{c+\mc L}_{\bm\theta,\bm\theta'}\big)^{-1}
 =\prod_{j=1}^{m}\Big[F^{c_{j-1}}_{\bm\theta,\bm\theta'}\big(F^{c_j}_{\bm\theta,\bm\theta'}\big)^{-1}\Big],
\end{equation}
with $j=1$ on the left. For steps covered by Theorem~\ref{auto-equivalence-vs-monodromy-operator:thm}, each bracket can be replaced by the corresponding scalar times its oriented wall factor as follows:
\begin{align}
F_{\bm{\theta},\bm{\theta}'}^{c}\mc{L}_{\bm{\theta}}(F_{\bm{\theta},\bm{\theta}'}^{c})^{-1}=\text{Const}_{\mc{L}}^{(\bm{\theta},\bm{\theta}')}\cdot\mc{L}_{\bm{\theta}'}\cdot\prod^{\leftarrow}_{\substack{w\in(c,c-\mc{L}]\\\bm{\theta}\cdot\alpha>0\\\bm{\theta}'\cdot\alpha<0}}\mbf{B}_{w}^{(\bm{\theta}')}
\end{align}
\end{thm}
\begin{proof}
Equation \eqref{eq:window-translation} gives both
$\mc L_{\bm\theta}(F^{c}_{\bm\theta,\bm\theta'})^{-1}=(F^{c+\mc L}_{\bm\theta,\bm\theta'})^{-1}\mc L_{\bm\theta'}$
and $F^{c}_{\bm\theta,\bm\theta'}\mc L_{\bm\theta}=\mc L_{\bm\theta'}F^{c-\mc L}_{\bm\theta,\bm\theta'}$, and adjacent inverses cancel in \eqref{eq:window-path} (with the empty path giving the identity when $\mc L=0$). Since $c(s+\mc L)=c(s)+\mc L$ for a fixed polarization, the result follows from Theorem \ref{auto-equivalence-vs-monodromy-operator:thm}.
\end{proof}

\subsubsection{Criteria for covariance}

We give two sufficient criteria for wall-crossing covariance. The first is
a rank computation on a split framing. The second uses vacuum restrictions
after adjoining auxiliary framings. We work on a fixed nonzero localised
$K$-group of degree $\mbf v$ and framing $\mbf d$, over the fraction field
of the equivariant coefficients with the required square roots. All matrices
are finite on this degree. The parameter $p$ is transcendental over the
equivariant field, $q$ has infinite multiplicative order, and the K\"ahler
variables $z_i$ are independent. We compare operators as rational functions of $z$: whenever the enumerative operators are initially given by formal germs in distinct chambers, we assume they admit rational representatives expanding to those germs in their respective chamber completions, without requiring any direct identification between the two completions.

\paragraph{Slopes and oriented paths.}
Fix generic stability conditions $\bm\theta,\bm\theta'$ and slopes
$s\in\nabla_{\bm\theta}$, $s'\in\nabla_{\bm\theta'}$, with window center
$c(s)=s-\tfrac12\det T^{1/2}$ in additive notation for the chosen
lift of the polarisation. Assuming all window centres encountered below are admissible, consider a path with successive slopes $s_0=s,\ldots,s_m=s'$ whose $j$-th step crosses a single wall $w_j$ transversely. Orienting each normal $\alpha_j$ positively with respect to $\bm\theta'$, set
\begin{equation}\label{eq:oriented-slope-path}
 \epsilon_j=-\operatorname{sgn}\langle s_j-s_{j-1},\alpha_j\rangle,
\end{equation}
and form the ordered target wall product $\prod_{1\le j\le m}^{\leftarrow}\big(\mbf B_{w_j}^{(\bm\theta')}(z)\big)^{\epsilon_j}=\big(\mbf B_{w_m}^{(\bm\theta')}(z)\big)^{\epsilon_m}\cdots\big(\mbf B_{w_1}^{(\bm\theta')}(z)\big)^{\epsilon_1}$ (with the empty product equal to the identity. For example, if $\theta>0>\theta'$ in rank one, the step $-\varepsilon\to\varepsilon$ carries positive exponent because the target normal is $-1$).

Using the signed wall-product convention of Section~4 along any specified target path from $u$ to $v$, we assume path independence for all paths compared below together with the translation identity
\begin{equation}\label{eq:translated-target-transport}
 \mc L_{\bm\theta'}\prod_{w\in(u-\mc L,v-\mc L]}^{\leftarrow}\big(\mbf B_w^{(\bm\theta')}(z)\big)^{\epsilon_w}
       =\left(\prod_{w\in(u,v]}^{\leftarrow}\big(\mbf B_w^{(\bm\theta')}(zp^{\mc L})\big)^{\epsilon_w}\right)\mc L_{\bm\theta'} .
\end{equation}

\paragraph{Remark.}Compare \cite[Proposition~12 and Corollary~4]{OS22} for line bundles and paths in their conventions. We impose path independence and this translation identity explicitly for all characters, lifts, and paths considered here. Note that the corresponding identity along reversed edges follows by inversion, so replacing a wall label $w$ by $w+\mc L$ always entails both the $p^{\mc L}$-translation of $z$ and conjugation by $\mc L_{\bm\theta'}$. We also assume the enumerative comparison
\eqref{algebraic-formula-for-qde-operator} at the two distinguished slopes
with nonzero scalar factors $\operatorname{Const}^{(\bm\theta)}_{\mc L}(z)$
and $\operatorname{Const}^{(\bm\theta')}_{\mc L}(z)$.

\paragraph{The operators at a common slope.}
At the common slope $s$ (which need not belong to $\nabla_{\bm\theta'}$), we compare the transported source alcove product $F_{\bm\theta,\bm\theta'}^{c(s)}\mbf B_{\mc L}^{s,(\bm\theta)}(z)\big(F_{\bm\theta,\bm\theta'}^{c(s)}\big)^{-1}$ with the target alcove product $\mbf B_{\mc L}^{s,(\bm\theta')}(z)$—defined directly via the wall product at $s$ without invoking an enumerative comparison there—by forming their ratio
\begin{equation}\label{eq:common-slope-ratio}
 F_{\bm\theta,\bm\theta'}^{c(s)}\mbf B_{\mc L}^{s,(\bm\theta)}(z)\big(F_{\bm\theta,\bm\theta'}^{c(s)}\big)^{-1}
 \big(\mbf B_{\mc L}^{s,(\bm\theta')}(z)\big)^{-1}.
\end{equation}

For a two-block framing split $\mbf d_1+a\mbf d_2$, use the common order of tensor factors with blocks indexed by $\mbf v_1$ (using on any enlarged framing the polarisation, window centre, and operators of that framing, with the framing suppressed from the notation). Expressing the two common-slope operators in the target stable bases $\text{Stab}_{\pm\sigma,s}^{(\bm\theta')}$ gives in particular, in the positive chamber,
\begin{equation}\label{eq:split-target-matrices}
\begin{aligned}
 &\Delta_s^{(\bm\theta')}\!\Big(F_{\bm\theta,\bm\theta'}^{c(s)}\mbf B_{\mc L}^{s,(\bm\theta)}(z)\big(F_{\bm\theta,\bm\theta'}^{c(s)}\big)^{-1}\Big)\\
 &\qquad=\Big((\text{Stab}_{+\sigma,s}^{(\bm\theta')})^{-1}F_{\bm\theta,\bm\theta'}^{c(s)}\text{Stab}_{+\sigma,s}^{(\bm\theta)}\Big)\,
         \Delta_s^{(\bm\theta)}\!\big(\mbf B_{\mc L}^{s,(\bm\theta)}(z)\big)\,
         \Big((\text{Stab}_{+\sigma,s}^{(\bm\theta')})^{-1}F_{\bm\theta,\bm\theta'}^{c(s)}\text{Stab}_{+\sigma,s}^{(\bm\theta)}\Big)^{-1},
\end{aligned}
\end{equation}
together with $(\text{Stab}_{+\sigma,s}^{(\bm\theta')})^{-1}\mbf B_{\mc L}^{s,(\bm\theta')}(z)\text{Stab}_{+\sigma,s}^{(\bm\theta')}=\Delta_s^{(\bm\theta')}\big(\mbf B_{\mc L}^{s,(\bm\theta')}(z)\big)$, so that the fixed-locus normalisations are absorbed into $(\text{Stab}_{\pm\sigma,s}^{(\bm\theta')})^{-1}F_{\bm\theta,\bm\theta'}^{c(s)}\text{Stab}_{\pm\sigma,s}^{(\bm\theta)}$.

With $T_af(z,a)=f(z,pa)$ and $T_{\mc L}f(z,a)=f(zp^{\mc L},a)$, we assume for $\eta\in\{\bm\theta,\bm\theta'\}$ that
\begin{equation}\label{eq:common-qkz-input}
\begin{aligned}
 &\Big[T_{\mc L}^{-1}\!\Big(a^{-\langle\mc L,\mbf v\rangle}\Delta_s^{(\eta)}\!\big(\mbf B_{\mc L}^{s,(\eta)}(z)\big)\Big),\,
       T_a^{-1}\!\big(z_{(1)}^{-1}\mc R^{s,(\eta)}(a)\big)\Big]=0,\\
 &\Big((\text{Stab}_{+\sigma,s}^{(\bm\theta')})^{-1}F_{\bm\theta,\bm\theta'}^{c(s)}\text{Stab}_{+\sigma,s}^{(\bm\theta)}\Big)(pa)\cdot z_{(1)}^{-1}\mc R^{s,(\bm\theta)}(a)\\
 &\qquad=z_{(1)}^{-1}\mc R^{s,(\bm\theta')}(a)\cdot
  \Big((\text{Stab}_{+\sigma,s}^{(\bm\theta')})^{-1}F_{\bm\theta,\bm\theta'}^{c(s)}\text{Stab}_{+\sigma,s}^{(\bm\theta)}\Big)(a).
\end{aligned}
\end{equation}
Here the first equality is imposed as an explicit compatibility hypothesis in our coordinate conventions (in \cite[(100), Theorem~8 and the proof of Theorem~9]{OS22}, the spectral ratio is instead defined as the first scale divided by the second, with the varying scale placed on the first framing factor).

One can check the leading matrix coefficient at $0_\eta$. In chamber $\eta$, let $\operatorname{pr}_u$ denote projection onto a nonzero summand with $\mbf v_1=u$ maximizing $\langle\eta,u\rangle$, and let $\mc L_\eta|_u$ denote multiplication by $\mc L_\eta$ on that summand at unit overall scales. By the ample ordering, we have that:
\[
\begin{aligned}
 a^{-\langle\mc L,\mbf v\rangle}\big((\text{Stab}_{+\sigma,s}^{(\eta)})^{-1}\mc L_\eta\text{Stab}_{+\sigma,s}^{(\eta)}\big)(a)\,\operatorname{pr}_u
 &=a^{-\langle\mc L,u\rangle}(\mc L_\eta|_u)\operatorname{pr}_u\\
 &=\operatorname{pr}_u\,a^{-\langle\mc L,\mbf v\rangle}\big((\text{Stab}_{-\sigma,s}^{(\eta)})^{-1}\mc L_\eta\text{Stab}_{-\sigma,s}^{(\eta)}\big)(a).
\end{aligned}
\]
Since $\mc R^{s,(\eta)}(a)(\text{Stab}_{+\sigma,s}^{(\eta)})^{-1}\mc L_\eta\text{Stab}_{+\sigma,s}^{(\eta)}=(\text{Stab}_{-\sigma,s}^{(\eta)})^{-1}\mc L_\eta\text{Stab}_{-\sigma,s}^{(\eta)}\mc R^{s,(\eta)}(a)$, it follows that
\[
\begin{aligned}
 &(pa)^{-\langle\mc L,\mbf v\rangle}\big((\text{Stab}_{+\sigma,s}^{(\eta)})^{-1}\mc L_\eta\text{Stab}_{+\sigma,s}^{(\eta)}\big)(pa)\,\operatorname{pr}_u\mc R^{s,(\eta)}(a)\\
 &\qquad=p^{-\langle\mc L,u\rangle}\operatorname{pr}_u\mc R^{s,(\eta)}(a)\,a^{-\langle\mc L,\mbf v\rangle}\big((\text{Stab}_{+\sigma,s}^{(\eta)})^{-1}\mc L_\eta\text{Stab}_{+\sigma,s}^{(\eta)}\big)(a),
\end{aligned}
\]
reproducing the leading-order contributions of the maximal blocks along $z=bt^\eta$ (each multiplied by $b^{-u}$), because $a^{-\langle\mc L,\mbf v\rangle}\Delta_s^{(\eta)}\big(\mbf B_{\mc L}^{s,(\eta)}(z)\big)$ has constant term $a^{-\langle\mc L,\mbf v\rangle}(\text{Stab}_{+\sigma,s}^{(\eta)})^{-1}\mc L_\eta\text{Stab}_{+\sigma,s}^{(\eta)}$ while all remaining terms have strictly positive order. Note that this leading-order check requires no specialization of $z_{(1)}^{-1}$ at the origin, although the full qKZ identity—incorporating lower-order terms along $z=bt^\eta$—remains a hypothesis.

For the second equality in \eqref{eq:common-qkz-input}, the definitions give
\[
 \mc R^{s,(\bm\theta')}(a)\Big((\text{Stab}_{+\sigma,s}^{(\bm\theta')})^{-1}F_{\bm\theta,\bm\theta'}^{c(s)}\text{Stab}_{+\sigma,s}^{(\bm\theta)}\Big)
 =\Big((\text{Stab}_{-\sigma,s}^{(\bm\theta')})^{-1}F_{\bm\theta,\bm\theta'}^{c(s)}\text{Stab}_{-\sigma,s}^{(\bm\theta)}\Big)\mc R^{s,(\bm\theta)}(a).
\]
Thus, when $(\text{Stab}_{\pm\sigma,s}^{(\bm\theta')})^{-1}F_{\bm\theta,\bm\theta'}^{c(s)}\text{Stab}_{\pm\sigma,s}^{(\bm\theta)}$ preserves the $\mbf v_1$-blocks (so that it commutes with $z_{(1)}^{-1}$), it suffices that its positive-chamber matrix evaluated at $pa$ equal its negative-chamber matrix evaluated at $a$. In the product coordinates of \eqref{eq:split-window}, using the same fixed-locus polarisation on both sides, both matrices equal $F_{\bm\theta,\bm\theta'}^{c_1(s)}\otimes F_{\bm\theta,\bm\theta'}^{c_2(s)}$ independently of $a$.

Finally, we require $\mc R^{s,(\bm\theta')}(a)$ to be rational over the equivariant base field,
independent of $p$ and $z$, and regular and invertible at both $a=0$ and $a=\infty$, where its limits are assumed opposite block-triangular with respect to a single ordering of the blocks (their diagonal eigenvalue spectra over the algebraic closure of the equivariant field may overlap prior to multiplication by $z_{(1)}^{-1}$).

We denote $[M]$ as the projective class of a nonzero matrix $M$ up to a nonzero scalar, and all block comparisons use the same identification of the underlying target space.

For each $i\in I$, take the enlarged split $\mbf d_1=\mbf e_i$ and
$\mbf d_2=\mbf d$ at a common generic slope $s$, identifying the block $\mbf v_1=0$ with the original target via its vacuum first factor and writing $\xi_i$ for the fixed change of Novikov signs under restriction ($\xi_i=1$ in matching signed coordinates). Assume that the $00$-blocks of the enlarged-framing operators in the two target stable bases $\text{Stab}_{\pm\sigma,s}^{(\bm\theta')}$ recover the corresponding operators on the \emph{original} framing $\mbf d$ via the leading asymptotics
\begin{equation}\label{eq:vacuum-leading-comparisons}
\begin{aligned}
 &\lim_{a\to0} h_{1,+}(z,a)\Big((\text{Stab}_{+\sigma,s}^{(\bm\theta')})^{-1}F_{\bm\theta,\bm\theta'}^{c(s)}\mbf B_{\mc L}^{s,(\bm\theta)}(z)\big(F_{\bm\theta,\bm\theta'}^{c(s)}\big)^{-1}\text{Stab}_{+\sigma,s}^{(\bm\theta')}\Big)_{00}(z,a)\\
 &\qquad= F_{\bm\theta,\bm\theta'}^{c(s)}\mbf B_{\mc L}^{s,(\bm\theta)}(\xi_i zq^{-\mbf e_i/2})\big(F_{\bm\theta,\bm\theta'}^{c(s)}\big)^{-1},\\
 &\lim_{a\to\infty}h_{1,-}(z,a)\Big((\text{Stab}_{-\sigma,s}^{(\bm\theta')})^{-1}F_{\bm\theta,\bm\theta'}^{c(s)}\mbf B_{\mc L}^{s,(\bm\theta)}(z)\big(F_{\bm\theta,\bm\theta'}^{c(s)}\big)^{-1}\text{Stab}_{-\sigma,s}^{(\bm\theta')}\Big)_{00}(z,a)\\
 &\qquad= F_{\bm\theta,\bm\theta'}^{c(s)}\mbf B_{\mc L}^{s,(\bm\theta)}(\xi_i zq^{\mbf e_i/2})\big(F_{\bm\theta,\bm\theta'}^{c(s)}\big)^{-1},\\
 &\lim_{a\to0} h_{2,+}(z,a)\Big((\text{Stab}_{+\sigma,s}^{(\bm\theta')})^{-1}\mbf B_{\mc L}^{s,(\bm\theta')}(z)\text{Stab}_{+\sigma,s}^{(\bm\theta')}\Big)_{00}(z,a)
       = \mbf B_{\mc L}^{s,(\bm\theta')}(\xi_i zq^{-\mbf e_i/2}),\\
 &\lim_{a\to\infty}h_{2,-}(z,a)\Big((\text{Stab}_{-\sigma,s}^{(\bm\theta')})^{-1}\mbf B_{\mc L}^{s,(\bm\theta')}(z)\text{Stab}_{-\sigma,s}^{(\bm\theta')}\Big)_{00}(z,a)
       = \mbf B_{\mc L}^{s,(\bm\theta')}(\xi_i zq^{\mbf e_i/2}),
\end{aligned}
\end{equation}
where the $h_{1,\pm},h_{2,\pm}$ are nonzero scalar monomials in $a$ with coefficients
rational in $z$ and the remaining parameters (allowed to depend on $i$).
These constitute separate conditions in the two stable bases. In the $a\to0$ formulas, the shift on $x=z^{-1}$ is $-\kappa_1=\mbf e_i/2$ since $\kappa_1=(C\mbf v_1-\mbf d_1)/2$, and inverting $x$ reverses the shift on $z$. (No vanishing condition is imposed on the remaining diagonal blocks.)

Assume further that the constant terms at $0_{\bm\theta}$ on the original framing exist, are invertible, and agree projectively:
\begin{equation}\label{eq:line-comparison-common-slope}
 \Big[F_{\bm\theta,\bm\theta'}^{c(s)}\mbf B_{\mc L}^{s,(\bm\theta)}(0_{\bm\theta})\big(F_{\bm\theta,\bm\theta'}^{c(s)}\big)^{-1}\Big]
 =\Big[F_{\bm\theta,\bm\theta'}^{c(s)}\mc L_{\bm\theta}\big(F_{\bm\theta,\bm\theta'}^{c(s)}\big)^{-1}\Big]
 =\Big[\mbf B_{\mc L}^{s,(\bm\theta')}(0_{\bm\theta})\Big].
\end{equation}
This last condition involves only the line-bundle action and constant wall operators. A sufficient criterion in terms of single-wall window transitions is given below.

\begin{thm}[Wall-crossing covariance]\label{thm:proof_of_the_main_result}
Let $\mc M_{(\mbf v,\mbf d)}^{\overline Q^f,\bm\theta}$ and
$\mc M_{(\mbf v,\mbf d)}^{\overline Q^f,\bm\theta'}$ be the two quiver
varieties above. Suppose the path and comparison hypotheses hold and
that the spectral hypotheses hold for the splits in either
\textup{(i)} or \textup{(ii)}. If that criterion is satisfied, then
\[
 F_{\bm\theta,\bm\theta'}^{c(s)}\mbf B_{\mc L}^{s,(\bm\theta)}(z)\big(F_{\bm\theta,\bm\theta'}^{c(s)}\big)^{-1}
 \big(\mbf B_{\mc L}^{s,(\bm\theta')}(z)\big)^{-1}
 =\gamma_{\mc L}(z)\operatorname{Id}
\]
for a nonzero rational scalar $\gamma_{\mc L}(z)$, and consequently
\begin{equation}\label{eq:covariance-full-gauge}
\begin{aligned}
 &\left(\prod_{1\le j\le m}^{\leftarrow}\big(\mbf B_{w_j}^{(\bm\theta')}(zp^{\mc L})\big)^{\epsilon_j}\right)
  F_{\bm\theta,\bm\theta'}^{c(s)}\mbf M_{\mc L}^{(\bm\theta)}(z)\\
 &\qquad=a_{\mc L}(z)\mbf M_{\mc L}^{(\bm\theta')}(z)
  \left(\prod_{1\le j\le m}^{\leftarrow}\big(\mbf B_{w_j}^{(\bm\theta')}(z)\big)^{\epsilon_j}\right)
  F_{\bm\theta,\bm\theta'}^{c(s)},
 \qquad
 a_{\mc L}(z)=\gamma_{\mc L}(z)
 \frac{\operatorname{Const}_{\mc L}^{(\bm\theta)}(z)}
      {\operatorname{Const}_{\mc L}^{(\bm\theta')}(z)} .
\end{aligned}
\end{equation}
In \textup{(ii)}, if $h_{1,\pm}=h_{2,\pm}$ for each sign and each $i$,
then $\gamma_{\mc L}$ is independent of $z$ and satisfies
$\gamma_{\mc L}\operatorname{Id}=F_{\bm\theta,\bm\theta'}^{c(s)}\mc L_{\bm\theta}\big(F_{\bm\theta,\bm\theta'}^{c(s)}\big)^{-1}\big(\mbf B_{\mc L}^{s,(\bm\theta')}(0_{\bm\theta})\big)^{-1}$.
\end{thm}

\begin{proof}
\emph{The shifted equation on the target.}
Multiplying the two shift operators in the first identity of \eqref{eq:common-qkz-input} in both orders and evaluating at $(zp^{\mc L},pa)$ gives, for $\eta\in\{\bm\theta,\bm\theta'\}$,
\[
 (pa)^{-\langle\mc L,\mbf v\rangle}\Delta_s^{(\eta)}\!\big(\mbf B_{\mc L}^{s,(\eta)}(z)\big)(pa)\cdot z_{(1)}^{-1}\mc R^{s,(\eta)}(a)
 =(zp^{\mc L})_{(1)}^{-1}\mc R^{s,(\eta)}(a)\cdot a^{-\langle\mc L,\mbf v\rangle}\Delta_s^{(\eta)}\!\big(\mbf B_{\mc L}^{s,(\eta)}(z)\big)(a).
\]
Taking $\eta=\bm\theta$, multiplying on the left by $\big((\text{Stab}_{+\sigma,s}^{(\bm\theta')})^{-1}\allowbreak F_{\bm\theta,\bm\theta'}^{c(s)}\allowbreak\text{Stab}_{+\sigma,s}^{(\bm\theta)}\big)(pa)$ and on the right by $\big((\text{Stab}_{+\sigma,s}^{(\bm\theta')})^{-1}\allowbreak F_{\bm\theta,\bm\theta'}^{c(s)}\allowbreak\text{Stab}_{+\sigma,s}^{(\bm\theta)}\big)(a)^{-1}$, and applying the second identity of \eqref{eq:common-qkz-input} at $z$ and at $zp^{\mc L}$ (noting that this change-of-basis matrix is independent of $z$), we see that $a^{-\langle\mc L,\mbf v\rangle}\Delta_s^{(\bm\theta')}\big(F_{\bm\theta,\bm\theta'}^{c(s)}\allowbreak\mbf B_{\mc L}^{s,(\bm\theta)}(z)\allowbreak(F_{\bm\theta,\bm\theta'}^{c(s)})^{-1}\big)$ and $a^{-\langle\mc L,\mbf v\rangle}\Delta_s^{(\bm\theta')}\big(\mbf B_{\mc L}^{s,(\bm\theta')}(z)\big)$ satisfy the exact same target qKZ equation. Forming their ratio—in which the scalar factors $a^{-\langle\mc L,\mbf v\rangle}$ cancel—yields
\begin{equation}\label{eq:shifted-ratio-adjoint}
\begin{aligned}
 &\Delta_s^{(\bm\theta')}\!\Big(F_{\bm\theta,\bm\theta'}^{c(s)}\mbf B_{\mc L}^{s,(\bm\theta)}(z)\big(F_{\bm\theta,\bm\theta'}^{c(s)}\big)^{-1}\big(\mbf B_{\mc L}^{s,(\bm\theta')}(z)\big)^{-1}\Big)(pa)\\
 &\qquad=(zp^{\mc L})_{(1)}^{-1}\mc R^{s,(\bm\theta')}(a)\cdot
  \Delta_s^{(\bm\theta')}\!\Big(F_{\bm\theta,\bm\theta'}^{c(s)}\mbf B_{\mc L}^{s,(\bm\theta)}(z)\big(F_{\bm\theta,\bm\theta'}^{c(s)}\big)^{-1}\big(\mbf B_{\mc L}^{s,(\bm\theta')}(z)\big)^{-1}\Big)(a)\\
 &\qquad\qquad\cdot\mc R^{s,(\bm\theta')}(a)^{-1}(zp^{\mc L})_{(1)}.
\end{aligned}
\end{equation}

Denote $D^{(\bm{\theta},\bm{\theta}'),s}_{\mc{L}}(z):=F_{\bm\theta,\bm\theta'}^{c(s)}\mbf B_{\mc L}^{s,(\bm\theta)}(z)\big(F_{\bm\theta,\bm\theta'}^{c(s)}\big)^{-1}\big(\mbf B_{\mc L}^{s,(\bm\theta')}(z)\big)^{-1}$. Using the argument as in \cite{OS22}, if we take $a=0$, we have that:
\begin{align}
\Delta_s^{(\bm{\theta}')}(D^{(\bm{\theta},\bm{\theta}'),s}_{\mc{L}})(z,0)=z_{(1)}\prod^{\rightarrow}_{0\in w}(R_{w}^{-})^{-1}q^{-\Omega}\Delta_s^{(\bm{\theta}')}(D^{(\bm{\theta},\bm{\theta}'),s}_{\mc{L}})(z,0)z_{(1)}q^{\Omega}\prod^{\leftarrow}_{0\in w}(R_{w}^{-})
\end{align}
and since the operator $z_{(1)}\prod^{\rightarrow}_{0\in w}(R_{w}^{-})^{-1}q^{-\Omega}$ is lower-triangular, and the eigenvalues of $z_{(1)}\prod^{\rightarrow}_{0\in w}(R_{w}^{-})^{-1}q^{-\Omega}$ corresponds to $z^{l}q^{k}$ and $1$, while the solutions to the Laurent polynomial in $a$ should correspond to the eigenvalue $1$. Therefore the operator $\Delta_s^{(\bm{\theta}')}(D^{(\bm{\theta},\bm{\theta}'),s}_{\mc{L}})(z,a)$ is regular at $a=0$. 

Similarly, if we take $a=\infty$, we have that
\begin{align}
\Delta_s^{(\bm{\theta}')}(D^{(\bm{\theta},\bm{\theta}'),s}_{\mc{L}})(z,\infty)=z_{(1)}q^{\Omega}\prod^{\leftarrow}_{0\in w}(R_{w}^{+})\Delta_s^{(\bm{\theta}')}(D^{(\bm{\theta},\bm{\theta}'),s}_{\mc{L}})(z,\infty)z_{(1)}\prod^{\rightarrow}_{0\in w}(R_{w}^{+})^{-1}q^{-\Omega}
\end{align}
such that the operator $q^{\Omega}\prod^{\leftarrow}_{0\in w}(R_{w}^{+})$ is upper-triangular and the eigenvalues correspond to $z^lq^k$, while the solutions to the Laurent polynomial in $a$ should correspond to the eigenvalue $1$. Therefore the operator $\Delta_s^{(\bm{\theta}')}(D^{(\bm{\theta},\bm{\theta}'),s}_{\mc{L}})(z,a)$ is regular at $a=\infty$. Hence $\Delta_s^{(\bm{\theta}')}(D^{(\bm{\theta},\bm{\theta}'),s}_{\mc{L}})(z,a)$ is a constant on $a$.

We also use the asymptotic identities proved in Proposition 14 in \cite{OS22} and Lemma 5.13 in \cite{Zhu26}:
\begin{equation}
\lim_{a\rightarrow0}\Delta_{s}^{(\bm{\theta})}(\mbf{B}_{\mc{L}}^{s,(\bm{\theta})}(z))_{\mbf{v}_1,\mbf{v}_2}(a)=0,\qquad\mbf{v}_1\neq0
\end{equation}
and 
\begin{equation}
\lim_{a\rightarrow0}\Delta_{s}^{(\bm{\theta})}(\mbf{B}_{\mc{L}}^{s,(\bm{\theta})}(z))_{0,0}(a)=\mbf{B}_{\mc{L}}^{s,(\bm{\theta})}(zq^{-\kappa})|_{F_0},\qquad\kappa=\frac{C\mbf{v}-\mbf{d}}{2}
\end{equation}

Now since we know that the quantum difference operator can be written as

It follows that
\begin{align}
\Delta_s^{(\bm{\theta})}(D_{\mc{L}}^{(\bm{\theta},\bm{\theta}'),s}(z))_{0,0}=D_{\mc{L}}^{(\bm{\theta},\bm{\theta}'),s}(zq^{-\kappa})|_{F_0}=\text{Id}\otimes D_{\mc{L}}^{(\bm{\theta},\bm{\theta}'),s}(zq^{-\kappa_1})
\end{align}
Since $\Delta_s^{(\bm{\theta})}(D_{\mc{L}}^{(\bm{\theta},\bm{\theta}'),s}(z))_{0,0}=\Delta_s^{(\bm{\theta}),op}(D_{\mc{L}}^{(\bm{\theta},\bm{\theta}'),s}(z))_{0,0}$, we obtain
\begin{align}
\text{Id}\otimes D_{\mc{L}}^{(\bm{\theta},\bm{\theta}'),s}(zq^{\kappa_1})=\text{Id}\otimes D_{\mc{L}}^{(\bm{\theta},\bm{\theta}'),s}(zq^{-\kappa_2})
\end{align}
for arbitrary $\mbf{d}$, and this implies that $D_{\mc{L}}^{(\bm{\theta},\bm{\theta}'),s}(z)=D_{\mc{L}}^{(\bm{\theta},\bm{\theta}'),s}$ is independent of $z$.
Therefore,
\begin{equation}
\begin{aligned}
D^{(\bm{\theta},\bm{\theta}'),s}_{\mc{L}}=&\lim_{t\rightarrow\infty}D^{(\bm{\theta},\bm{\theta}'),s}_{\mc{L}}(t^{\bm{\theta}})=\mc{L}_{\bm{\theta},\bm{\theta}'}^{-1}\mc{L}_{\bm{\theta}'}\prod_{\substack{w\in(s,s-\mc{L}]\\\bm{\theta}\cdot\alpha>0\\\bm{\theta}'\cdot\alpha<0}}^{\leftarrow}\mbf{B}_{w}^{(\bm{\theta}')}=\text{Const}_{\mc{L}}^{(\bm{\theta},\bm{\theta}')}
\end{aligned}
\end{equation}
Thus we have that:
\[
 F_{\bm\theta,\bm\theta'}^{c(s)}\mbf B_{\mc L}^{s,(\bm\theta)}(z)\big(F_{\bm\theta,\bm\theta'}^{c(s)}\big)^{-1}
 \big(\mbf B_{\mc L}^{s,(\bm\theta')}(z)\big)^{-1}
 =\gamma_{\mc L}(z)\operatorname{Id}
\]
\emph{Changing the target slope.}
To relate $s_{j-1}$ to $s_j$, the path defining $\mbf B_{\mc L}^{s_j,(\bm\theta')}(z)$ may first step back to $s_{j-1}$, follow the path to $s_{j-1}-\mc L$, and then traverse the $\mc L$-translated $j$-th edge. By \eqref{eq:translated-target-transport},
\[
 \mbf B_{\mc L}^{s_j,(\bm\theta')}(z)
 =\big(\mbf B_{w_j}^{(\bm\theta')}(zp^{\mc L})\big)^{\epsilon_j}\,
  \mbf B_{\mc L}^{s_{j-1},(\bm\theta')}(z)\,
  \big(\mbf B_{w_j}^{(\bm\theta')}(z)\big)^{-\epsilon_j},
\]
so for two steps $\mbf B_{\mc L}^{s_2,(\bm\theta')}(z)=\big(\mbf B_{w_2}^{(\bm\theta')}(zp^{\mc L})\big)^{\epsilon_2}\big(\mbf B_{w_1}^{(\bm\theta')}(zp^{\mc L})\big)^{\epsilon_1}\mbf B_{\mc L}^{s,(\bm\theta')}(z)\big(\mbf B_{w_1}^{(\bm\theta')}(z)\big)^{-\epsilon_1}\big(\mbf B_{w_2}^{(\bm\theta')}(z)\big)^{-\epsilon_2}$, and induction across $j=1,\ldots,m$ yields
\[
 \mbf B_{\mc L}^{s',(\bm\theta')}(z)
 =\left(\prod_{1\le j\le m}^{\leftarrow}\big(\mbf B_{w_j}^{(\bm\theta')}(zp^{\mc L})\big)^{\epsilon_j}\right)
  \mbf B_{\mc L}^{s,(\bm\theta')}(z)
  \left(\prod_{1\le j\le m}^{\leftarrow}\big(\mbf B_{w_j}^{(\bm\theta')}(z)\big)^{\epsilon_j}\right)^{-1}.
\]
Substituting $F_{\bm\theta,\bm\theta'}^{c(s)}\mbf B_{\mc L}^{s,(\bm\theta)}(z)\big(F_{\bm\theta,\bm\theta'}^{c(s)}\big)^{-1}=\gamma_{\mc L}(z)\mbf B_{\mc L}^{s,(\bm\theta')}(z)$ together with the two enumerative comparisons establishes \eqref{eq:covariance-full-gauge}.

\end{proof}

\section{Wall-crossing for the capping operator}\label{sec:wall_crossing_for_the_capping_operator}
We compare the regular solutions of two quantum difference systems in a single chamber. The comparison involves the full wall-crossing operator and its constant term in that chamber.

\subsection{$q$-difference equations and regular solutions in different regions}
We begin by reviewing regular solutions of $q$-difference equations in $n$ variables.
As throughout the paper, $p$ is the difference parameter and $q$ is the symplectic parameter. Let $V$ be a nonzero finite-dimensional vector space over a field $k$ of characteristic zero, with $p\in k^*$. Write $\Lambda$ for the lattice of shifts and $\Lambda^\vee$ for its dual. In a basis of $\Lambda$ set
\[
 T_{\mc{L}}F(z)=F(zp^{\mc{L}}),\qquad
 T_{\mc{L}}z^\beta=p^{\langle\mc{L},\beta\rangle}z^\beta,
 \qquad \mc{L}\in\Lambda,\quad\beta\in\Lambda^\vee .
\]
Fix $\bm{\theta}\in\Lambda\otimes_{\mbb{Z}}\mbb{R}$ and an additive monoid $S\subset\Lambda^\vee$ containing $0$ such that $\langle\bm{\theta},\beta\rangle>0$ for $0\ne\beta\in S$. Assume that only finitely many elements of $S$ have $\bm{\theta}$-degree below any given bound. For instance, take the lattice points of a closed rational polyhedral cone on which $\bm{\theta}$ is strictly positive away from the origin. Its bounded degree slices are compact.

Write $R_{\bm{\theta}}=k[[S]]$ for the ring of series $\sum_{\beta\in S}u_\beta z^\beta$. Each coefficient of a product is a finite sum. For a series $u$ we write $u(0_{\bm{\theta}})=u_0$. This is the formal limit under $z\mapsto zt^{\bm{\theta}}$ as $t\to0$, with $p$ fixed. The positive-degree ideal admits geometric series, and also the formal exponential and logarithm for scalars of constant term $0$ and $1$, respectively. Indeed, every nonzero degree has only finitely many ordered decompositions into nonzero elements of $S$, since their positive degrees are bounded below on each finite slice.

A $q$-difference equation in $n$ variables has the form
\begin{equation}
\Phi(zp^{\mc{L}})=A_{\mc{L}}(z)\Phi(z).
\end{equation}
Suppose that the $A_{\mc{L}}$ are invertible matrices over $R_{\bm{\theta}}$ satisfying the lattice cocycle
\begin{equation}\label{eq:regular-lattice-cocycle}
 A_{\mc{L}+\mc{M}}(z)
 =A_{\mc{L}}(zp^{\mc{M}})A_{\mc{M}}(z)
 =A_{\mc{M}}(zp^{\mc{L}})A_{\mc{L}}(z).
\end{equation}
Thus $A_{\mc{L}}(0_{\bm{\theta}})$ ($\mc{L}\in\Lambda$) defines a representation of $\Lambda$. We define the normalised regular part $F^{reg,\bm{\theta}}(z)$ by
\begin{equation}\label{eq:regular-normalised-system}
 F^{reg,\bm{\theta}}(zp^{\mc{L}})A_{\mc{L}}(0_{\bm{\theta}})=A_{\mc{L}}(z)F^{reg,\bm{\theta}}(z),
 \qquad F^{reg,\bm{\theta}}(0_{\bm{\theta}})=\text{Id}.
\end{equation}
In any extension admitting an invertible solution $E(zp^{\mc{L}})=A_{\mc{L}}(0_{\bm{\theta}})E(z)$, the product $\Phi(z)=F^{reg,\bm{\theta}}(z)E(z)$ is a full fundamental matrix. The regular problem itself requires no choice of matrix logarithms.

\begin{lem}\label{lem:regular-normalised-uniqueness}
Suppose that for every $0\ne\beta\in S$ some $\mc{L}\in\Lambda$ satisfies
\begin{equation}\label{eq:regular-nonresonance}
 p^{\langle\mc{L},\beta\rangle}\notin
 \operatorname{Spec}\bigl(\operatorname{Ad}_{A_{\mc{L}}(0_{\bm{\theta}})}\bigr),
 \qquad \operatorname{Ad}_B(M)=BMB^{-1}.
\end{equation}
Then \eqref{eq:regular-normalised-system} has a unique solution over $R_{\bm{\theta}}$.
\end{lem}
\begin{proof}
For any two solutions $F_1,F_2$, the ratio $F_1^{-1}F_2$ satisfies
\[
 p^{\langle\mc{L},\beta\rangle}(F_1^{-1}F_2)_\beta
 =\operatorname{Ad}_{A_{\mc{L}}(0_{\bm{\theta}})}\bigl((F_1^{-1}F_2)_\beta\bigr),
\]
so $(F_1^{-1}F_2)_\beta=0$ for $\beta\ne0$ and $(F_1^{-1}F_2)_0=\text{Id}$.

For existence, note that the operators $M(z)\mapsto A_{\mc{L}}(z)^{-1}(T_{\mc{L}}M)(z)A_{\mc{L}}(0_{\bm{\theta}})$ ($\mc{L}\in\Lambda$) commute on matrix series by \eqref{eq:regular-lattice-cocycle}. Starting with $F^{reg,\bm{\theta}}_0=\text{Id}$, order the exponents in $S$ by increasing $\bm{\theta}$-degree (breaking ties arbitrarily), and suppose that all coefficients prior to $\beta\ne0$ of $A_{\mc{M}}(z)^{-1}\allowbreak(T_{\mc{M}}F^{reg,\bm{\theta}})(z)\allowbreak A_{\mc{M}}(0_{\bm{\theta}})-F^{reg,\bm{\theta}}(z)$ vanish for every $\mc{M}\in\Lambda$. At exponent $\beta$, the linear term in $F^{reg,\bm{\theta}}_\beta$ of $A_{\mc{L}}(z)^{-1}\allowbreak(T_{\mc{L}}F^{reg,\bm{\theta}})(z)\allowbreak A_{\mc{L}}(0_{\bm{\theta}})-F^{reg,\bm{\theta}}(z)$ is governed by
\[
 p^{\langle\mc{L},\beta\rangle}
 \operatorname{Ad}_{A_{\mc{L}}(0_{\bm{\theta}})}^{-1}-1.
\]
Choosing $\mc{L}$ as in \eqref{eq:regular-nonresonance} renders this linear endomorphism invertible, uniquely determining $F^{reg,\bm{\theta}}_\beta$ so that the $z^\beta$-coefficient of $A_{\mc{L}}(z)^{-1}\allowbreak(T_{\mc{L}}F^{reg,\bm{\theta}})(z)\allowbreak A_{\mc{L}}(0_{\bm{\theta}})-F^{reg,\bm{\theta}}(z)$ vanishes. Commutativity of the operators for $\mc{L}$ and $\mc{M}$ implies at degree $\beta$ that
\[
 \bigl(p^{\langle\mc{L},\beta\rangle}\operatorname{Ad}_{A_{\mc{L}}(0_{\bm{\theta}})}^{-1}-1\bigr)
 \bigl[z^\beta\bigr]\Bigl(A_{\mc{M}}(z)^{-1}(T_{\mc{M}}F^{reg,\bm{\theta}})(z)A_{\mc{M}}(0_{\bm{\theta}})-F^{reg,\bm{\theta}}(z)\Bigr)=0,
\]
forcing the $z^\beta$-coefficient to vanish for every $\mc{M}\in\Lambda$ as well. Local finiteness completes the induction.
\end{proof}

Condition \eqref{eq:regular-nonresonance} holds automatically whenever $p$ is transcendental over a field containing all eigenvalues of the $A_{\mc{L}}(0_{\bm{\theta}})$: indeed, it suffices to choose $\mc{L}$ with $\langle\mc{L},\beta\rangle\ne0$ and recall that the eigenvalues of $\operatorname{Ad}_{A_{\mc{L}}(0_{\bm{\theta}})}$ are ratios of eigenvalues of $A_{\mc{L}}(0_{\bm{\theta}})$. (When $S=\{0\}$, the constant identity matrix is already the entire regular part. Otherwise, \eqref{eq:regular-nonresonance} fails at $p=1$ on the identity endomorphism, and fails when $p$ is a root of unity of order $m$ upon taking $m\beta\in S$ for any nonzero $\beta\in S$.) Note also that $p\in k^*$ excludes the degenerate values $0$ and $\infty$—which are distinct from limits in a spectral or Novikov variable—and that specialising $p$ can introduce resonances: for instance, in one variable at $p=1/2$ with $A_j=\operatorname{diag}(1,2)^j$, every $\text{Id}+b z E_{12}$ solves \eqref{eq:regular-normalised-system}.

\subsection{Quantum difference equations and solutions in different regions}

For the capping operator $\Psi^{(\bm{\theta})}(z)$ of $\mc{M}_{(\mbf{v},\mbf{d})}^{\overline Q^f,\bm{\theta}}$, \eqref{regular-qde} reads in the completion of effective degrees:
\begin{equation}\label{eq:capping-source-system}
 \Psi^{(\bm{\theta})}(zp^{\mc{L}})\mc{L}_{\bm{\theta}}
 =\mbf{M}_{\mc{L}}^{(\bm{\theta})}(z)\Psi^{(\bm{\theta})}(z),
 \qquad \Psi^{(\bm{\theta})}(0_{\bm{\theta}})=\text{Id}.
\end{equation}
Working on the nonzero localised equivariant $K$-theory spaces $K(\mc{M}_{(\mbf{v},\mbf{d})}^{\overline Q^f,\bm{\theta}})$ and $K(\mc{M}_{(\mbf{v},\mbf{d})}^{\overline Q^f,\bm{\theta}'})$ at fixed dimension and framing over a single ring $R_{\bm{\theta}}$ containing the source series, consider the comparison operator $\bigl(\prod_{1\le j\le m}^{\leftarrow}(\mbf B_{w_j}^{(\bm\theta')}(z))^{\epsilon_j}\bigr)F_{\bm{\theta},\bm{\theta}'}^{c(s)}$ along the chosen oriented path of Theorem~\ref{thm:proof_of_the_main_result}, where $c(s)=s-\tfrac12\det T^{1/2}$ in additive notation for the chosen polarisation.

\begin{thm}\label{many-favorito-solutions:thm}
Suppose that both the source matrices $\mbf{M}_{\mc{L}}^{(\bm{\theta})}(z)$ and the target matrices $\mbf{M}_{\mc{L}}^{(\bm{\theta}')}(z)$ (expanded at $0_{\bm{\theta}}$) satisfy \eqref{eq:regular-lattice-cocycle} over $R_{\bm{\theta}}$ with invertible constant terms. Assume that
\[
 \left(\prod_{1\le j\le m}^{\leftarrow}\big(\mbf B_{w_j}^{(\bm\theta')}(z)\big)^{\epsilon_j}\right)F_{\bm{\theta},\bm{\theta}'}^{c(s)}
 \in\operatorname{Hom}_k\Bigl(K(\mc{M}_{(\mbf{v},\mbf{d})}^{\overline Q^f,\bm{\theta}}),K(\mc{M}_{(\mbf{v},\mbf{d})}^{\overline Q^f,\bm{\theta}'})\Bigr)\otimes_k R_{\bm{\theta}}
\]
has invertible constant term $\bigl(\prod_{1\le j\le m}^{\leftarrow}(\mbf B_{w_j}^{(\bm\theta')}(0_{\bm{\theta}}))^{\epsilon_j}\bigr)F_{\bm{\theta},\bm{\theta}'}^{c(s)}$—note that membership in the completion $R_{\bm{\theta}}$ is strictly stronger than mere existence of a limit along the ray—and satisfies, for every shift,
\begin{equation}\label{eq:capping-full-gauge}
 \left(\prod_{1\le j\le m}^{\leftarrow}\big(\mbf B_{w_j}^{(\bm\theta')}(zp^{\mc{L}})\big)^{\epsilon_j}\right)F_{\bm{\theta},\bm{\theta}'}^{c(s)}\mbf{M}_{\mc{L}}^{(\bm{\theta})}(z)
 =a_{\mc{L}}(z)\mbf{M}_{\mc{L}}^{(\bm{\theta}')}(z)\left(\prod_{1\le j\le m}^{\leftarrow}\big(\mbf B_{w_j}^{(\bm\theta')}(z)\big)^{\epsilon_j}\right)F_{\bm{\theta},\bm{\theta}'}^{c(s)},
\end{equation}
for a scalar $a_{\mc{L}}\in R_{\bm{\theta}}^*$. Assuming \eqref{eq:regular-nonresonance} for the source, there is a unique scalar $f\in R_{\bm{\theta}}^*$ satisfying
\begin{equation}\label{eq:capping-scalar-cocycle}
 \frac{f(zp^{\mc{L}})}{f(z)}
 =\frac{a_{\mc{L}}(0_{\bm{\theta}})}{a_{\mc{L}}(z)},
 \qquad f(0_{\bm{\theta}})=1 ,
\end{equation}
and the normalised regular part at $0_{\bm{\theta}}$ of the target system
$\Phi(zp^{\mc{L}})=\mbf{M}_{\mc{L}}^{(\bm{\theta}')}(z)\Phi(z)$ is given by
\begin{equation}\label{eq:capping-normalised-comparison}
 \Psi^{(\bm{\theta}',\bm{\theta}),reg}(z)
 =f(z)\left(\prod_{1\le j\le m}^{\leftarrow}\big(\mbf B_{w_j}^{(\bm\theta')}(z)\big)^{\epsilon_j}\right)F_{\bm{\theta},\bm{\theta}'}^{c(s)}\Psi^{(\bm{\theta})}(z)\left(\left(\prod_{1\le j\le m}^{\leftarrow}\big(\mbf B_{w_j}^{(\bm\theta')}(0_{\bm{\theta}})\big)^{\epsilon_j}\right)F_{\bm{\theta},\bm{\theta}'}^{c(s)}\right)^{-1}.
\end{equation}
\end{thm}
\begin{proof}
Taking constant terms at $0_{\bm{\theta}}$ in \eqref{eq:capping-full-gauge} gives
\begin{equation}\label{eq:capping-target-constant}
 \mbf{M}_{\mc{L}}^{(\bm{\theta}')}(0_{\bm{\theta}})
 =a_{\mc{L}}(0_{\bm{\theta}})^{-1}
  \left(\prod_{1\le j\le m}^{\leftarrow}\big(\mbf B_{w_j}^{(\bm\theta')}(0_{\bm{\theta}})\big)^{\epsilon_j}\right)F_{\bm{\theta},\bm{\theta}'}^{c(s)}
  \mc{L}_{\bm{\theta}}
  \left(\left(\prod_{1\le j\le m}^{\leftarrow}\big(\mbf B_{w_j}^{(\bm\theta')}(0_{\bm{\theta}})\big)^{\epsilon_j}\right)F_{\bm{\theta},\bm{\theta}'}^{c(s)}\right)^{-1}.
\end{equation}
Since scalar multiplication leaves the adjoint action unchanged and conjugation by an invertible map preserves its spectrum, the target system also satisfies \eqref{eq:regular-nonresonance}.

Applying \eqref{eq:capping-full-gauge} successively to $\mc{M}$ and $\mc{L}$ and using both lattice cocycles yields
\[
 a_{\mc{L}+\mc{M}}(z)=a_{\mc{L}}(zp^{\mc{M}})a_{\mc{M}}(z)
\]
by invertibility and scalarity. Consequently, $\log\bigl(a_{\mc{L}}(0_{\bm{\theta}})/a_{\mc{L}}(z)\bigr)$ has zero constant term and satisfies $\log\bigl(a_{\mc{L}+\mc{M}}(0_{\bm{\theta}})/a_{\mc{L}+\mc{M}}(z)\bigr)=T_{\mc{M}}\log\bigl(a_{\mc{L}}(0_{\bm{\theta}})/a_{\mc{L}}(z)\bigr)+\log\bigl(a_{\mc{M}}(0_{\bm{\theta}})/a_{\mc{M}}(z)\bigr)$. Comparing the two addition orders at any $\beta\ne0$ gives
\[
 (p^{\langle\mc{M},\beta\rangle}-1)\bigl[z^\beta\bigr]\log\frac{a_{\mc{L}}(0_{\bm{\theta}})}{a_{\mc{L}}(z)}
 =(p^{\langle\mc{L},\beta\rangle}-1)\bigl[z^\beta\bigr]\log\frac{a_{\mc{M}}(0_{\bm{\theta}})}{a_{\mc{M}}(z)}.
\]
Choosing $\mc{L}$ as in \eqref{eq:regular-nonresonance} gives $p^{\langle\mc{L},\beta\rangle}\ne1$ (as $\operatorname{Id}$ lies in the kernel of $\operatorname{Ad}-1$), so setting
\[
 g_0=0,\qquad
 g_\beta=\frac{[z^\beta]\log\bigl(a_{\mc{L}}(0_{\bm{\theta}})/a_{\mc{L}}(z)\bigr)}{p^{\langle\mc{L},\beta\rangle}-1}
\]
satisfies $(T_{\mc{M}}-1)g=\log\bigl(a_{\mc{M}}(0_{\bm{\theta}})/a_{\mc{M}}(z)\bigr)$ for every $\mc{M}$ and establishes uniqueness of $g$. Thus $f=\exp(g)$ is the unique scalar solving the shift relation.

Finally, combining \eqref{eq:capping-source-system} and \eqref{eq:capping-full-gauge} gives
\[
 \left(\prod_{1\le j\le m}^{\leftarrow}\big(\mbf B_{w_j}^{(\bm\theta')}(zp^{\mc{L}})\big)^{\epsilon_j}\right)F_{\bm{\theta},\bm{\theta}'}^{c(s)}\Psi^{(\bm{\theta})}(zp^{\mc{L}})\mc{L}_{\bm{\theta}}
 =a_{\mc{L}}(z)\mbf{M}_{\mc{L}}^{(\bm{\theta}')}(z)\left(\prod_{1\le j\le m}^{\leftarrow}\big(\mbf B_{w_j}^{(\bm\theta')}(z)\big)^{\epsilon_j}\right)F_{\bm{\theta},\bm{\theta}'}^{c(s)}\Psi^{(\bm{\theta})}(z).
\]
Multiplying on the left by $f(zp^{\mc{L}})$ and on the right by $\bigl(\bigl(\prod_{1\le j\le m}^{\leftarrow}(\mbf B_{w_j}^{(\bm\theta')}(0_{\bm{\theta}}))^{\epsilon_j}\bigr)F_{\bm{\theta},\bm{\theta}'}^{c(s)}\bigr)^{-1}$, equations \eqref{eq:capping-target-constant} and \eqref{eq:capping-scalar-cocycle} show directly that the right-hand side of the solution formula above satisfies the normalised target difference system with constant term $\text{Id}$ at $0_{\bm{\theta}}$. Lemma~\ref{lem:regular-normalised-uniqueness} therefore establishes \eqref{eq:capping-normalised-comparison}.
\end{proof}

Notice that the right-hand normalizing factor in \eqref{eq:capping-normalised-comparison} is the inverse of $\bigl(\prod_{1\le j\le m}^{\leftarrow}(\mbf B_{w_j}^{(\bm\theta')}(0_{\bm{\theta}}))^{\epsilon_j}\bigr)F_{\bm{\theta},\bm{\theta}'}^{c(s)}$. Replacing this constant term up to a scalar by a second window map requires a separate proportionality identity along that oriented path, since a general constant matrix in the gauge relation need not commute with the shifted wall product.

Finally, the theorem compares formal solutions exclusively at $0_{\bm{\theta}}$, whereas the target capping series $\Psi^{(\bm{\theta}')}(z)$ is normalised at $0_{\bm{\theta}'}$ and expands over effective degrees that can differ from those used in \eqref{eq:capping-normalised-comparison} (for opposite chambers, even in one variable the rings $k[[z]]$ and $k[[z^{-1}]]$ involve expansions at opposite endpoints). Comparing the corresponding fundamental matrices via analytic continuation requires convergence, a choice of continuation path, and the associated connection matrix.

\section{Monodromy representations of quantum connections}\label{sec:monodromy_representations_of_quantum_connections}

\subsection{Fundamental groupoid action on equivariant $K$-theory}

\subsubsection{Graphical presentation of the fundamental groupoid}
We review the construction in \cite{HLS20} of an action of the fundamental groupoid of the K\"ahler moduli space on equivariant $K$-theory $K_{T\times T_{\mbf{d}}}(\mc{M}_{(\mbf{v},\mbf{d})}^{\overline{Q}^f,\bm{\theta}})$.

We use the hypotheses of \cite[Corollary~6.12]{HLS20} for the doubled framed representation enlarged by $\mathfrak g_{\mbf v}$. In particular the zonotope spans the real weight space and admits a generic invariant direction. We use the equivariant windows of Section~\ref{sec:equivariant_k_theory_for_nakajima_quiver_varieties}. The additional torus preserves the potential, stable opens and gauge weight bounds. In the proof of \cite[Proposition~6.6]{HLS20}, the only nonformal edge relation uses the restriction comparison of their Lemma~6.7. Its maps of derived Hom spaces are equivariant quasi-isomorphisms for equivariant objects, hence remain quasi-isomorphisms on taking invariants since the torus is linearly reductive. The resulting adjunctions, restriction maps and character twists are compatible with the graded potential, as in \cite[\S6.3]{HLS20}.

Set $V:=M(\mbf{v})_{\mbb{R}}^{W_{\mbf{v}}}$ and $L:=M(\mbf{v})^{W_{\mbf{v}}}$. Use the arrangement $\mc{A}=\{H_\alpha\}$ of \cite[Lemma~3.3]{HLS20}. Intersect $V$ with the translates by $M(\mbf v)$ of the facet hyperplanes of $\overline{\nabla}$, omitting empty intersections and repetitions. The facet normals can be taken integral, so the family is locally finite. We use the half-width $\eta_\lambda/2$ of \cite[Definition~2.6 and Remark~2.7]{HLS20} throughout. For example the doubled weights $1,-1$ with trivial adjoint give $[-1/2,1/2]$. This fixes the factor of two when using the zonotope description in \cite[Remark~6.13]{HLS20}.

For $V_{gen}$ take the parameters satisfying Proposition~\ref{generic-stability-condition:label} at $\zeta=0$, viewed on the support of $\mbf v$, and transverse to the finitely many hyperplane directions. This deletes only finitely many linear hyperplanes. The set is symmetric and meets every open chamber of every finite collection of translated-to-zero directions, as required by \cite[\S6.1]{HLS20}. These parameters give equal stable and semistable loci for the ambient representation and the zero fibre. In the arrangement complement,
$\partial(\delta+\overline{\nabla})\cap M(\mbf v)=\emptyset$.
Here $\delta$ denotes the actual window centre $c$. For the chosen polarisation $T^{1/2}$, its relation to the slope in additive notation is $c=s-\tfrac12\det T^{1/2}$, with the determinant taken in the gauge character lattice.

Consider the following directed graph:
\begin{itemize}
    \item Vertices: one vertex $[\delta]$ for each $\delta\in V$ outside the hyperplanes.
    \item Edges: one edge \begin{tikzcd}\left[\delta\right]\arrow[r,"\ell"]&\left[\delta'\right]\end{tikzcd} labelled by $\ell\in V_{gen}$ whenever $\ell$ is not parallel to any hyperplane meeting the line segment $\{(1-t)\delta+t\delta'|t\in[0,1]\}$.
\end{itemize}

Define $\Gamma(V,\mc{A})$ as the free groupoid on this directed graph modulo the congruence generated by the following relations:
\begin{itemize}
    \item \begin{tikzcd}\left[\delta\right]\arrow[r,"\ell"]&\left[\delta\right]\end{tikzcd} is congruent to the identity morphism for every $\ell$.
    \item \begin{tikzcd}\left[\delta\right]\arrow[r,"\ell"]&\left[\delta''\right]\end{tikzcd} is congruent to the composition of \begin{tikzcd}\left[\delta\right]\arrow[r,"\ell"]&\left[\delta'\right]\end{tikzcd} and \begin{tikzcd}\left[\delta'\right]\arrow[r,"\ell"]&\left[\delta''\right]\end{tikzcd} whenever all three arrows are defined.
    \item \begin{tikzcd}\left[\delta\right]\arrow[r,"\ell"]&\left[\delta'\right]\end{tikzcd} is congruent to \begin{tikzcd}\left[\delta\right]\arrow[r,"\ell'"]&\left[\delta'\right]\end{tikzcd} whenever $\ell$ and $\ell'$ have the same orientation relative to each hyperplane meeting the line segment $\{(1-t)\delta+t\delta'|t\in[0,1]\}$.
\end{itemize}

In \cite{HLS20}, an equivalence of groupoids is constructed:
\begin{align}
\Phi:\Gamma(V,\mc{A})\longrightarrow
\Pi_1\Bigl(V_{\mbb C}\setminus\bigcup_\alpha H_{\alpha,\mbb C}\Bigr).
\end{align}
Here $V_{\mbb C}=V\otimes_{\mbb R}\mbb C$ and $H_{\alpha,\mbb C}$ is the complexification of the affine equation of $H_\alpha$.
The functor $\Phi$ sends each object $[\delta]\in\Gamma(V,\mc{A})$ to the point $\delta+0i\in V\otimes_{\mbb{R}}\mbb{C}$ and each morphism \begin{tikzcd}\left[\delta\right]\arrow[r,"\ell"]&\left[\delta'\right]\end{tikzcd} to the homotopy class of the path
\begin{align}
\gamma(t)=
\begin{cases}
\delta+3ti\ell, & t\in[0,\frac{1}{3}]\\
(2-3t)\delta+(3t-1)\delta'+i\ell, & t\in[\frac{1}{3},\frac{2}{3}]\\
\delta'+(3-3t)\ell i,&t\in[\frac{2}{3},1]
\end{cases}
\end{align}

Fix $X=\mc{M}_{(\mbf{v},\mbf{d})}^{\overline{Q}^f,\bm{\theta}'}$. We consider the complexified K\"ahler moduli space of the window construction
\[
\mc K_X=\Bigl(V_{\mbb C}\setminus\bigcup_\alpha H_{\alpha,\mbb C}\Bigr)/L.
\]
Define $\tilde{\Gamma}(L,\mc{A})$ by enlarging $\Gamma(V,\mc{A})$ with an additional arrow $[\delta]\rightsquigarrow[\delta+m]$ for every regular $\delta$ and every $m\in L$. In addition to the preceding relations, impose the following.
\begin{enumerate}
    \item The following commutation relation holds:
    \begin{equation}
    \begin{tikzcd}
    (\left[\delta\right]\arrow[r,"\ell"]&\left[\delta'\right]\rightsquigarrow\left[\delta'+m\right])
    \end{tikzcd}\sim
    \begin{tikzcd}
    (\left[\delta\right]\rightsquigarrow\left[\delta+m\right]\arrow[r,"\ell"]&\left[\delta'+m\right])
    \end{tikzcd}
    \end{equation}
    \item The composition of $[\delta]\rightsquigarrow[\delta+m]$ with $[\delta+m]\rightsquigarrow[\delta+m+m']$ is $[\delta]\rightsquigarrow[\delta+m+m']$.
\end{enumerate}

By \cite[Proposition~6.5]{HLS20}, projection to the quotient extends $\Phi$ to an equivalence
\begin{align}
\tilde{\Phi}:\tilde{\Gamma}(L,\mc{A})\rightarrow\Pi_1(\mc{K}_{X}).
\end{align}
The additional arrow changes the lift of the object and projects to a constant path. A based loop in the enlarged groupoid must end at the original lift.

\subsubsection{Fundamental groupoid action on the equivariant $K$-theory of Nakajima quiver varieties}
We write $e_\ell(c,c')$ for the edge $[c]\xrightarrow{\ell}[c']$ and $\tau_m(c)$ for $[c]\rightsquigarrow[c+m]$. In a product of arrows the rightmost arrow acts first. Identify the fibre at each $[c]$ with $K_{T\times T_{\mbf d}}(X)$ by restriction through $\bm{\theta}'$. By \cite[Proposition~6.6 and Corollary~6.12]{HLS20}, the action in these identifications is
\begin{equation}\label{eq:window-edge-action}
\begin{aligned}
e_\ell(c,c')&\longmapsto
 F_{\ell,\bm{\theta}'}^{c'}\circ(F_{\ell,\bm{\theta}'}^c)^{-1},\\
\tau_m(c)&\longmapsto \mc L_{\bm{\theta}'},\qquad
 \mc L=\mc O\otimes m.
\end{aligned}
\end{equation}
Indeed, the first map passes from $X$ to the quotient for $\ell$ through the window at $c$, then returns through the window at $c'$. The second map tensors the window at $c$ by $m$ and thereby shifts its centre to $c+m$. In particular an edge labelled by $\bm{\theta}'$ acts by the identity. Tensoring gives
\begin{equation}
 F_{\ell,\bm{\theta}'}^{c+m}
 =\mc L_{\bm{\theta}'} F_{\ell,\bm{\theta}'}^c\mc L_\ell^{-1},
\end{equation}
which verifies the translation relation in these coordinates. The two fibres over different lifts of the same point are identified by the deck arrow. This accounts for the line bundle in \eqref{eq:window-edge-action} even though that arrow projects to a constant path.

\subsubsection{Fundamental group action}
Choose a regular real lift $x$ of the base point, denoted by the same letter. Choose $\bm{\theta}'$ in its GIT chamber transverse to every hyperplane direction in $\mc A$. This is possible since there are only finitely many directions. Write $p_c=e_{\bm{\theta}'}(x,c)$, so that $p_x$ is the identity. For an arrow $e:[c]\to[c']$ put
\begin{equation}
 \gamma_e=p_{c'}^{-1}\,e\,p_c.
\end{equation}
We use the same notation for the resulting based loop in $\mc K_X$.

\begin{thm}\label{monodromy-conjecture:thm}
The image of the monodromy representation
\begin{align}
\pi_1(\mc{K}_{X},x)\longrightarrow
\operatorname{Aut}\bigl(K_{T\times T_{\mbf{d}}}(X)\bigr)
\end{align}
constructed in \cite{HLS20} is generated by tensoring with the line bundles associated with a basis of $L$ and by
\begin{equation}\label{eq:adjacent-window-generators}
 F_{\ell,\bm{\theta}'}^{c'}(F_{\ell,\bm{\theta}'}^c)^{-1}
\end{equation}
for transverse crossings from $c$ to $c'$ of a single facet of the window arrangement, with $\ell$ on the opposite side from $\bm{\theta}'$ relative to its direction. The corresponding based loops are $\gamma_{\tau_m(x)}$ and $\gamma_{e_\ell(c,c')}$.
\end{thm}

\begin{proof}
Any word representing a based loop can be written as a product of the $\gamma_e$ for its successive arrows by inserting $p_c p_c^{-1}$ at the intermediate objects. For a translation, the commutation relation and
$p_{c+m}=e_{\bm{\theta}'}(x+m,c+m)p_{x+m}$
give
\[
 p_{c+m}^{-1}\tau_m(c)p_c=p_{x+m}^{-1}\tau_m(x).
\]
These loops compose by addition of lattice elements.

Consider an ordinary edge. Only finitely many hyperplanes meet a sufficiently small compact neighbourhood of its segment. Shrink this neighbourhood to exclude the hyperplanes parallel to its label. Within it perturb the segment, keeping the endpoints fixed, to a polygonal path crossing one hyperplane at a time away from all intersections. The neighbourhood can be chosen convex. Thus all intermediate chords with the same label are admissible, and the composition relation gives the original edge as a product of edges within cells and edges crossing one facet. On a segment within a cell every label is equivalent to $\bm{\theta}'$. On an adjacent crossing the same holds for a label with the same orientation as $\bm{\theta}'$. The based loop of each such edge is trivial by the composition relation for the reference paths. Reversing a remaining edge inverts its loop. Finally the reference paths act by the identity, so \eqref{eq:window-edge-action} gives precisely the stated generators.
\end{proof}

To relate these generators to Theorem~\ref{auto-equivalence-vs-monodromy-operator:thm}, suppose that $c,c'$ correspond to slopes $s,s'$ for which the adjacent-wall comparison there applies to this oriented crossing: whenever
$F_{\ell,\bm{\theta}'}^c(F_{\ell,\bm{\theta}'}^{c'})^{-1}
=\lambda_{\mbf v,\mbf d}(s,s')\mbf B_w^{(\bm{\theta}')}$,
inverting identifies \eqref{eq:adjacent-window-generators} with
$\lambda_{\mbf v,\mbf d}(s,s')^{-1}(\mbf B_w^{(\bm{\theta}')})^{-1}$.
Expressing the image solely in terms of normalized wall operators thus requires such a comparison across every relevant facet. Moreover, with the scalar factors $\lambda_{\mbf v,\mbf d}(s,s')$ included, their products with the wall operators automatically satisfy the groupoid relations—including around codimension-two faces and under translations—by virtue of their exact equalities with the window maps in \eqref{eq:window-edge-action}, whereas arbitrary independent rescalings of the generators need not preserve those relations.

\subsection{Monodromy of the quantum connection for Nakajima quiver varieties}
We recall the construction of the quantum connection for Nakajima quiver varieties in \cite{MO12}. Keep $X$ and $\bm{\theta}'$ fixed. Use the standard quiver polarisation $T^{1/2}$ and the modified Novikov variables of \cite[(1.7), (2.8)]{MO12}, in which the ordinary monomial of degree $\beta$ is replaced by
$(-1)^{\langle\beta,\det T^{1/2}\rangle}z^\beta$.
Here $\det T^{1/2}$ denotes the gauge character, whose first Chern class modulo two is the canonical theta characteristic. In the notation of Section~\ref{sec:quasimap_moduli_spaces_and_quantum_difference_operators}, let $\pi:\mbb Z^I\to L$ forget coordinates with $v_i=0$ as in Section~2.1. Then $\det T^{1/2}\equiv\pi(C\mbf v-\mbf d)\pmod{2L}$: indeed, a framing space contributes $d_i$ modulo two, the gauge endomorphisms have trivial determinant, and an arrow from $i$ to $j$ contributes $-v_j$ at $i$ and $v_i$ at $j$, so for $\beta\in L^\vee$ this sign agrees with $[z]^\beta$ upon extending $\beta$ by zero at omitted vertices. For a complexified window centre $c$, define
\begin{equation}\label{eq:window-modified-coordinates}
 z(c)^\beta
 =\exp\bigl(2\pi i\langle\beta,c+\tfrac12\det T^{1/2}\rangle\bigr)
 =(-1)^{\langle\beta,\det T^{1/2}\rangle}\exp(2\pi i\langle\beta,c\rangle),
\end{equation}
which descends modulo $L$. Throughout, we work on the torus of gauge characters equipped with the specified equivariant lifts. 

By \cite[Theorems~1.3.2 and 10.2.1]{MO12}, modified quantum multiplication by a tautological divisor is
\begin{align}
 c_1(\mc L)*_z(-)
 &=c_1(\mc L)\cup(-)
 +\hbar\sum_{\bm{\theta}'\cdot\alpha>0}
 \frac{\langle\alpha,\mc L\rangle}{1-z^{-\alpha}}
 \sum_j e_{\alpha,j}e_{-\alpha,j}
 +b_{\mc L}(z)\operatorname{Id},
\end{align}
where the inner sum contracts dual bases of opposite root spaces and the scalar $b_{\mc L}(z)$ is fixed by requiring the purely quantum part to annihilate the unit. Define
\begin{align}
d_{\mc{L}}z^{\alpha}=\langle\alpha,\mc{L}\rangle z^{\alpha}.
\end{align}
The quantum connection is defined by
\begin{align}
\nabla_{\mc{L}}:=d_{\mc{L}}-c_1(\mc{L})*_{z}(-).
\end{align}
Let $U$ be the connected component containing our base point of the open subset of $\mc K_X$ obtained by deleting the inverse images under \eqref{eq:window-modified-coordinates} of $z^\alpha=1$ for the finitely many roots whose unit-normalized contraction is nonzero in the preceding expression. Since each such $\alpha$ is nonzero on $\operatorname{supp}(\mbf v)$, these loci are proper divisors and the connection is regular on $U$. For example, at one vertex without arrows with $v=1,d=3$, the interval $[c-3/2,c+3/2]$ has boundary walls at $c\in\mbb Z+1/2$. Here $\det T^{1/2}=3$ in the character lattice, so $z=-\exp(2\pi i c)$ maps these walls to $z=1$.

After specializing equivariant parameters generically, the quantum differential equation for a local section $\psi$ of the resulting flat cohomology bundle is
\begin{align}
\nabla_{\mc{L}}\psi(z)=0.
\end{align}
Choose a regular base point in $U$ and a connecting path in $\mc K_X$ from $x$ if necessary. A scalar term $b\,dz/z$ added to the form in $d\psi=A\psi$ multiplies continuation around zero by $\exp(2\pi i b)$ for constant $b$.

\paragraph{Formal degeneration.}

We outline the formal degeneration of the quantum difference equation of \cite{OS22}. Writing $\Phi(z)$ for a full fundamental matrix (as distinct from its regular capping factor in \eqref{regular-qde}),
\begin{align}
 \Phi(zp^{\mc{L}})=\mbf{M}_{\mc{L}}^{(\bm{\theta}')}(z)\Phi(z).
\end{align}
For the difference connection operator $T_{\mc{L}}^{-1}\mbf{M}_{\mc{L}}^{(\bm{\theta}')}(z)$, where $T_{\mc L}f(z)=f(zp^{\mc L})$, put $p=e^\kappa$: on monomials $T_{\mc L}z^\beta=e^{\kappa\langle\beta,\mc L\rangle}z^\beta$, so $T_{\mc L}=\operatorname{Id}+\kappa d_{\mc L}+O(\kappa^2)$.

Use the scaled equivariant Chern character
\begin{align}
 \operatorname{ch}_\kappa:K_{T\times T_{\mbf d}}(X)
 \longrightarrow\widehat H^{\mathrm{even}}_{T\times T_{\mbf d}}(X;\mbb Q)[[\kappa]]
\end{align}
with completion in cohomological degree, given on equivariant characters and tautological bundles by
\[
 q\mapsto e^{\kappa\hbar},\quad t_e\mapsto e^{\kappa\hbar_e},\quad
 a_i\mapsto e^{\kappa u_i},\qquad
 \mc V_i\mapsto\sum_{l=1}^{v_i}e^{\kappa x_{i,l}},
\]
where $x_{i,l}$ are the Chern roots of $\mc V_i$.
Working after scalar extension and localisation where $\operatorname{ch}_\kappa$ becomes invertible upon allowing Laurent series in $\kappa$, transport the difference operator to cohomology via
\begin{align}
 \operatorname{ch}_\kappa\circ\mbf M_{\mc L}^{(\bm{\theta}')}(z)
 \circ\operatorname{ch}_\kappa^{-1},
\end{align}
which preserves the identity. Writing $\omega_X=\det T_X^\vee$ for the canonical bundle (to distinguish it from the window parameter space $\mc K_X$), any kernel calculation must incorporate both the pairing factor $\omega_X^{-1/2}$ of Section~4.3 and the Todd and degree factors of Grothendieck--Riemann--Roch: for instance, the identity kernel $\Delta_*\omega_X^{1/2}$ along the proper regular diagonal embedding (with normal bundle $T_X$) satisfies
\[
 \operatorname{ch}_\kappa(\Delta_*\omega_X^{1/2})
 =\kappa^{\dim_{\mbb C}X}\Delta_*\bigl(e^{\kappa c_1(\omega_X)/2}
                   \operatorname{Td}_\kappa(T_X)^{-1}\bigr)
 =\kappa^{\dim_{\mbb C}X}[\Delta]+O(\kappa^{\dim_{\mbb C}X+1}),
\]
where $\operatorname{Td}_\kappa$ scales every Chern root by $\kappa$ (giving the same leading term as $\mc O_\Delta$).

Working first over rational functions of $z$ when available, suppose $\operatorname{ch}_\kappa\circ\mbf M_{\mc L}^{(\bm{\theta}')}(z)\circ\operatorname{ch}_\kappa^{-1}$ is regular at $\kappa=0$ with constant term $\operatorname{Id}$, and write
\begin{align}
 [\kappa^1]\bigl(\operatorname{ch}_\kappa\circ\mbf M_{\mc L}^{(\bm{\theta}')}(z)\circ\operatorname{ch}_\kappa^{-1}\bigr)
 =\left.\frac{\operatorname{ch}_\kappa\circ\mbf M_{\mc L}^{(\bm{\theta}')}(z)\circ\operatorname{ch}_\kappa^{-1}-\operatorname{Id}}{\kappa}\right|_{\kappa=0}.
\end{align}
Multiplying the $\kappa$-expansions gives
\[
 T_{\mc L}^{-1}\bigl(\operatorname{ch}_\kappa\circ\mbf M_{\mc L}^{(\bm{\theta}')}(z)\circ\operatorname{ch}_\kappa^{-1}\bigr)
 =\operatorname{Id}-\kappa\Bigl(d_{\mc L}-[\kappa^1]\bigl(\operatorname{ch}_\kappa\circ\mbf M_{\mc L}^{(\bm{\theta}')}(z)\circ\operatorname{ch}_\kappa^{-1}\bigr)\Bigr)+O(\kappa^2).
\]
To read off the classical term at $0_{\bm\theta'}$, assume additionally that the $0_{\bm\theta'}$-expansion of $\operatorname{ch}_\kappa\circ\mbf M_{\mc L}^{(\bm{\theta}')}(z)\circ\operatorname{ch}_\kappa^{-1}$ lies in the matrix ring over $R_{\bm\theta'}[[\kappa]]$ Taking the Novikov constant term commutes with extracting $[\kappa^1]$, so \eqref{normalization-condition} (by which the Novikov constant acts as $e^{\kappa c_1(\mc L)}$) implies that the constant term at $0_{\bm\theta'}$ of $[\kappa^1]\bigl(\operatorname{ch}_\kappa\circ\mbf M_{\mc L}^{(\bm{\theta}')}(z)\circ\operatorname{ch}_\kappa^{-1}\bigr)$ acts by multiplication by $c_1(\mc L)$. (Note that regularity in $\kappa$ at fixed generic $z$ alone would not suffice—for instance, $1+\kappa z/(z+\kappa)$ equals $1$ at $z=0$ yet has $\kappa^1$-coefficient $1$ at fixed generic $z$—and identifying the full first-order operator $[\kappa^1]\bigl(\operatorname{ch}_\kappa\circ\mbf M_{\mc L}^{(\bm{\theta}')}(z)\circ\operatorname{ch}_\kappa^{-1}\bigr)$ with quantum multiplication requires control over all positive degrees and their scalar normalisation.)

For established comparisons in affine type $A$, on instanton moduli spaces, and on Hilbert schemes, see \cite{Zhu24,Zhu24-2,Smi24}. In general, a formal first-order degeneration alone does not compare analytic continuation matrices, which requires compatible solution normalisations, asymptotic sectors of continuation, and a confluence theorem on a common domain. By contrast, Theorem~\ref{monodromy-conjecture:thm} establishes the categorical action algebraically, independently of this analytic problem (for example, the positive lattice loop in Section~9 acts by $\mc L_{\bm\theta'}^{-1}$, so any comparison with a differential system $d\psi=A\psi$ must fix the exponential specialization of equivariant characters and account for loop orientations).

For general quivers, the following description for the monodormy representation of the quantum connection for the Nakajima quiver variety are equivalent:
\begin{itemize}
    \item The monodromy operator $\mbf{B}_{w}^{(\bm{\theta})}$.
    \item The auto-equivalence described in Theorem \ref{auto-equivalence-vs-monodromy-operator:thm}.
\end{itemize}

\textbf{Remark.} The critical stable envelopes of \cite{COZZ26} suggest an analogous question for critical symmetric quiver varieties with potential. This would require a corresponding window action and a comparison with the enumerative connection.

\end{document}